%% file: ArXiv_V2.tex
\documentclass[11pt]{article}
\usepackage[T1]{fontenc}
\usepackage{amssymb,amsmath,amsfonts,dsfont,amsthm,bm,bbm}
\usepackage{float,rotfloat}
\usepackage{mathrsfs}
\usepackage{multirow}
\usepackage{enumerate}
\usepackage{enumitem}
\usepackage{mathtools}
\usepackage{xr-hyper}
\usepackage{hyperref,url}
\usepackage{graphicx}
\usepackage[hang,small,bf]{caption}
\usepackage[top=1in, bottom=1in, left=1.0in, right=1.0 in]{geometry}
\usepackage{longtable}
\usepackage{color,xcolor}
\usepackage{url}
\usepackage[title]{appendix}
\usepackage{etoolbox}
\usepackage[english]{babel}
\usepackage[autostyle, english = american]{csquotes}
\MakeOuterQuote{"}
\usepackage{orcidlink}
\usepackage{array}
\usepackage{booktabs}   
\usepackage{titlesec}
\usepackage{setspace}
\usepackage{tocloft}

\usepackage[
  backend=biber,
  style=numeric,
  citestyle=authoryear,
  sorting=nyt,
  giveninits=true,       
  maxbibnames=99,
  maxcitenames=2,
  mincitenames=1,
  uniquename=false,
  uniquelist=false,
  natbib
]{biblatex}

\patchcmd{\appendices}{\quad}{: }{}{}
\newtheorem{thm}{Theorem}
\newtheorem{lemma}{Lemma}

\newtheorem{prop}{Proposition}
\newtheorem{cor}{Corollary}
\newtheorem{note}{Note}

\newcommand{\E}{\mathbb{E}}
\newcommand{\R}{\mathbb{R}}
\newcommand{\Var}{\mathbb{V}ar}

\newcommand{\Py}{\mathbb{P}}
\providecommand{\wh}{\widehat}

\newcommand{\ID}{\mathds{1}}

\newcommand{\wt}{\widetilde}
\newcommand{\ol}{\overline}

\newcommand{\lp}{\left(}
\newcommand{\rp}{\right)}

\newcommand{\LogL}{\ell} 

\renewcommand{\cite}{\textcite}
\renewcommand{\citep}{\parencite}

\definecolor{darkblue}{rgb}{0,0,0.55}

\hypersetup{,colorlinks=true,allcolors=darkblue}

\input{ArXivBibFormat}
\allowdisplaybreaks

\titlespacing*{\section}{0pt}{25pt plus 1pt minus 1pt}{3pt plus 1pt}
\titlespacing*{\subsection}{0pt}{20pt plus 1pt minus 1pt}{3pt plus 1pt}

\begin{document}
\let\nofiles\relax

\baselineskip 5mm

\pagenumbering{roman}

\newcommand{\TitleBox}[1]{%
  \begin{center}
  \begin{minipage}{0.85\textwidth}
  \rule{\linewidth}{3pt}\\[1.00mm]
  {\centering\Large\bfseries\baselineskip=17pt #1\par}%
  \vspace{0.00mm}%
  \rule{\linewidth}{0.8pt}
  \end{minipage}
  \end{center}
}

\TitleBox{Flexible $L$-Estimation of the Enriched Truncated \\
Exponentiated Generalized Family of Distributions}

\begin{center}

\vspace{10.00mm}

\begin{tabular}{c@{\hspace{20mm}}c}
{\large\sc Amina Issoufou Anaroua}\footnotemark[1]
&
{\large\sc Chudamani Poudyal}\footnotemark[2]~\orcidlink{0000-0003-4528-867X} \\[1mm]
{\large\em University of Central Florida} &
{\large\em University of Central Florida}
\end{tabular}

\footnotetext[1]{Amina Issoufou Anaroua
received her PhD in Big Data Analytics
from the
School of Data, Mathematical, and Statistical Sciences,
University of Central Florida,
Orlando, FL 32816, USA.
~~ {\em e-mail\/}: ~{\tt amissana21@gmail.com}}%
\footnotetext[2]{{\sc Corresponding Author:}
Chudamani Poudyal, PhD, ASA,
is an Assistant Professor
in the
School of Data, Mathematical, and Statistical Sciences,
University of Central Florida,
Orlando, FL 32816, USA.
~~ {\em e-mail\/}: ~{\tt Chudamani.Poudyal@ucf.edu}}

\vspace{8mm}

\copyright \
Copyright of this Manuscript is held by the Authors!

\vspace{0.10in}

\end{center}

\vspace{0.10in}

\begin{quote}
{\bf\em Abstract\/}.
The enriched truncated exponentiated generalized (ETE-G)
family was recently introduced to model heavy-tailed
insurance losses,
but so far it has been fitted only by maximum likelihood
estimation (MLE),
which can be sensitive to a few extreme claims.
In this paper,
we develop $L$-estimators for two members of the family,
the enriched truncated exponentiated log-logistic and
lognormal distributions,
where the order statistics are weighted by a Kumaraswamy
density.
The enrichment parameter is found by solving a single
equation,
and the tail parameter then follows explicitly.
We establish conditions under which the equation has
at most one solution.
We establish the asymptotic normality of the estimators,
whose efficiency is close to that of MLE for suitable
weights.
We further show that only one of the two weight parameters
determines whether the asymptotic variance is finite and
whether the influence function is bounded.
However,
a bounded influence function alone does not protect a small
sample from a single extreme claim.
A simulation study and an analysis of Norwegian fire claims
illustrate that MLE can lead to a highly inflated
value-at-risk and an infinite conditional tail expectation,
and that these risk measures remain stable if the largest
claims are trimmed or get very small weights,
although this reduces the efficiency.

\vspace{4mm}

{\bf\em Keywords\/}.
{\sloppy
Asymptotic normality;
Conditional tail expectation;
Enriched truncated exponentiated generalized family;
Heavy-tailed losses;
Influence function;
Kumaraswamy distribution;
$L$-estimation;
Robustness;
Value-at-risk.
\par}
\end{quote}

\newpage

{
\setlength{\cftbeforesecskip}{5pt}
\setlength{\cftbeforesubsecskip}{3pt}
\tableofcontents

\newpage

}

\baselineskip 6.00mm
\pagenumbering{arabic}
\setcounter{page}{1}

\section{Introduction}
\label{sec:Intro}

Claim severity models are used in insurance for pricing,
reserving,
and the computation of risk measures;
see,
e.g.,
\citet[Chapter~1]{MR3890025}.
Insurance loss data are right-skewed and frequently
heavy-tailed,
and a few very large claims can dominate the sample;
see,
e.g.,
\citet{MR2108013}.
Maximum likelihood estimation (MLE) is asymptotically
efficient if the assumed model is correct,
as shown in \citet[Chapter~8]{MR1652247},
but the fitted model can change substantially if one or a
few claims are extreme or recorded in error,
as illustrated by \citet{MR2497558}.
For heavy-tailed severity models,
this has a direct effect on the risk measures.
If the estimated tail index falls below the value at which
the mean becomes infinite,
then the conditional tail expectation (CTE) of the fitted
model is infinite,
too.
For example,
if the largest of the
\(
50
\)
Norwegian fire claims considered in
Section~\ref{sec:RealData} is replaced by an extreme value,
then the MLE of the tail parameter moves from
\(
1.77
\)
to
\(
0.26
\),
and the estimated CTE is no longer finite.

The general theory of robust estimation goes back to
\citet{MR0161415} and \citet{MR0301858};
see \citet{MR829458},
\citet{MR2488795},
and \citet{MR2238141} for book-length treatments.
In the actuarial literature,
robust and efficient fitting has been investigated for
Pareto models by \citet{MR2035058} and for lognormal models
by \citet{MR1987777}.
Many of the robust procedures for claim severity are
\(
L
\)-estimators,
that is,
linear combinations of functions of order statistics;
see \citet{MR203874},
\citet{MR0373152},
and \citet{MR1049304}.
In particular,
the method of trimmed moments (MTM) of \citet{MR2497558} and
the method of winsorized moments (MWM) of \citet{MR3758788}
are well established for ground-up loss data,
and they have been extended to truncated and censored data
by \citet{MR4263275},
\citet{pb22},
and \citet{MR4712558};
see also \citet{MR4885105} for computational formulas of
their asymptotic variances.
MTM disregards a fixed proportion of the smallest and the
largest observations,
whereas MWM replaces them by the boundary values.
As an alternative to these piecewise constant weights,
\citet{MR4943111} proposed to weight the order statistics by
a Kumaraswamy density,
so that the weights vary smoothly over the entire sample,
and developed the approach for Pareto,
lognormal,
and Fr{\'e}chet models.
However,
the asymptotic normality there was stated by referring to
\citet[Remark~9]{MR203874} without verifying its
conditions,
and it was not determined for which weights the asymptotic
variance is finite or the influence function is bounded.
Other robust approaches include the weighted likelihood
estimators of \citet{MR4477474} and \citet{MR4856659},
and the quantile least squares estimators of
\citet{MR4911846} and \citet{ap26}.

Besides the estimation method,
the choice of the severity model itself is important.
The composite lognormal-Pareto model of \citet{MR2188658} is
one of the common choices for insurance losses.
Recently,
\citet{dc25} introduced the enriched truncated
exponentiated generalized (ETE-G) family of distributions,
which adds an enrichment parameter
\(
\beta
\)
to a baseline distribution truncated at its median
\(
\theta
\).
With a log-logistic baseline we get the enriched truncated
exponentiated log-logistic (ETELL) distribution,
which includes the Pareto distribution as a special case,
and with a lognormal baseline we get the enriched truncated
exponentiated lognormal (ETELN) distribution.
\citet{dc25} fitted several members of the family by MLE to
the Norwegian fire insurance claims and found that the
ETELL model gives the closest fit to the largest claims.
They also showed that the MLE exists,
and that it is unique if
\(
|\beta| < 1
\).
But,
to the best of our knowledge,
the sensitivity of these fitted models to extreme claims has
not been investigated yet,
and no alternative estimator is available for any member of
the family.

Motivated by this,
the purpose of this paper is to develop Kumaraswamy-weighted
\(
L
\)-estimators
for the ETELL and ETELN distributions and to investigate
their robustness.
The mean of an ETELL distribution is finite only if its tail
parameter is greater than one,
but all the moments of an ETELN distribution are finite.
Therefore,
the two models together cover both cases of interest.
The main contributions of this paper are as follows.

\vspace{-0.45cm} 

\begin{enumerate}
\setlength{\itemsep}{-1.00pt}
\item
For both models,
the estimator of the tail parameter has a closed form,
and the other parameter is found by solving a single
equation.
We show that this equation has at most one solution for all
\(
\beta \le \beta^{*} \approx 3.72
\),
and we establish the asymptotic normality of the
estimators after verifying the required conditions.

\item
We show that the asymptotic variance is finite if and only
if
\(
b > 1/2
\),
and that the influence function is bounded if and only if
\(
b > 1
\),
where
\(
b
\)
is the Kumaraswamy parameter which controls the weights of
the largest claims.
The same holds for the estimated value-at-risk.

\item
We derive the exact effect of a single extreme claim on the
estimators.
It is governed by the weight of the largest claim,
which is of order
\(
n^{-b}
\).
Thus,
a bounded influence function alone does not protect a small
sample from a single extreme claim.

\item
Based on these results,
we provide guidance for selecting the weights,
and we compare the proposed estimators with MLE and MTM,
both via simulation and on the Norwegian fire claims.
\end{enumerate}

\vspace{-0.45cm}

The remainder of the paper is organized as follows.
In Section~\ref{sec:ETG},
we review the ETE-G family along with the corresponding risk
measures and MLE.
In Section~\ref{sec:LEst},
we develop the
\(
L
\)-estimators,
show when the solution is unique,
and establish their asymptotic distribution and efficiency.
Section~\ref{sec:Robust} is devoted to the robustness
properties of the estimators.
Section~\ref{sec:SimStudy} summarizes a simulation study,
and the Norwegian fire claims are analyzed in
Section~\ref{sec:RealData}.
Concluding remarks are offered in
Section~\ref{sec:Conclusion}.
The longer proofs are given in Appendix~\ref{app:Proofs}.
An alternative estimation strategy is investigated in
Appendix~\ref{sec:StratII},
the effect of the normalization of the weights in
Appendix~\ref{sec:NormSmallA},
and simulations for
\(
b \le 1/2
\)
in Appendix~\ref{sec:Rate}.
The computational details and additional numerical results
are provided in Appendices~\ref{sec:Comp} and
\ref{sec:Extra},
respectively.

\section{ETE-G models}
\label{sec:ETG}

In this section,
we review the ETE-G family of \cite{dc25} and the two
members considered in this paper.
We then define the risk measures and summarize the MLE,
which is the benchmark for the
\(
L
\)-estimators
of Section~\ref{sec:LEst}.

\subsection{The ETE-G family}

Let
\(
G
\)
be a continuous baseline cdf on
\(
(0, \infty)
\)
with median
\(
\theta > 0
\),
that is,
\(
G(\theta) = 1/2
\).
Following \cite{dc25},
the cdf,
pdf,
and quantile function of the ETE-G family are,
respectively,
given by
\begin{align}
\label{eqn:ETG_cdf1}
F(x)
& =
\dfrac{2^{\beta} - \left[ G(x) \right]^{-\beta}}{2^{\beta} - 1},
\quad
f(x)
=
\dfrac{\beta \, g(x) \left[ G(x) \right]^{-(\beta+1)}}{2^{\beta} - 1},
\quad
x > \theta,
\
\beta \in \R \setminus \{0\}, \\
\label{eqn:ETG_Q1}
Q(u)
& =
F^{-1}(u)
=
G^{-1}
\lp
\pi_{\beta}(u)
\rp,
\quad
\pi_{\beta}(u)
:=
\left[
2^{\beta} - \lp 2^{\beta} - 1 \rp u
\right]^{-1/\beta},
\quad
0 < u < 1,
\end{align}
where
\(
g = G'
\).
Throughout the paper,
we write
\(
\ol{u} := 1 - u
\)
for
\(
0 \le u \le 1
\)
and
\begin{align}
\label{eqn:cbeta1}
\eta_{\beta}
& :=
\dfrac{2^{\beta} - 1}{\beta}
\
\mbox{ for }
\beta \ne 0,
\quad
\mbox{and}
\quad
\eta_{0}
:=
\log{2}.
\end{align}
Clearly,
\(
\eta_{\beta} > 0
\)
for all
\(
\beta \in \R
\).
For
\(
\beta = 0
\),
we define
\(
F
\)
and
\(
\pi_{0}
\)
as the limits of Eqs.~\eqref{eqn:ETG_cdf1} and
\eqref{eqn:ETG_Q1} as
\(
\beta \to 0
\),
that is,
\(
F(x) = 1 + \log G(x)/\log{2}
\)
and
\(
\pi_{0}(u) = 2^{-\ol{u}}
\).
As in \cite{dc25},
we treat the threshold
\(
\theta
\)
as known,
and it plays the role of a deductible or a reporting
threshold.
Note that
\(
\pi_{\beta}
\)
is strictly increasing with
\(
\pi_{\beta}(0) = 1/2
\)
and
\(
\pi_{\beta}(1) = 1
\),
so the support of the ETE-G distribution is
\(
(\theta, \infty)
\).

We consider baseline distributions of the form
\(
G(x) = G_{0} \lp \alpha \log(x/\theta) \rp
\)
with
\(
\alpha > 0
\),
where
\(
G_{0}
\)
is a continuous and parameter-free cdf on
\(
\R
\)
whose distribution is symmetric about zero.
Thus,
\(
G_{0}(0) = 1/2
\),
and hence
\(
\theta
\)
is the median of
\(
G
\).
With two different choices of
\(
G_{0}
\),
we get the following two models.
\begin{itemize}
\item
\textbf{ETELL}\(
(\alpha, \beta, \theta)
\):
Here
\(
G_{0}(z) = (1 + e^{-z})^{-1}
\)
is the standard logistic cdf.
So,
\(
G
\)
is log-logistic and
\begin{align}
\label{eqn:ETELL_cdf1}
F(x)
& =
\dfrac{2^{\beta} - \left[ 1 + (\theta/x)^{\alpha} \right]^{\beta}}
{2^{\beta} - 1},
\quad
Q(u)
=
\theta
\lp
\left[ 2^{\beta} - (2^{\beta} - 1) u \right]^{1/\beta} - 1
\rp^{-1/\alpha}.
\end{align}
\item
\textbf{ETELN}\(
(\alpha, \beta, \theta)
\):
Here
\(
G_{0} = \Phi
\)
is the standard normal cdf.
So,
\(
G
\)
is lognormal and
\begin{align}
\label{eqn:ETELN_cdf1}
F(x)
& =
\dfrac{2^{\beta} - \left[ \Phi \lp \alpha \log(x/\theta) \rp \right]^{-\beta}}
{2^{\beta} - 1},
\quad
Q(u)
=
\theta
\exp
\lp
\alpha^{-1}
\Phi^{-1}
\lp
\pi_{\beta}(u)
\rp
\rp.
\end{align}
\end{itemize}

For the ETELL model,
\(
\beta = 1
\)
gives the single-parameter Pareto distribution
\(
F(x) = 1 - (\theta/x)^{\alpha}
\),
and
\(
\beta = -1
\)
gives the new Pareto distribution of \cite{bsf16},
as mentioned by \cite[Section~2.1]{dc25}.
Further,
from Eq.~\eqref{eqn:ETELL_cdf1},
it follows that
\begin{align}
\label{eqn:ETELL_Tail1}
1 - F(x)
& =
\dfrac{\left[ 1 + (\theta/x)^{\alpha} \right]^{\beta} - 1}{2^{\beta} - 1}
\sim
\dfrac{1}{\eta_{\beta}}
\lp \dfrac{\theta}{x} \rp^{\alpha},
\quad
\mbox{as }
x \to \infty.
\end{align}
Here and throughout the paper,
the symbol
\(
\sim
\)
between two functions means that their ratio converges to
one in the stated limit.
Thus,
the right tail is regularly varying with index
\(
-\alpha
\),
and
\(
\E[X^{k}] < \infty
\)
if and only if
\(
k < \alpha
\),
as also noted by \citet[Section~3]{dc25}.
In particular,
the mean is finite if and only if
\(
\alpha > 1
\).
On the other hand,
for the ETELN model,
Eq.~\eqref{eqn:ETELN_cdf1} gives
\(
1 - F(x)
\sim
\eta_{\beta}^{-1} \lp 1 - \Phi(\alpha \log(x/\theta)) \rp
\),
so the model inherits the lognormal tail of its baseline and
all the moments are finite.

The following representation is used throughout the paper.
Since
\(
G(x) = G_{0}(\alpha \log(x/\theta))
\)
gives
\(
G^{-1}(p) = \theta \exp \lp G_{0}^{-1}(p)/\alpha \rp
\),
it follows directly from Eq.~\eqref{eqn:ETG_Q1} and the
properties of
\(
\pi_{\beta}
\)
mentioned above.

\begin{lemma}
\label{lemma:Rep1}
Let
\(
X
\)
follow an ETE-G distribution with
\(
G(x) = G_{0}(\alpha \log(x/\theta))
\),
where
\(
\alpha > 0
\)
and
\(
G_{0}
\)
is a continuous cdf with
\(
G_{0}(0) = 1/2
\),
which is strictly increasing on
\(
\{z : 0 < G_{0}(z) < 1\}
\).
For
\(
0 < u < 1
\),
define
\(
Y_{\beta}(u)
:=
G_{0}^{-1} \lp \pi_{\beta}(u) \rp.
\)
Then,
\(
Y_{\beta}
\)
is strictly increasing with
\(
Y_{\beta}(0+) = 0
\),
it does not depend on
\(
\alpha
\)
or
\(
\theta
\),
and
\begin{align}
\label{eqn:Rep2}
Q(u)
& =
\theta
\exp \lp Y_{\beta}(u)/\alpha \rp,
\quad
\mbox{that is,}
\quad
\log(X/\theta)
\stackrel{d}{=}
Y_{\beta}(U)/\alpha,
\end{align}
where
\(
U
\)
is uniform on
\(
(0,1)
\).
\end{lemma}

Clearly,
\(
Y_{\beta} = \log \lp \pi_{\beta}/(1 - \pi_{\beta}) \rp
\)
for the ETELL and
\(
Y_{\beta} = \Phi^{-1}(\pi_{\beta})
\)
for the ETELN model,
and in both cases
\(
Y_{\beta}(1-) = \infty
\).
From Lemma~\ref{lemma:Rep1},
it follows that
\(
1/\alpha
\)
is a scale parameter and
\(
\beta
\)
is a shape parameter of
\(
\log(X/\theta)
\).
This separation simplifies the computation of the proposed
\(
L
\)-estimators
of Section~\ref{sec:LEst}.

\subsection{Risk measures}
\label{sec:Risk}

Let
\(
X
\)
be a continuous loss random variable with quantile function
\(
Q
\).
For
\(
0 < p < 1
\),
the value-at-risk (VaR) and the CTE,
also called tail value-at-risk,
are defined as in \citet[Chapter~3]{MR3890025} by
\begin{align}
\label{eqn:VaR_ETG1}
\mbox{VaR}_{p}[X]
& =
Q(p)
=
\theta \exp
\lp
\dfrac{Y_{\beta}(p)}{\alpha}
\rp,
\quad
\mbox{CTE}_{p}[X]
=
\dfrac{1}{\ol{p}} \int_{p}^{1} Q(u) \, du
=
\dfrac{\theta}{\ol{p}}
\int_{p}^{1}
\exp
\lp
\dfrac{Y_{\beta}(u)}{\alpha}
\rp du,
\end{align}
where the second equalities follow from
Lemma~\ref{lemma:Rep1}.
From Eq.~\eqref{eqn:ETELL_Tail1},
the CTE of the ETELL model is finite if and only if
\(
\alpha > 1
\),
and it increases without bound as
\(
\alpha
\)
decreases to one.
For the ETELN model,
it is finite for all
\(
\alpha > 0
\).

\subsection{Maximum likelihood estimation}
\label{sec:MLE}

Let
\(
X_{1}, \ldots, X_{n}
\)
be an iid sample from the ETELL or the ETELN model with
known
\(
\theta
\).
Define
\(
L_{i} := \log(X_{i}/\theta)
\),
\(
Z_{i} := \alpha L_{i}
\),
and
\(
\xi_{\beta}
:=
\beta^{-1} - 2^{\beta} (\log{2})/(2^{\beta} - 1)
\),
and let
\(
\phi
\)
be the standard normal pdf.
Then,
the score functions for the ETELL model,
as in \cite[Eqs.~(4.2)--(4.3)]{dc25},
are
\begin{align*}
\dfrac{\partial \LogL}{\partial \alpha}
& =
\sum_{i=1}^{n}
\left[
\dfrac{1}{\alpha}
-
L_{i}
-
(\beta - 1)
\dfrac{L_{i} \, e^{-Z_{i}}}{1 + e^{-Z_{i}}}
\right],
\quad
\dfrac{\partial \LogL}{\partial \beta}
=
\sum_{i=1}^{n}
\left[
\xi_{\beta}
+
\log
\lp
1 + e^{-Z_{i}}
\rp
\right],
\end{align*}
and similarly,
for the ETELN model,
it follows that
\begin{align*}
\dfrac{\partial \LogL}{\partial \alpha}
& =
\sum_{i=1}^{n}
\left[
\dfrac{1}{\alpha}
-
Z_{i} L_{i}
-
(\beta + 1)
\dfrac{\phi(Z_{i})}{\Phi(Z_{i})} L_{i}
\right],
\quad
\dfrac{\partial \LogL}{\partial \beta}
=
\sum_{i=1}^{n}
\left[
\xi_{\beta}
-
\log \Phi(Z_{i})
\right].
\end{align*}
\cite[Theorem~4.1]{dc25} established that the MLE exists for
the ETELL model and that it is unique if
\(
|\beta| < 1
\).
Let
\(
\mathcal{S}_{j}(X_{i})
\),
\(
j \in \{\alpha, \beta\}
\),
be the
\(
i
\)-th
summand of the corresponding score function.
Then,
under the regularity conditions of
\cite[Theorem~5.39]{MR1652247},
we have
\begin{align}
\label{eqn:MLE_AN1}
\wh{\bm{\vartheta}}_{\mbox{\tiny MLE}}
& :=
\lp
\wh{\alpha}_{\mbox{\tiny MLE}},
\wh{\beta}_{\mbox{\tiny MLE}}
\rp
\sim
\mathcal{AN}
\lp
(\alpha, \beta),
\dfrac{1}{n} \,
\mathcal{I}^{-1}(\alpha, \beta)
\rp,
\quad
\mathcal{I}_{jk}
=
\int_{0}^{1}
\mathcal{S}_{j}(Q(u)) \,
\mathcal{S}_{k}(Q(u))
\, du,
\end{align}
where
\(
\mathcal{AN}
\)
stands for "asymptotically normal",
as in \citet[Section~1.5.5]{MR595165},
and
\(
\mathcal{I}
\)
is the Fisher information matrix for a sample of size one.
The entries of
\(
\mathcal{I}
\)
for the ETELL model are derived in \cite[Section~4.2]{dc25}.
In particular,
\(
\mathcal{I}_{\beta \beta}
=
\beta^{-2} - 2^{\beta} (\log{2})^{2}/(2^{\beta} - 1)^{2}
\),
and this holds for the ETELN model as well,
since
\(
\mathcal{S}_{\beta}(X) = \xi_{\beta} - \log G(X)
\)
and the distribution of
\(
G(X)
\)
does not depend on the baseline
\(
G
\).
The remaining entries are evaluated numerically.

\section{{\em L}-estimation}
\label{sec:LEst}

In this section,
we follow the framework of \cite{MR4943111} and develop the
\(
L
\)-estimators
for the ETELL and ETELN models.
Since there are two parameters,
\(
\alpha
\)
and
\(
\beta
\),
to be estimated,
we need two different
\(
L
\)-moments.
For this,
we use two different transformations of the data with a
common weight function.
The other possibility,
that is,
a single transformation with two different weight functions,
is investigated in Appendix~\ref{sec:StratII},
but it has no advantage in terms of efficiency and is less
convenient in terms of robustness.
The proofs of
Propositions~\ref{prop:Unique1}--\ref{prop:RootN1} and Theorems~\ref{thm:CondS1}--\ref{thm:IF1}
of this section and Section~\ref{sec:Robust} are given in
Appendix~\ref{app:Proofs}.

\subsection{{\em L}-moments and weight functions}
\label{sec:LEst_General}

Let
\(
X_{1:n} \le \cdots \le X_{n:n}
\)
be the order statistics of an iid sample from
\(
F(\cdot \, | \, \bm{\vartheta})
\),
where
\(
\bm{\vartheta} = (\alpha, \beta)
\)
is to be estimated and
\(
\theta
\)
is known.
Let
\(
J : (0,1) \to \R_{\ge 0}
\)
be a weights-generating function with
\(
\int_{0}^{1} J(u) \, du = 1
\).
Then,
the sample and population
\(
L
\)-moments
are,
respectively,
given by
\begin{align}
\label{eqn:SLM1}
\wh{\mu}_{j}
& :=
\sum_{i=1}^{n}
w_{i} \,
h_{j}(X_{i:n}),
\quad
w_{i}
:=
J \lp \frac{i}{n+1} \rp
\lp
\sum_{k=1}^{n} J \lp \frac{k}{n+1} \rp
\rp^{-1},
\\
\label{eqn:PLM1}
\mu_{j}
& \equiv
\mu_{j}(\bm{\vartheta})
:=
\int_{0}^{1}
J(u) \, H_{j}(u) \, du,
\quad
H_{j} := h_{j} \circ Q,
\quad
j = 1, 2,
\end{align}
where the transformation functions
\(
h_{j}
\)
are chosen for mathematical convenience,
as in \cite{MR2497558}.
For both models,
we choose
\begin{align}
\label{eqn:hFun1}
h_{1}(x)
& =
\log(x/\theta)
\quad
\mbox{and}
\quad
h_{2}(x)
=
\left[
\log(x/\theta)
\right]^{2}.
\end{align}
Then,
the
\(
L
\)-estimator
\(
\wh{\bm{\vartheta}}_{\mbox{\tiny L}}
\)
is the solution of the system of equations
\(
\mu_{j}(\bm{\vartheta}) = \wh{\mu}_{j}
\),
\(
j = 1, 2
\).

\begin{note}
\label{note:Norm1}
The weights
\(
w_{i}
\)
in Eq.~\eqref{eqn:SLM1} add up to one.
In contrast,
\cite{MR4943111} used the weights
\(
n^{-1} J(i/(n+1))
\),
for which
\(
\wh{\mu}_{2} - \wh{\mu}_{1}^{2}
\)
can be negative and then the system of equations does not
have a solution
(see Note~1 there).
With the normalized weights,
it is clear that
\begin{align*}
\wh{\Delta}
& :=
\wh{\mu}_{2} - \wh{\mu}_{1}^{2}
=
\sum_{i=1}^{n}
w_{i}
\lp
h_{1}(X_{i:n}) - \wh{\mu}_{1}
\rp^{2}
>
0,
\end{align*}
with probability one,
for all
\(
n \ge 2
\).
\qed
\end{note}

As in \cite{MR4943111},
we choose
\(
J
\)
to be the Kumaraswamy density,
introduced by \citet{pk80} and studied by \citet{MR2655540},
\begin{align}
\label{eqn:KumDen1}
J(u)
& \equiv
J(u; a, b)
=
a \, b \, u^{a-1} \lp 1 - u^{a} \rp^{b-1},
\quad
0 < u < 1,
\quad
a, b > 0,
\end{align}
and we simply write
\(
J(a,b)
\)
for this weight function.
Clearly,
\(
J(u) \sim a b \, u^{a-1}
\)
as
\(
u \to 0
\),
and
\begin{align}
\label{eqn:KumTail1}
J(u; a, b)
& \sim
a^{b} \, b \, \ol{u}^{\, b - 1},
\quad
\mbox{as }
u \to 1.
\end{align}
Thus,
the parameter
\(
a
\)
controls the weights of the smallest order statistics and
the parameter
\(
b
\)
controls the weights of the largest ones.
If
\(
b > 1
\),
then the weights decrease to zero at the largest order
statistics,
and if
\(
b < 1
\),
then they increase without bound.
The uniform weight
\(
J(1,1)
\)
gives the ordinary moments of
\(
h_{j}(X)
\),
and the resulting estimator is the logarithmic method of
moments,
which is investigated by \cite{MR4801492} for the
Fr{\'e}chet distribution.
The shapes of
\(
J(a,b)
\)
are displayed in \cite[Figures~1--2]{MR4943111}.

For comparison,
we also consider the upper-trimmed weight
\(
J_{\delta}(u)
=
\ID \{u < \ol{\delta}\}/\ol{\delta}
\)
with
\(
0 < \delta < 1
\),
where
\(
\ID \{ \cdot \}
\)
is the indicator function.
With this weight function,
we get an MTM estimator of \cite{MR2497558} with the upper
trimming proportion
\(
\delta
\),
and we denote it by
MTM\(
(\delta)
\).

\subsection{Estimation of \texorpdfstring{{\boldmath$\alpha$}}{alpha} and \texorpdfstring{{\boldmath$\beta$}}{beta}}
\label{sec:StratI}

From Lemma~\ref{lemma:Rep1} and Eq.~\eqref{eqn:hFun1},
we have
\(
H_{1} = Y_{\beta}/\alpha
\)
and
\(
H_{2} = Y_{\beta}^{2}/\alpha^{2}
\).
Thus,
the population
\(
L
\)-moments
are
\begin{align}
\label{eqn:StratI_mu1}
\mu_{1}
& =
\dfrac{m_{1}(\beta)}{\alpha}
\quad
\mbox{and}
\quad
\mu_{2}
=
\dfrac{m_{2}(\beta)}{\alpha^{2}},
\quad
\mbox{where}
\quad
m_{k}(\beta)
:=
\int_{0}^{1}
J(u) \, Y_{\beta}^{k}(u) \, du,
\quad
k = 1, 2.
\end{align}
Define
\(
v(\beta) := m_{2}(\beta) - m_{1}^{2}(\beta)
\),
which is positive since it is the variance of
\(
Y_{\beta}(V)
\),
where
\(
V
\)
has density
\(
J
\).
Then,
the ratio
\begin{align}
\label{eqn:kappa1}
\kappa(\beta)
& :=
\dfrac{\mu_{1}}{\sqrt{\mu_{2} - \mu_{1}^{2}}}
=
\dfrac{m_{1}(\beta)}{\sqrt{v(\beta)}}
\end{align}
does not depend on
\(
\alpha
\).
With
\(
\wh{\Delta}
\)
as in Note~\ref{note:Norm1} and
\(
\wh{\kappa} := \wh{\mu}_{1}/\sqrt{\wh{\Delta}}
\),
the
\(
L
\)-estimators
of
\(
\beta
\)
and
\(
\alpha
\)
are therefore found by solving
\begin{align}
\label{eqn:StratI_est1}
\kappa \lp \wh{\beta}_{\mbox{\tiny L}} \rp
& =
\wh{\kappa},
\quad
\mbox{and then}
\quad
\wh{\alpha}_{\mbox{\tiny L}}
=
\sqrt{
v \lp \wh{\beta}_{\mbox{\tiny L}} \rp
\big/ \,
\wh{\Delta}
}.
\end{align}
That is,
we need to solve only one nonlinear equation in
\(
\beta
\),
and
\(
\wh{\alpha}_{\mbox{\tiny L}} > 0
\)
follows explicitly.

Now,
with
\(
m_{k}' = d m_{k}/d \beta
\),
the Jacobian matrix of the population
\(
L
\)-moments
takes the form
\begin{align}
\label{eqn:StratI_M1}
\bm{M}
& :=
\left[
\dfrac{\partial \mu_{j}}{\partial \vartheta_{k}}
\right]_{j,k=1}^{2}
=
\begin{bmatrix}
- m_{1}/\alpha^{2} & m_{1}'/\alpha \\[3pt]
- 2 m_{2}/\alpha^{3} & m_{2}'/\alpha^{2}
\end{bmatrix}
\quad
\mbox{with}
\quad
\det(\bm{M})
=
\dfrac{2 \, v(\beta)^{3/2} \, \kappa'(\beta)}{\alpha^{4}}.
\end{align}
So,
\(
\bm{D} := \bm{M}^{-1}
\)
exists if and only if
\(
\kappa'(\beta) \neq 0
\).
Further,
the derivatives of
\(
H_{1}
\)
and
\(
H_{2}
\)
are given by
\begin{align}
\label{eqn:Yprime1}
H_{1}'
& =
\dfrac{Y_{\beta}'}{\alpha},
\quad
H_{2}'
=
\dfrac{2 Y_{\beta} Y_{\beta}'}{\alpha^{2}},
\quad
\mbox{where}
\quad
Y_{\beta}'(u)
=
\dfrac{\pi_{\beta}'(u)}{G_{0}' \lp Y_{\beta}(u) \rp}
\quad
\mbox{and}
\quad
\pi_{\beta}'(u)
=
\eta_{\beta}
\left[
\pi_{\beta}(u)
\right]^{\beta + 1}.
\end{align}

Equation~\eqref{eqn:StratI_est1} has at most one solution if
\(
\kappa
\)
is strictly monotone.
From Eq.~\eqref{eqn:kappa1},
\(
\kappa
\)
depends on the weight function
\(
J
\)
through
\(
m_{1}
\)
and
\(
v
\),
but the following condition involves only
\(
Y_{\beta}
\),
and it is sufficient for any weight function
\(
J
\)
with finite
\(
m_{2}
\).

{\bf Condition (S).}
Let
\(
\mathcal{B} 
\subseteq \R
\)
be an interval.
For all
\(
\beta < \beta'
\)
in
\(
\mathcal{B}
\),
the ratio
\(
Y_{\beta'}(u)/Y_{\beta}(u)
\)
is nondecreasing in
\(
u \in (0,1)
\).
That is,
\(
Y_{\beta}(U)
\)
is smaller than
\(
Y_{\beta'}(U)
\)
in the star-shaped order of
\citet[Section~4.B]{MR2265633}.

\begin{prop}[Monotonicity of $\kappa$]
\label{prop:Unique1}
Assume that Condition (S) holds on
\(
\mathcal{B}
\).
Then,
for any weight function
\(
J
\)
which is a density on
\(
(0,1)
\)
with
\(
m_{2}(\beta) < \infty
\)
on
\(
\mathcal{B}
\),
\(
\kappa(\beta)
\)
is strictly decreasing on
\(
\mathcal{B}
\),
and hence Eq.~\eqref{eqn:StratI_est1} has at most one
solution in
\(
\mathcal{B}
\).

\end{prop}

\begin{thm}[Range of Condition (S)]
\label{thm:CondS1}
Let
\(
\beta^{*} \approx 3.718
\)
be the unique positive root of
\(
2^{\beta} - 1 = \beta (\beta + 1) \log{2}
\).
Then,
for both the ETELL and the ETELN models,
Condition (S) holds on
\(
\mathcal{B} = (-\infty, \beta^{*}]
\),
but not on any larger interval.

\end{thm}

For the second part,
from Eq.~\eqref{eqn:Yprime1} and
\(
G_{0}''(0) = 0
\),
as
\(
u \to 0
\),
we have
\begin{align*}
Y_{\beta}(u)
& =
Y_{\beta}'(0) \, u
\lp
1 + \dfrac{\omega_{\beta}}{2} \, u + o(u)
\rp
\quad
\mbox{with}
\quad
\omega_{\beta}
:=
\dfrac{\pi_{\beta}''(0)}{\pi_{\beta}'(0)}
=
\lp 1 + \dfrac{1}{\beta} \rp
\lp 1 - 2^{- \beta} \rp,
\end{align*}
where \( \omega_0 = \log 2 \) by continuity.
Thus, Condition~(S) requires \( \omega_\beta \)
to be nondecreasing,
but it starts decreasing at \( \beta = \beta^* \).
For even larger
\(
\beta
\),
\(
\kappa
\)
is no longer monotone,
and two values of
\(
\beta
\)
can solve Eq.~\eqref{eqn:StratI_est1}.

For this reason,
we restrict the parameter space to
\(
\beta \in [-15, 3.5]
\),
which is inside
\(
(-\infty, \beta^{*}]
\),
and we assume that the true
\(
\beta
\)
is an interior point with
\(
\kappa'(\beta) \ne 0
\),
which we also checked numerically.
Then,
Eq.~\eqref{eqn:StratI_est1} has a solution in this interval
with probability tending to one.
For a given sample,
a solution does not need to exist.
In this case,
we take the value of
\(
\beta
\)
which minimizes
\(
|\kappa(\beta) - \wh{\kappa}|
\)
on
\(
[-15, 3.5]
\),
and we indicate such cases in the numerical results.
If the true
\(
\beta
\)
is greater than
\(
3.5
\),
then the restricted estimators are not consistent.
For example,
for the ETELL model with
\(
\beta = 5
\)
and
\(
J(1.3, 1.6)
\),
\(
\wh{\alpha}/\alpha
\)
converges to
\(
1.31
\).

\subsection{Asymptotic properties}
\label{sec:AsympDist}

For
\(
0 < t < 1
\)
and
\(
j = 1, 2
\),
define
\begin{align}
\label{eqn:psiFun1}
\psi_{j}(t)
& :=
\int_{0}^{t}
u \, J(u) \, H_{j}'(u) \, du
-
\int_{t}^{1}
\ol{u} \, J(u) \, H_{j}'(u) \, du.
\end{align}
Then,
\(
IF(x; \mu_{j}, F) = \psi_{j}(F(x))
\)
is the influence function of
\(
\mu_{j}
\);
see,
e.g.,
\citet[Chapter~8]{MR595165}.
It is used below to express the asymptotic covariance
matrix and,
in Section~\ref{sec:Robust},
the influence function of the
\(
L
\)-estimators.
\cite{MR4943111} stated the asymptotic normality of the
\(
L
\)-moments
by referring to \cite[Remark~9]{MR203874},
but the conditions there need to be verified for each pair
\(
(J, H_{j})
\).
This is not immediate,
because
\(
J(a,b)
\)
is unbounded if
\(
a < 1
\)
or
\(
b < 1
\),
and
\(
H_{j}(u) \to \infty
\)
as
\(
u \to 1
\).
Thus,
with the help of \cite{MR0301846},
we have the following result.

\begin{thm}[Asymptotic normality]
\label{thm:CGJ1}
Consider the ETELL or the ETELN model with
\(
\alpha > 0
\),
\(
\beta \in \R
\),
and
\(
\theta > 0
\),
and let
\(
J = J(a,b)
\)
with
\(
a > 1/2
\)
and
\(
b > 1/2
\).
Then,
\(
\sqrt{n} \lp \wh{\bm{\mu}} - \bm{\mu} \rp
\)
converges in distribution to the bivariate normal random
vector with mean
\(
\bm{0}
\)
and covariance matrix
\(
\bm{\Sigma} = [\sigma_{jk}]_{j,k=1}^{2}
\),
where
\begin{align}
\label{eqn:Sigma1}
\sigma_{jk}
& =
\int_{0}^{1} \int_{0}^{1}
J(v) J(w) K(v,w) \, dH_{j}(v) \, dH_{k}(w)
=
\int_{0}^{1}
\psi_{j}(t) \, \psi_{k}(t) \, dt,
\end{align}
with
\(
K(v,w) := \min\{v, w\} - vw
\).

\end{thm}

In Theorem~\ref{thm:CGJ1},
the condition
\(
a > 1/2
\)
is needed only because of the normalization of the weights,
and the case
\(
a \le 1/2
\)
is discussed in Appendix~\ref{sec:NormSmallA}.

From Eqs.~\eqref{eqn:Sigma1} and \eqref{eqn:Yprime1},
the entries
\(
\sigma_{11}
\),
\(
\sigma_{12}
\),
and
\(
\sigma_{22}
\)
are proportional to
\(
\alpha^{-2}
\),
\(
\alpha^{-3}
\),
and
\(
\alpha^{-4}
\),
respectively,
with the constants depending only on
\(
\beta
\)
and
\(
J
\).

Now,
by the delta method of
\citet[Theorem~A, p.~122]{MR595165} and the
inverse function theorem,
it follows that
\begin{align}
\label{eqn:DeltaMethod1}
\wh{\bm{\vartheta}}_{\mbox{\tiny L}}
& \sim
\mathcal{AN}
\lp
\bm{\vartheta},
\dfrac{1}{n} \bm{S}_{\mbox{\tiny L}}
\rp,
\quad
\bm{S}_{\mbox{\tiny L}}
:=
\bm{D} \bm{\Sigma} \bm{D}^{\intercal},
\end{align}
where
\(
\bm{D} = \bm{M}^{-1}
\)
with
\(
\bm{M}
\)
given by Eq.~\eqref{eqn:StratI_M1},
provided that
\(
\kappa'(\beta) \neq 0
\).
This also holds for the restricted estimator of
Section~\ref{sec:StratI}.
The asymptotic performance of the
\(
L
\)-estimators
is measured via asymptotic relative efficiency (ARE) with
respect to MLE,
which for the two-parameter case is defined as in
\citet[Section~4.1]{MR595165} by
\begin{align}
\label{eqn:ARE1}
ARE
\lp
\wh{\bm{\vartheta}}_{\mbox{\tiny L}},
\wh{\bm{\vartheta}}_{\mbox{\tiny MLE}}
\rp
& =
\lp
\dfrac{\det \lp \mathcal{I}^{-1} \rp}
{\det \lp \bm{S}_{\mbox{\tiny L}} \rp}
\rp^{1/2}.
\end{align}

We now show that the condition
\(
b > 1/2
\)
in Theorem~\ref{thm:CGJ1} cannot be relaxed.

\begin{thm}[Finite asymptotic covariance]
\label{thm:FiniteVar1}
Consider the ETELL or the ETELN model with
\(
\alpha > 0
\),
\(
\beta \in \R
\),
and
\(
\theta > 0
\),
and let
\(
J = J(a,b)
\)
with
\(
a, b > 0
\).
Then,
the entries of
\(
\bm{\Sigma}
\),
defined by the double integral in Eq.~\eqref{eqn:Sigma1},
are all finite if and only if
\(
b > 1/2
\).

\end{thm}

That is,
only the parameter
\(
b
\)
matters,
and the value of
\(
a
\)
does not play any role.
It is important to note that numerical integration routines,
which truncate the integral in Eq.~\eqref{eqn:Sigma1} near
\(
u = 1
\),
return finite values even if
\(
b \le 1/2
\),
and hence misleading positive ARE values.
For this reason,
we compute all the integrals with the change of variable
\(
z = \log(u/\ol{u})
\),
which resolves
\(
\ol{u}
\)
down to about
\(
3 \times 10^{-20}
\);
see Appendix~\ref{sec:Comp}.

\begin{note}
\label{note:IME1}
The proof of Theorem~\ref{thm:FiniteVar1} uses only the
behavior of
\(
\log Q(u)
\)
near the endpoints of
\(
(0,1)
\).
Since
\(
\log Q(u)
\)
is of order
\(
\log(1/\ol{u})
\)
for the Pareto and Fr{\'e}chet models and of order
\(
\sqrt{\log(1/\ol{u})}
\)
for the lognormal model as
\(
u \to 1
\),
the asymptotic variances of the corresponding estimators of
\cite{MR4943111} are also infinite if
\(
b \le 1/2
\).
Thus,
the positive ARE values reported there for
\(
b \le 1/2
\)
are due to the truncation of the integrals.
More details,
including the case of small
\(
a
\),
are provided in Appendix~\ref{sec:NormSmallA}.
\qed
\end{note}

Theorem~\ref{thm:FiniteVar1} is about the asymptotic
variance,
but it does not say anything about the estimators themselves
if
\(
b \le 1/2
\).
The following result shows that,
for
\(
b < 1/2
\),
the estimators do not converge at the usual rate of
\(
1/\sqrt{n}
\).

\begin{prop}[Rate for $b < 1/2$]
\label{prop:RootN1}
Consider the ETELL or the ETELN model with
\(
\alpha > 0
\),
\(
\beta \in \R
\),
and
\(
\theta > 0
\),
and let
\(
J = J(a,b)
\)
with
\(
a > 0
\)
and
\(
0 < b < 1/2
\).
Then,
for
\(
j = 1, 2
\)
and for every
\(
M > 0
\),
we have the following results.
\begin{enumerate}[label=(\roman*)]
\item
\(
\Py \lp \sqrt{n} \, | \wh{\mu}_{j} - c_{n} | \le M \rp
\to
0
\)
for every sequence of real numbers
\(
\{c_{n}\}
\).

\item
\(
n \Var(\wh{\mu}_{j}) \to \infty
\)
as
\(
n \to \infty
\).

\item
The probability that the system of equations
\(
\bm{\mu}(\bm{\vartheta}') = \wh{\bm{\mu}}
\)
has a solution
\(
\bm{\vartheta}'
\)
with
\(
\sqrt{n} \, \| \bm{\vartheta}' - \bm{\vartheta} \| \le M
\)
converges to zero,
where
\(
\| \cdot \|
\)
is the Euclidean norm on
\(
\R^{2}
\).
\end{enumerate}

\end{prop}

The reason behind Proposition~\ref{prop:RootN1} is the
single largest claim.
Its weight is of order
\(
n^{-b}
\)
by Eq.~\eqref{eqn:KumTail1},
which is much larger than
\(
n^{-1/2}
\)
if
\(
b < 1/2
\).
For \( b < 1/2 \),
Proposition~\ref{prop:RootN1} rules out
root-\(n\) consistency of solutions to the
estimating equations.
In the boundary case
\(
b = 1/2
\),
the asymptotic variance is infinite,
but we do not investigate the limiting distribution of the
estimators.
Simulations for
\(
b \le 1/2
\)
are presented in Appendix~\ref{sec:Rate}.

From Eqs.~\eqref{eqn:Sigma1},
\eqref{eqn:StratI_M1},
and \eqref{eqn:Yprime1},
both
\(
\det(\bm{S}_{\mbox{\tiny L}})
\)
and
\(
\det(\mathcal{I}^{-1})
\)
are proportional to
\(
\alpha^{2}
\).
Therefore,
the ARE given by Eq.~\eqref{eqn:ARE1} does not depend on
\(
\alpha
\),
but it does depend on
\(
\beta
\).
The numerical values of the ARE for
\(
\beta = 0.5
\),
which is also used in the simulation study of
Section~\ref{sec:SimStudy},
are provided in Table~\ref{table:ARE_I}.
For \( b \le 1/2 \),
the asymptotic variance is infinite 
(Theorem~\ref{thm:FiniteVar1}),
and we report the ARE as zero by convention.

\begin{table}[hbt!]
\caption{$ARE \lp \wh{\bm{\vartheta}}_{\mbox{\tiny L}}, \wh{\bm{\vartheta}}_{\mbox{\tiny MLE}} \rp$
for selected values of $a$ and $b$ with $\beta = 0.5$ and
any $\alpha > 0$.}
\label{table:ARE_I}
\centering
\small
\begin{tabular}{c|ccccccc||ccccccc}
\hline
& \multicolumn{7}{c||}{ETELL, $b$}
& \multicolumn{7}{c}{ETELN, $b$} \\
\cline{2-15}
$a$ & $\le 0.5$ & 0.8 & 1.0 & 1.3 & 2.0 & 5.0 & 9.0
& $\le 0.5$ & 0.8 & 1.0 & 1.3 & 2.0 & 5.0 & 9.0 \\
\hline\hline
0.8 & 0 & .666 & .919 & .996 & .786 & .219 & .071 & 0 & .926 & \textbf{.997} & .924 & .646 & .165 & .052 \\
1.0 & 0 & .635 & .894 & \textbf{.998} & .838 & .284 & .110 & 0 & .906 & .995 & .948 & .702 & .217 & .082 \\
1.2 & 0 & .605 & .867 & .991 & .874 & .345 & .152 & 0 & .883 & .987 & .962 & .746 & .267 & .114 \\
2.0 & 0 & .506 & .759 & .923 & .926 & .530 & .315 & 0 & .788 & .925 & .959 & .839 & .428 & .244 \\
5.0 & 0 & .307 & .491 & .652 & .778 & .706 & .586 & 0 & .534 & .679 & .774 & .804 & .639 & .506 \\
\hline
\end{tabular}
\end{table}

As seen in Table~\ref{table:ARE_I},
the maximum efficiency is achieved if both
\(
a
\)
and
\(
b
\)
are close to one,
and the maximum values
\(
0.998
\)
for ETELL and
\(
0.997
\)
for ETELN indicate that almost nothing is lost compared to
MLE.
The two models behave differently if the weights emphasize
one of the tails.
For the heavy-tailed ETELL model,
it is less costly to emphasize the lower order statistics
than the upper ones,
for example,
\(
0.786
\)
for
\(
J(0.8, 2)
\)
versus
\(
0.506
\)
for
\(
J(2, 0.8)
\),
and the order is reversed for the ETELN model
(\(
0.646
\)
versus
\(
0.788
\)).
Further,
assigning very small weights to the upper order statistics
is expensive.
For instance,
with
\(
b = 9
\)
and
\(
a \le 1.2
\),
the ARE does not exceed
\(
0.152
\)
for either model.

\section{Robustness properties}
\label{sec:Robust}

In this section,
we investigate how the weight parameters
\(
a
\)
and
\(
b
\)
control the robustness of the
\(
L
\)-estimators.
The results of this section are mainly based on the behavior
of
\(
H_{j}'
\)
near
\(
u = 1
\).
From Lemma~\ref{lemma:HTail1} in Appendix~\ref{app:Proofs},
as
\(
u \to 1
\),
it follows that
\begin{align}
\label{eqn:HprimeTail1}
H_{1}'(u)
& \sim
\dfrac{1}{\alpha \, \ol{u}}
\
\mbox{ for ETELL},
\quad
H_{1}'(u)
\sim
\dfrac{1}{\alpha \, \ol{u} \sqrt{2 \log(1/\ol{u})}}
\
\mbox{ for ETELN},
\end{align}
and
\(
H_{2}' = 2 H_{1} H_{1}'
\)
for both models.

\subsection{Influence function and gross-error sensitivity}
\label{sec:IF}

The
\(
L
\)-estimator
\(
\wh{\bm{\vartheta}}_{\mbox{\tiny L}}
\)
is the solution of
\(
\bm{\mu}(\bm{\vartheta}) = \wh{\bm{\mu}}
\).
Thus,
if
\(
\bm{M}
\)
is nonsingular,
then by the chain rule for influence functions of
\citet[Section~4.2b, Eq.~(4.2.8)]{MR829458},
it follows that
\begin{align*}
IF(x; \wh{\bm{\vartheta}}_{\mbox{\tiny L}}, F)
& =
\bm{D} \, \bm{\psi}(F(x)),
\quad
\bm{\psi}
:=
(\psi_{1}, \psi_{2})^{\intercal},
\end{align*}
where
\(
\psi_{j}(F(x)) = IF(x; \mu_{j}, F)
\)
is given by Eq.~\eqref{eqn:psiFun1} and
\(
\bm{D} = \bm{M}^{-1}
\)
with
\(
\bm{M}
\)
given by Eq.~\eqref{eqn:StratI_M1}.
It is known from \cite{MR4943111} that the influence
function can be unbounded for some choices of
\(
(a,b)
\).
The following theorem provides the exact condition.

\begin{thm}[Bounded influence function]
\label{thm:IF1}
Consider the ETELL or the ETELN model with
\(
\alpha > 0
\),
\(
\beta \in \R
\),
and
\(
\theta > 0
\),
and let
\(
J = J(a,b)
\)
with
\(
a, b > 0
\).
Then,
the following statements hold.
\begin{enumerate}[label=(\roman*)]
\item
For
\(
j = 1, 2
\),
\(
IF(x; \mu_{j}, F)
\)
is a nondecreasing function of
\(
x
\)
with a finite value at
\(
x = \theta
\),
and it is bounded if and only if
\(
b > 1
\).

\item
For the ETELL model,
as
\(
x \to \infty
\),
\begin{align}
\label{eqn:IFrate1}
IF(x; \mu_{1}, F)
& =
\begin{cases}
a \log(x/\theta) + O(1), & b = 1, \\[5pt]
\dfrac{a^{b} \, b \, \eta_{\beta}^{1-b}}{\alpha (1 - b)}
\lp \dfrac{x}{\theta} \rp^{\alpha (1 - b)}
\lp 1 + o(1) \rp, & 0 < b < 1.
\end{cases}
\end{align}

\item
If 
\( 
\beta \in (-15,3.5)
\)
and 
\( 
\bm{M} 
\) 
is nonsingular,
then
\(
IF(x; \wh{\bm{\vartheta}}_{\mbox{\tiny L}}, F)
\)
is bounded if and only if
\(
b > 1
\).
If
\(
b \le 1
\),
then both of its components are unbounded.
\end{enumerate}

\end{thm}

\begin{figure}[hbt!]
\centering
\includegraphics[width=0.90\textwidth]{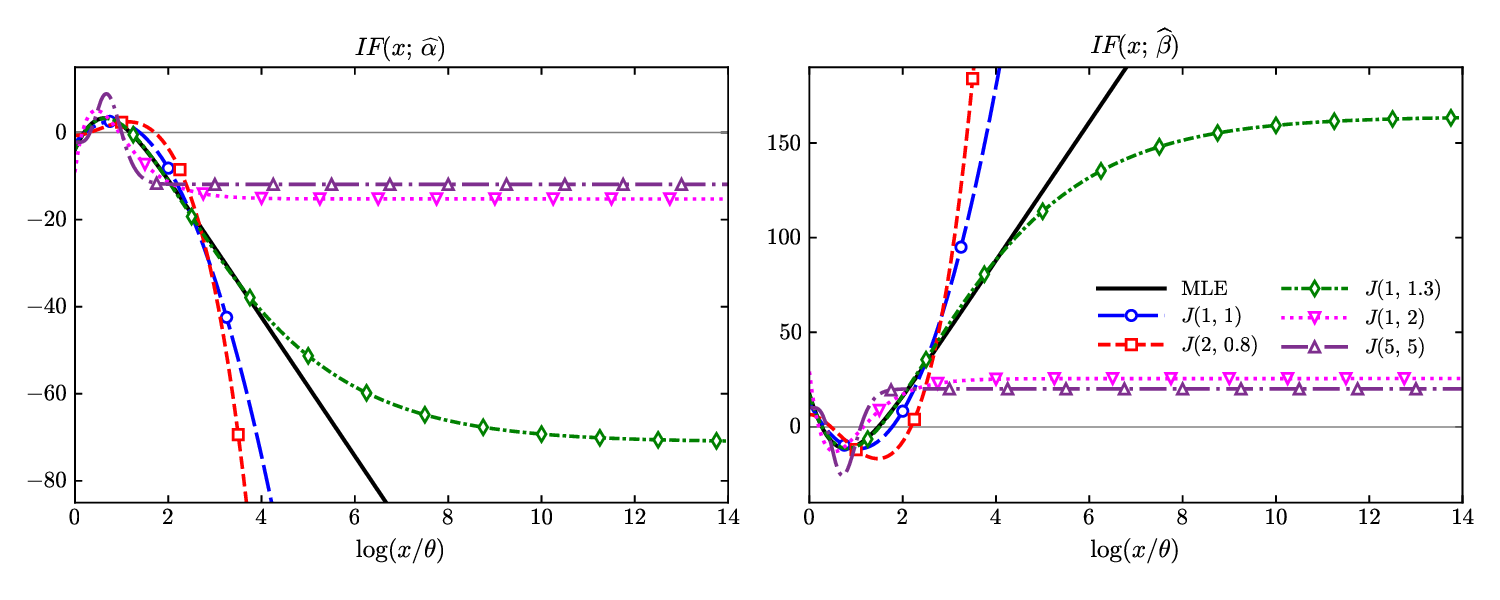}
\caption{Influence functions of $\wh{\alpha}$ (left panel)
and $\wh{\beta}$ (right panel) for MLE and $J(a,b)$-weighted
$L$-estimators under the
ETELL$(\alpha = 2, \beta = 0.5, \theta = 1)$ model.}
\label{fig:IF1}
\end{figure}

By Theorem~\ref{thm:IF1},
the influence function is bounded if and only if
\( b > 1 \),
regardless of the value of \( a \).
For the ETELL model,
Eq.~\eqref{eqn:IFrate1} shows that the influence function
of \( \mu_1 \) grows like \( \log x \) for \( b = 1 \)
and like a power of \( x \) for \( b < 1 \).
Figure~\ref{fig:IF1} shows that the influence functions
of both parameter estimators level off for \( b > 1 \)
and diverge otherwise.

The same condition carries over to the estimated risk
measures.

\begin{cor}
\label{cor:VaR1}
Let
\(
\wh{\mbox{VaR}}_{p}
\)
be the plug-in estimator of Eq.~\eqref{eqn:VaR_ETG1} based
on
\(
\wh{\bm{\vartheta}}_{\mbox{\tiny L}}
\),
let
\(
IF_{\alpha}
\)
and
\(
IF_{\beta}
\)
be the two components of
\(
IF(x; \wh{\bm{\vartheta}}_{\mbox{\tiny L}}, F)
\),
and assume that \( \beta \in (-15,3.5) \)
and \( \bm{M} \) is nonsingular.
Then,
\begin{align}
\label{eqn:IF_VaR1}
IF
\lp
x; \log \wh{\mbox{VaR}}_{p}, F
\rp
& =
- \dfrac{Y_{\beta}(p)}{\alpha^{2}} \,
IF_{\alpha}(x)
+
\dfrac{\partial_{\beta} Y_{\beta}(p)}{\alpha} \,
IF_{\beta}(x),
\end{align}
which is bounded in
\(
x
\)
if and only if
\(
b > 1
\).
If
\(
b > 1
\),
then the influence function of
\(
\log \wh{\mbox{CTE}}_{p}
\)
is also bounded for the ETELN model,
and for the ETELL model with
\(
\alpha > 1
\).

\begin{proof}
From Eq.~\eqref{eqn:VaR_ETG1},
\(
\log \mbox{VaR}_{p} = \log \theta + Y_{\beta}(p)/\alpha
\)
is a smooth function of
\(
(\alpha, \beta)
\)
with the gradient
\(
\bm{g}
\),
where
\(
\bm{g}^{\intercal}
=
\lp - Y_{\beta}(p)/\alpha^{2}, \, \partial_{\beta} Y_{\beta}(p)/\alpha \rp
\).
So,
Eq.~\eqref{eqn:IF_VaR1} follows from the chain rule,
as in Section~\ref{sec:IF},
and the right side is bounded if
\(
b > 1
\)
by Theorem~\ref{thm:IF1}(iii).
Conversely,
let
\(
b \le 1
\)
and write the right side of Eq.~\eqref{eqn:IF_VaR1} as
\(
\bm{e}^{\intercal} \bm{\psi}(F(x))
\)
with
\(
\bm{e}^{\intercal} := \bm{g}^{\intercal} \bm{D}
\).
Since
\(
Y_{\beta}(p) > 0
\)
by Lemma~\ref{lemma:Rep1},
the first component of
\(
\bm{g}
\)
is nonzero,
and since
\(
\bm{D}
\)
is nonsingular,
we have
\(
\bm{e} \neq \bm{0}
\).
Thus,
\(
\bm{e}^{\intercal} \bm{\psi}(F(x))
\)
is unbounded,
as shown in the proof of Theorem~\ref{thm:IF1}(iii).
Finally,
in the stated cases,
\(
\log \mbox{CTE}_{p}
\)
is a differentiable function of
\(
(\alpha, \beta)
\)
by differentiation under the integral in
Eq.~\eqref{eqn:VaR_ETG1},
and the chain rule applies again.
\end{proof}
\end{cor}

The sensitivity of risk measurement procedures to individual
observations has also been studied by \cite{MR2676786}.
In practice,
we need to know not only whether the influence function is
bounded but also how large it is.
As in \cite{MR0362657} and \cite[Sections~2.1c and 4.2b]{MR829458},
this is measured by the gross-error sensitivities
\(
\gamma^{*}_{\alpha} := \sup_{x} | IF_{\alpha}(x) |
\)
and
\(
\gamma^{*}_{\beta} := \sup_{x} | IF_{\beta}(x) |
\)
of the two components,
and by the self-standardized sensitivity
\begin{align}
\label{eqn:GammaS1}
\gamma^{*}_{s}
& :=
\sup_{x}
\lp
IF(x; \wh{\bm{\vartheta}}_{\mbox{\tiny L}}, F)^{\intercal}
\bm{S}_{\mbox{\tiny L}}^{-1}
IF(x; \wh{\bm{\vartheta}}_{\mbox{\tiny L}}, F)
\rp^{1/2}
\ge
\sqrt{2},
\end{align}
which does not depend on the parametrization of the model.
The numerical values are provided in Table~\ref{table:GES1}.

\begin{table}[hbt!]
\caption{ARE,
gross-error sensitivities,
and self-standardized sensitivity at
$(\alpha, \beta, \theta) = (2, 0.5, 1)$.}
\label{table:GES1}
\centering
\small
\begin{tabular}{c|cccc||cccc}
\hline
& \multicolumn{4}{c||}{ETELL} & \multicolumn{4}{c}{ETELN} \\
\cline{2-9}
Estimator & ARE & $\gamma^{*}_{\alpha}$ & $\gamma^{*}_{\beta}$ & $\gamma^{*}_{s}$
& ARE & $\gamma^{*}_{\alpha}$ & $\gamma^{*}_{\beta}$ & $\gamma^{*}_{s}$ \\
\hline\hline
MLE & 1 & $\infty$ & $\infty$ & $\infty$ & 1 & $\infty$ & $\infty$ & $\infty$ \\
$J(1, 1)$ & .894 & $\infty$ & $\infty$ & $\infty$ & .995 & $\infty$ & $\infty$ & $\infty$ \\
$J(2, 0.8)$ & .506 & $\infty$ & $\infty$ & $\infty$ & .788 & $\infty$ & $\infty$ & $\infty$ \\
\hline
$J(1, 1.3)$ & .998 & 71.1 & 163.9 & 17.8 & .948 & 28.2 & 60.8 & 9.66 \\
$J(1.3, 1.6)$ & .974 & 29.7 & 60.8 & 7.39 & .885 & 16.1 & 30.3 & 5.36 \\
$J(1.25, 2)$ & .881 & 16.5 & 28.7 & 4.04 & .755 & 10.7 & 21.5 & 3.38 \\
$J(1, 2)$ & .838 & 15.3 & 29.2 & 3.72 & .702 & 10.1 & 28.2 & 3.12 \\
$J(0.8, 2)$ & .786 & 14.3 & 39.0 & 3.44 & .646 & 11.9 & 37.6 & 3.25 \\
$J(5, 5)$ & .706 & 11.9 & 25.6 & 2.67 & .639 & 8.76 & 21.6 & 2.57 \\
$J(1.35, 3.5)$ & .572 & 15.1 & 40.3 & 2.60 & .458 & 13.6 & 37.9 & 2.65 \\
$J(1.15, 4)$ & .440 & 26.5 & 63.5 & 3.27 & .344 & 24.1 & 59.8 & 3.31 \\
$J(4, 12)$ & .473 & 15.4 & 33.6 & 1.90 & .390 & 13.1 & 29.5 & 1.90 \\
$J(1.25, 9)$ & .163 & 91.2 & 178.8 & 4.34 & .122 & 85.4 & 169.5 & 4.36 \\
\hline
MTM$(0.05)$ & .874 & 13.5 & 22.6 & 3.37 & .801 & 9.77 & 18.1 & 3.24 \\
MTM$(0.10)$ & .761 & 10.1 & 24.0 & 2.47 & .667 & 7.77 & 22.4 & 2.42 \\
\hline
\end{tabular}

\footnotesize{The entry $\infty$ means that 
the influence function is unbounded.}
\end{table}

Table~\ref{table:GES1} clearly shows the trade-off between
efficiency and robustness.
For the ETELL model,
as we move from
\(
J(1, 1.3)
\)
to
\(
J(5, 5)
\),
the ARE decreases from
\(
0.998
\)
to
\(
0.706
\)
and
\(
\gamma^{*}_{s}
\)
decreases from
\(
17.8
\)
to
\(
2.67
\).
So,
in the spirit of \cite{MR0362657},
a simple rule is to select
\(
(a,b)
\)
with the largest ARE among those with
\(
\gamma^{*}_{s} \le \gamma_{0}
\)
for a given bound
\(
\gamma_{0}
\).
For example,
\(
\gamma_{0} = 8
\)
leads to
\(
J(1.3, 1.6)
\)
and
\(
\gamma_{0} = 4.5
\)
leads to
\(
J(1.25, 2)
\).
Note that a large value of
\(
b
\)
alone does not produce a small sensitivity,
as can be seen from
\(
J(1.25, 9)
\).

The comparison with MTM is also informative.
For example,
MTM\(
(0.03)
\)
also satisfies
\(
\gamma^{*}_{s} \le 4.5
\)
for the ETELL model,
and its ARE of
\(
0.920
\)
is greater than that of
\(
J(1.25, 2)
\).
In fact,
for every weight of Table~\ref{table:GES1} with
\(
b > 1
\),
there is a trimming proportion which is better in terms of
both the ARE and
\(
\gamma^{*}_{s}
\),
except for
\(
J(1, 1.3)
\),
\(
J(1.3, 1.6)
\),
and
\(
J(1.25, 2)
\)
for the ETELL model and
\(
J(4, 12)
\)
for both models.
But the ARE of MTM for the ETELL model does not exceed
\(
0.955
\)
for any trimming proportion between
\(
0.5\%
\)
and
\(
20\%
\)
(Appendix~\ref{sec:Extra}).
So,
\(
J(1.3, 1.6)
\)
with an ARE of
\(
0.974
\)
is more efficient than any of them and still has a bounded
influence function.

The comparison also depends on
\(
\beta
\)
and on the model.
From Table~\ref{table:BetaRange1} in Appendix~\ref{sec:Extra},
for the ETELL model with
\(
-3 \le \beta \le 1
\),
none of the trimming proportions considered there is better
than
\(
J(1.3, 1.6)
\)
in terms of both the ARE and
\(
\gamma^{*}_{s}
\).
But
MTM\(
(0.01)
\)
is better for
\(
\beta = 2
\)
and
\(
3
\),
and either
MTM\(
(0.01)
\)
or
MTM\(
(0.02)
\)
is better for the ETELN model.

\subsection{Sensitivity to the largest claim}
\label{sec:MaxClaim}

The influence function describes the effect of an
infinitesimal contamination.
In a small sample,
we are rather interested in the effect of a single extreme
claim,
which is given by the following result.

\begin{prop}[Largest claim]
\label{prop:Max1}
Let
\(
J = J(a,b)
\)
with
\(
a, b > 0
\),
and let
\(
\wh{\mu}_{j}(y)
\)
be the
\(
L
\)-moment
after the largest claim
\(
X_{n:n}
\)
is replaced by
\(
y \ge X_{n-1:n}
\).
Then,
\begin{enumerate}[label=(\roman*)]
\item
\(
\wh{\mu}_{j}(y) - \wh{\mu}_{j}
=
w_{n} \left[ h_{j}(y) - h_{j}(X_{n:n}) \right]
\),
\(
j = 1, 2
\),
and

\item
\(
n^{b} \, w_{n} \to a^{b} \, b
\)
as
\(
n \to \infty
\).
\end{enumerate}

\begin{proof}
The weights in Eq.~\eqref{eqn:SLM1} depend only on the
ranks,
and
\(
y
\)
is still the largest order statistic.
Therefore,
only the last term of
\(
\wh{\mu}_{j}
\)
changes,
which proves (i).
For (ii),
from Eq.~\eqref{eqn:KumTail1} with
\(
\ol{u} = 1/(n+1)
\),
we have
\begin{align*}
n^{b - 1} J \lp \dfrac{n}{n+1} \rp
& \to
a^{b} \, b
\quad
\mbox{and}
\quad
\dfrac{1}{n}
\sum_{k=1}^{n} J \lp \dfrac{k}{n+1} \rp
\to
\int_{0}^{1} J(u) \, du
=
1,
\end{align*}
where the second limit holds because
\(
J
\)
is continuous,
integrable,
and monotone near both endpoints of
\(
(0,1)
\).
Taking the ratio gives the desired result.
\end{proof}
\end{prop}

\begin{cor}
\label{cor:Breakdown1}
Let
\(
\wh{\beta}_{\mbox{\tiny L}}
\)
take values in a compact interval
\(
\mathcal{B}_{0}
\)
and let
\(
\wh{\alpha}_{\mbox{\tiny L}}
=
\lp v(\wh{\beta}_{\mbox{\tiny L}})/\wh{\Delta} \rp^{1/2}
\).
If the largest claim is replaced by
\(
y \to \infty
\)
and the remaining claims are fixed,
then
\(
\wh{\alpha}_{\mbox{\tiny L}}(y) \to 0
\)
for all
\(
a, b > 0
\).
Consequently,
the finite-sample replacement breakdown point of
\(
(1/\wh{\alpha}_{\mbox{\tiny L}}, \wh{\beta}_{\mbox{\tiny L}})
\),
as defined by \cite{MR689745},
is
\(
1/n
\).

\begin{proof}
Define
\(
L_{y} := \log(y/\theta)
\)
and
\(
L_{0} := \log(X_{n:n}/\theta)
\).
From Proposition~\ref{prop:Max1}(i),
it follows that
\begin{align}
\wh{\Delta}(y)
& =
\wh{\mu}_{2}
+
w_{n} \lp L_{y}^{2} - L_{0}^{2} \rp
-
\lp
\wh{\mu}_{1}
+
w_{n} \lp L_{y} - L_{0} \rp
\rp^{2}
\nonumber \\
\label{eqn:DeltaY1}
& =
\wh{\Delta}
+
w_{n} \lp L_{y}^{2} - L_{0}^{2} \rp
-
2 w_{n} \wh{\mu}_{1} \lp L_{y} - L_{0} \rp
-
w_{n}^{2} \lp L_{y} - L_{0} \rp^{2} \\
& =
w_{n} (1 - w_{n}) L_{y}^{2} + O(L_{y}),
\quad
\mbox{as }
y \to \infty.
\nonumber
\end{align}
Since
\(
0 < w_{n} < 1
\),
we have
\(
\wh{\Delta}(y) \to \infty
\).
On the other hand,
\(
v
\)
is continuous and hence bounded on
\(
\mathcal{B}_{0}
\).
Thus,
\(
\wh{\alpha}_{\mbox{\tiny L}}(y) \to 0
\),
that is,
\(
1/\wh{\alpha}_{\mbox{\tiny L}}(y) \to \infty
\),
no matter what the value of
\(
\wh{\beta}_{\mbox{\tiny L}}(y)
\)
is.
So,
one replaced claim is enough for breakdown.
\end{proof}
\end{cor}

Therefore,
unlike MTM,
whose asymptotic breakdown point is equal to the trimming
proportion,
no Kumaraswamy weight function can fully protect the
estimators from a single extreme claim.
But the size of the claim needed to have a visible effect
grows very fast as
\(
w_{n}
\)
decreases.
From Eq.~\eqref{eqn:DeltaY1},
in order to increase
\(
\wh{\Delta}
\)
by a fixed proportion,
\(
L_{y}
\)
must be of order
\(
\lp \wh{\Delta}/[w_{n}(1 - w_{n})] \rp^{1/2}
\).
For example,
consider the sample of
\(
50
\)
Norwegian fire claims of Section~\ref{sec:RealData}.
With
\(
J(1.3, 1.6)
\),
we have
\(
w_{n} = 4.5 \times 10^{-3}
\),
and a claim of about
\(
17
\)
million Norwegian kroner is enough to increase
\(
\wh{\Delta}
\)
by
\(
10\%
\).
With
\(
J(1.25, 9)
\),
we have
\(
w_{n} = 2.9 \times 10^{-14}
\),
and the required claim is
\(
L_{y} \approx 2.6 \times 10^{5}
\),
which is not possible in practice.
Hence,
a small
\(
\gamma^{*}_{s}
\)
controls the effect of a small proportion of contamination,
but protection from a single extreme claim in a small sample
requires a small
\(
w_{n}
\),
and from Table~\ref{table:GES1} we know that this is
expensive in terms of efficiency.

\section{Simulation study}
\label{sec:SimStudy}

In this section,
we first investigate the sample size needed for the
estimators to be practically unbiased and for the
finite-sample relative efficiencies (REs) to reach the
corresponding AREs.
We then investigate the performance of the estimators if a
small proportion of the sample comes from a heavier-tailed
distribution.

\subsection{Uncontaminated samples}
\label{sec:SimClean}

For finite-sample performance,
the ARE given by Eq.~\eqref{eqn:ARE1} translates to
\begin{align}
\label{eqn:FRE1}
RE(\mathcal{C}, \mbox{MLE})
& =
\lp
\dfrac{\det \lp n^{-1} \mathcal{I}^{-1} \rp}
{\det
\lp
\left[
\E
\lp
\wh{\vartheta}_{i} - \vartheta_{i}
\rp
\lp
\wh{\vartheta}_{j} - \vartheta_{j}
\rp
\right]_{i,j=1}^{2}
\rp}
\rp^{1/2},
\end{align}
where the denominator is the empirical mean squared error
matrix of the competing estimator
\(
\mathcal{C}
\).
We generate
\(
10^{4}
\)
samples of size
\(
n = 100, 250, 500, 1000
\)
from both models with
\(
(\alpha, \beta, \theta) = (2, 0.5, 1)
\).
As mentioned in Section~\ref{sec:StratI},
the
\(
L
\)-estimators
are restricted to
\(
\beta \in [-15, 3.5]
\),
and for a fair comparison the MLE is restricted to the same
interval.
The results are recorded in Table~\ref{table:Sim1}.

\begin{table}[hbt!]
\caption{Standardized means and REs for ETELL and ETELN with
$(\alpha, \beta, \theta) = (2, 0.5, 1)$,
based on $10^{4}$ samples.
NR is the percentage of the samples of size $n = 100$ for
which Eq.~\eqref{eqn:StratI_est1} has no solution in
$[-15, 3.5]$ (for MLE,
for which the unrestricted estimate of $\beta$ is greater
than $3.5$).}
\label{table:Sim1}
\centering
\footnotesize
\setlength{\tabcolsep}{3.5pt}
\begin{tabular}{c|c|cccc|cccc|c|c}
\hline
& $\wh{\alpha}/\alpha$
& \multicolumn{4}{c|}{$\wh{\beta}/\beta$}
& \multicolumn{4}{c|}{RE} & & ARE \\
\cline{2-10}
Estimator
& $n{=}100$
& $100$ & $250$ & $500$ & $1000$
& $100$ & $250$ & $500$ & $1000$ & NR & ($n \to \infty$) \\
\hline\hline
\multicolumn{12}{c}{ETELL} \\
\hline
MLE & 1.02 & 0.93 & 0.98 & 0.99 & 0.99 & .907 & .959 & .988 & 1.007 & 1.5 & 1 \\
$J(1, 1)$ & 1.04 & 0.68 & 0.87 & 0.94 & 0.97 & .840 & .868 & .887 & .905 & 1.2 & .894 \\
$J(1.2, 1.3)$ & 0.97 & 1.41 & 1.25 & 1.15 & 1.09 & .900 & .934 & .965 & .991 & 2.6 & .991 \\
$J(1.3, 1.6)$ & 0.94 & 1.67 & 1.32 & 1.17 & 1.09 & .866 & .907 & .948 & .974 & 4.3 & .974 \\
$J(1, 2)$ & 0.96 & 1.53 & 1.26 & 1.12 & 1.05 & .748 & .755 & .801 & .831 & 7.2 & .838 \\
$J(5, 5)$ & 0.94 & 1.78 & 1.37 & 1.18 & 1.08 & .636 & .609 & .654 & .693 & 11.6 & .706 \\
MTM$(0.05)$ & 0.99 & 1.26 & 1.24 & 1.06 & 1.03 & .767 & .795 & .846 & .868 & 5.1 & .874 \\
MTM$(0.10)$ & 0.99 & 1.36 & 1.22 & 1.10 & 1.03 & .646 & .641 & .697 & .741 & 8.9 & .761 \\
\hline
\multicolumn{12}{c}{ETELN} \\
\hline
MLE & 1.02 & 0.83 & 0.94 & 0.97 & 0.98 & .922 & .979 & .975 & .983 & 0.2 & 1 \\
$J(1, 1)$ & 1.03 & 0.80 & 0.93 & 0.97 & 0.98 & .914 & .972 & .968 & .978 & 0.2 & .995 \\
$J(1.2, 1.3)$ & 0.98 & 1.21 & 1.13 & 1.08 & 1.04 & .901 & .944 & .934 & .945 & 0.4 & .962 \\
$J(1.3, 1.6)$ & 0.97 & 1.37 & 1.18 & 1.10 & 1.05 & .819 & .858 & .854 & .867 & 1.1 & .885 \\
$J(1, 2)$ & 0.98 & 1.27 & 1.14 & 1.08 & 1.03 & .644 & .659 & .669 & .683 & 3.8 & .702 \\
$J(5, 5)$ & 0.96 & 1.54 & 1.23 & 1.12 & 1.05 & .577 & .587 & .603 & .625 & 5.8 & .639 \\
MTM$(0.05)$ & 1.00 & 1.10 & 1.12 & 1.03 & 1.01 & .717 & .764 & .771 & .784 & 2.0 & .801 \\
MTM$(0.10)$ & 0.99 & 1.20 & 1.12 & 1.06 & 1.02 & .580 & .598 & .625 & .646 & 4.9 & .667 \\
\hline
\end{tabular}

\raggedright
\footnotesize
Note:
The standard errors are at most $0.004$ for
$\wh{\alpha}/\alpha$,
$0.04$ for $\wh{\beta}/\beta$,
and $0.012$ for RE.
For $n \ge 250$,
all the values of $\wh{\alpha}/\alpha$ are within $0.05$ of
one.
\end{table}

As seen in Table~\ref{table:Sim1},
the relative bias of
\(
\wh{\alpha}
\)
is at most
\(
6\%
\)
even for
\(
n = 100
\).
On the other hand,
the estimators of
\(
\beta
\)
converge slower,
which is expected because
\(
\beta
\)
mainly affects the distribution near the threshold.
For
\(
n = 100
\),
they are biased downward if
\(
b \le 1
\)
and upward if
\(
b > 1
\).
But for
\(
n = 1000
\),
all the relative biases are less than
\(
10\%
\).
Similarly,
the REs of the estimators with ARE above
\(
0.8
\)
are within
\(
0.04
\)
of their ARE levels as soon as
\(
n \ge 500
\).
The convergence is slower for
\(
J(5, 5)
\)
and
MTM\(
(0.10)
\),
where the upper part of the sample has little or no weight.
Some other weights are reported in Table~\ref{table:SmallA} in Appendix~\ref{sec:NormSmallA}.
Overall,
for any inference on
\(
\beta
\),
we recommend a sample size of at least
\(
500
\)
for all the estimators,
including MLE.

\subsection{Contaminated samples}
\label{sec:SimContam}

We now generate
\(
1000
\)
samples of size
\(
n = 100
\),
where
\(
(1 - \varepsilon) n
\)
observations are from
ETELL\(
(2, 0.5, 1)
\)
and the remaining
\(
\varepsilon n
\)
observations are from
ETELL\(
(0.5, 0.5, 1)
\)
with
\(
\varepsilon = 0, 0.02, 0.05
\).
The contaminating distribution has the same threshold but an
infinite mean,
and its
\(
\mbox{VaR}_{0.99}
\)
is about
\(
14{,}500
\)
compared to
\(
10.98
\)
for the clean model.
For each estimator,
we report in Table~\ref{table:Contam1} the median of
\(
\wh{\alpha}/\alpha
\),
the median of
\(
\wh{\mbox{VaR}}_{0.99}/\mbox{VaR}_{0.99}
\),
where the denominator is the true value for the clean model,
the proportion
\(
P_{1}
\)
of the samples with
\(
\wh{\alpha} \le 1
\),
for which the estimated CTE is infinite,
and the root mean squared error (RMSE) of
\(
\log \wh{\mbox{VaR}}_{0.99}
\).

\begin{table}[hbt!]
\caption{Contamination study for ETELL$(2, 0.5, 1)$ with a
proportion $\varepsilon$ of claims from
ETELL$(0.5, 0.5, 1)$,
based on $1000$ samples of size $n = 100$.
The columns $\wh{\alpha}/\alpha$ and VaR are the medians of
$\wh{\alpha}/\alpha$ and
$\wh{\mbox{VaR}}_{0.99}/\mbox{VaR}_{0.99}$,
respectively,
$P_{1}$ is the proportion of samples with
$\wh{\alpha} \le 1$,
and RMSE is the root mean squared error of
$\log \wh{\mbox{VaR}}_{0.99}$.}
\label{table:Contam1}
\centering
\small
\setlength{\tabcolsep}{4pt}
\begin{tabular}{c|cccc|cccc|cccc}
\hline
& \multicolumn{4}{c|}{$\varepsilon = 0$}
& \multicolumn{4}{c|}{$\varepsilon = 0.02$}
& \multicolumn{4}{c}{$\varepsilon = 0.05$} \\
\cline{2-13}
Estimator
& $\wh{\alpha}/\alpha$ & VaR & $P_{1}$ & RMSE
& $\wh{\alpha}/\alpha$ & VaR & $P_{1}$ & RMSE
& $\wh{\alpha}/\alpha$ & VaR & $P_{1}$ & RMSE \\
\hline\hline
MLE & 1.02 & 0.97 & .003 & 0.33 & 0.88 & 1.28 & .080 & 0.61 & 0.61 & 2.27 & .279 & 1.01 \\
$J(1, 1)$ & 1.05 & 0.94 & .004 & 0.34 & 0.86 & 1.33 & .131 & 0.92 & 0.58 & 2.57 & .390 & 1.53 \\
$J(2, 0.8)$ & 1.17 & 0.81 & .003 & 0.38 & 0.93 & 1.13 & .125 & 1.00 & 0.62 & 2.19 & .359 & 1.62 \\
\hline
$J(1, 1.3)$ & 0.98 & 1.05 & .003 & 0.36 & 0.82 & 1.45 & .121 & 0.84 & 0.58 & 2.77 & .389 & 1.40 \\
$J(1.3, 1.6)$ & 0.95 & 1.10 & .004 & 0.39 & 0.81 & 1.47 & .103 & 0.76 & 0.59 & 2.64 & .355 & 1.25 \\
$J(1.25, 2)$ & 0.95 & 1.10 & .010 & 0.44 & 0.85 & 1.37 & .068 & 0.63 & 0.68 & 2.07 & .235 & 0.98 \\
$J(1, 2)$ & 0.96 & 1.09 & .013 & 0.44 & 0.87 & 1.32 & .069 & 0.61 & 0.72 & 1.96 & .196 & 0.93 \\
$J(5, 5)$ & 0.97 & 1.07 & .039 & 0.52 & 0.89 & 1.26 & .068 & 0.62 & 0.79 & 1.59 & .165 & 0.84 \\
$J(1.35, 3.5)$ & 0.95 & 1.12 & .073 & 0.64 & 0.91 & 1.19 & .117 & 0.72 & 0.83 & 1.46 & .167 & 0.81 \\
$J(1.15, 4)$ & 0.93 & 1.17 & .112 & 0.74 & 0.93 & 1.17 & .153 & 0.81 & 0.87 & 1.37 & .187 & 0.86 \\
$J(1.25, 9)$ & 0.83 & 1.40 & .286 & 1.16 & 0.89 & 1.29 & .288 & 1.18 & 0.88 & 1.36 & .319 & 1.23 \\
\hline
MTM$(0.05)$ & 1.01 & 1.00 & .003 & 0.39 & 0.94 & 1.15 & .025 & 0.50 & 0.83 & 1.47 & .085 & 0.69 \\
MTM$(0.10)$ & 1.01 & 1.00 & .022 & 0.48 & 0.96 & 1.11 & .043 & 0.54 & 0.86 & 1.37 & .098 & 0.69 \\
\hline
\end{tabular}

\raggedright
\footnotesize
Note:
All the estimators are restricted to $\beta \in [-15, 3.5]$.
Without this restriction,
the $P_{1}$ values for MLE are $.047$,
$.258$,
and $.529$,
respectively.
\end{table}

Table~\ref{table:Contam1} reveals that the
\(
L
\)-estimators
are not uniformly better than MLE.
With
\(
5\%
\)
contamination,
MLE leads to an infinite CTE for
\(
27.9\%
\)
of the samples,
but
\(
J(1, 1)
\),
\(
J(2, 0.8)
\),
\(
J(1, 1.3)
\),
and
\(
J(1.3, 1.6)
\),
for which
\(
\gamma^{*}_{s}
\)
is either infinite or large,
perform even worse.
In contrast,
\(
J(1.25, 2)
\),
\(
J(1, 2)
\),
and
\(
J(5, 5)
\),
with smaller values of
\(
\gamma^{*}_{s}
\),
improve on MLE in all four measures.
For example,
\(
P_{1}
\)
decreases to
\(
16.5\%
\)
for
\(
J(5, 5)
\).
With
\(
2\%
\)
contamination,
the differences among MLE and these three estimators are
small,
but
\(
J(1.3, 1.6)
\)
is worse than MLE in all four measures.
The estimators
\(
J(1.35, 3.5)
\),
\(
J(1.15, 4)
\),
and
\(
J(1.25, 9)
\)
have the smallest bias in
\(
\wh{\alpha}
\)
among the Kumaraswamy weights for
\(
\varepsilon = 0.05
\),
but the price is clear from the clean samples,
where
\(
P_{1}
\)
is already between
\(
7.3\%
\)
and
\(
28.6\%
\).

It is also important to note that both MTM estimators lead
to the smallest values of
\(
P_{1}
\)
in the contaminated samples,
and they do not lose much in the clean samples.
They also have the smallest RMSEs in the contaminated
samples.
The same holds for the ETELL model with
\(
\beta = -1
\)
and for the ETELN model (see Table~\ref{table:Contam2} in Appendix~\ref{sec:Extra}).
That is,
if protection from a few extreme claims is the only
objective,
then trimming is preferable.
The smooth weights are useful if all the claims are to be
retained,
or if the sample is nearly clean and a higher ARE is desired
for the ETELL model with
\(
\beta \le 1
\).

Finally,
Table~\ref{table:Contam1} includes the samples for which
Eq.~\eqref{eqn:StratI_est1} has no solution in
\(
[-15, 3.5]
\)
and
\(
\wh{\beta}
\)
is set to
\(
3.5
\).
For
\(
J(1.25, 2)
\),
\(
J(1, 2)
\),
and
\(
J(5, 5)
\)
with
\(
\varepsilon = 0.05
\),
these are between
\(
21.3\%
\)
and
\(
30.0\%
\)
of the samples,
and they give about
\(
90\%
\)
of the fits with
\(
\wh{\alpha} \le 1
\)
(see Appendix~\ref{sec:Extra},
including Table~\ref{table:NoRoot1} for all the estimators).
In such a sample,
\(
\wh{\beta}
\)
is determined by the upper limit of the interval and not by
the data,
and the asymptotic result \eqref{eqn:DeltaMethod1} should
not be used for inference.
So,
we suggest repeating the analysis with MTM,
for which such samples are less frequent under
contamination.

\section{Real data analysis}
\label{sec:RealData}

In this section,
we apply the estimators to the Norwegian fire insurance
claims for the years 1972--1992,
which are available in the \texttt{R} package \texttt{ReIns}
of \cite{rv26}.
The data set has been widely studied in the actuarial
literature,
for example,
by \citet{MR2035058},
\citet{MR3474025},
and \citet{pb22}.
Further,
\cite{dc25} fitted the ETE-G family to it,
and for comparison purposes,
we use the same data as in \cite{dc25}.
That is,
out of the
\(
9{,}181
\)
claims,
we consider the
\(
9{,}020
\)
claims above the threshold
\(
\theta = 500
\)
in thousands of Norwegian kroner (kNOK).
These claims range from
\(
501
\)
to
\(
465{,}365
\)
kNOK with a mean of
\(
2{,}248
\)
kNOK.

\subsection{Full sample}
\label{sec:RealData_Full}

For the ETELL model,
the MLE is
\(
(\wh{\alpha}, \wh{\beta}) = (1.49, -1.06)
\),
which agrees with \cite[Table~3]{dc25},
and the
\(
J(1.3, 1.6)
\)-weighted
estimate is
\(
(1.49, -1.03)
\).
The corresponding estimates of
\(
\mbox{VaR}_{0.99}
\)
are
\(
17{,}626
\)
and
\(
17{,}575
\)
kNOK,
respectively.
Since
\(
\wh{\beta}_{\mbox{\tiny L}} = -1.03
\)
lies in
\(
(-\infty, \beta^{*}]
\),
it is the only solution of Eq.~\eqref{eqn:StratI_est1} in
this interval,
by Proposition~\ref{prop:Unique1} and Theorem~\ref{thm:CondS1}.
Both fits have a Kolmogorov--Smirnov (KS) statistic of
\(
0.013
\).
With such a large sample,
the parametric bootstrap tests,
in which the parameters are estimated again for each
bootstrap sample,
reject both of them
(\(
p
\)-value
less than
\(
0.01
\)),
partly because many claims are recorded at round values.
The ETELN model provides a worse fit with the KS statistics
of at least
\(
0.021
\),
so we focus on the ETELL model from now on.

As in \cite{MR4943111},
in order to assess the stability of the estimators,
we replace the largest observed claim,
\(
465{,}365
\)
kNOK,
by
\(
2{,}000{,}000
\)
kNOK.
Both estimates of
\(
(\alpha, \beta)
\)
remain the same up to two decimal places,
because
\(
n = 9{,}020
\)
is large.
But the change is smaller for the
\(
L
\)-estimator.
For example,
the estimate of
\(
\mbox{VaR}_{0.99}
\)
increases by
\(
23
\)
kNOK for MLE and by
\(
3
\)
kNOK for
\(
J(1.3, 1.6)
\).
This is expected from Proposition~\ref{prop:Max1},
since the weight of the largest claim is of order
\(
n^{-b}
\).

\subsection{Small sample with an extreme claim}
\label{sec:RealData_Sub}

\begin{figure}[hbt!]
\centering
\includegraphics[width=0.90\textwidth]{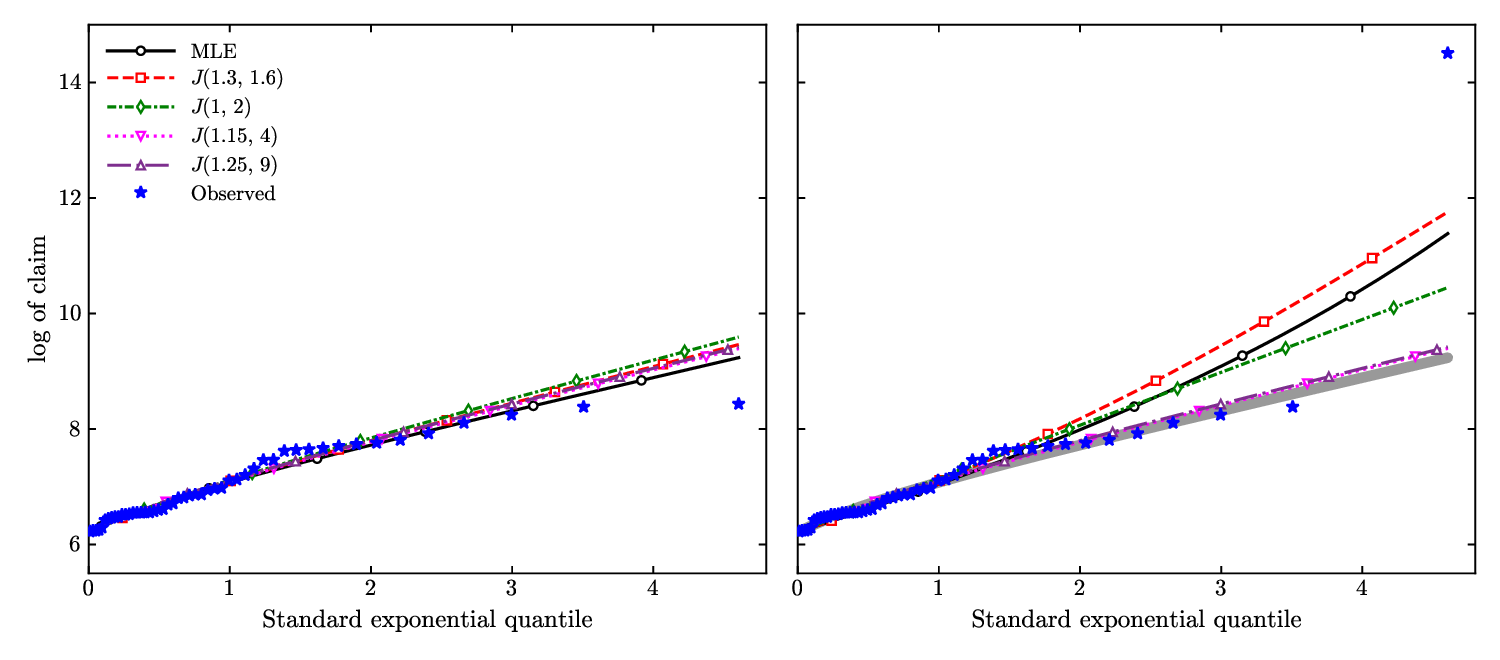}
\caption{Quantile-quantile plots of the ETELL fits for the
sampled (left panel) and the modified sampled (right panel)
Norwegian fire claims.
The stars are the observed log claims and the curves are
the log fitted quantiles,
both plotted against the standard exponential quantiles.
The wide gray curve in the right panel is the MLE fit to
the sampled data.}
\label{fig:QQ1}
\end{figure}

The situation is completely different for small samples,
which are common for individual lines of business or for
insurance layers.
Purely for illustrative purposes and to give a clearer
picture,
as it is difficult to display all the
\(
9{,}020
\)
claims,
we draw a random sample of
\(
n = 50
\)
claims from them with the seed
\(
123
\)
in \texttt{numpy.random.default\_rng}.
The sampled claims (in kNOK) are presented below:
\begin{center}
\small
\begin{tabular}{*{10}{r}}
505 & 512 & 513 & 520 & 541 & 615 & 632 & 641 & 650 & 650 \\
675 & 675 & 682 & 698 & 699 & 700 & 704 & 704 & 718 & 735 \\
745 & 805 & 822 & 901 & 911 & 942 & 957 & 961 & 1,035 & 1,060 \\
1,075 & 1,223 & 1,244 & 1,343 & 1,500 & 1,743 & 1,750 & 2,039 & 2,072 & 2,097 \\
2,139 & 2,220 & 2,294 & 2,348 & 2,468 & 2,764 & 3,317 & 3,814 & 4,377 & 4,607 \\
\end{tabular}
\end{center}
We then replace the largest sampled claim,
\(
4{,}607
\)
kNOK,
by
\(
2{,}000{,}000
\)
kNOK.
The fitted models for both data sets are summarized in
Table~\ref{table:RealData1},
along with the KS statistic
\(
D_{n}
\)
and the Cram{\'e}r--von Mises statistic
\(
W_{n}
\).
The corresponding quantile-quantile plots are displayed in
Figure~\ref{fig:QQ1}.
In these plots,
the horizontal axis is the standard exponential quantile
\(
-\log(1 - u)
\),
which is
\(
Y_{1}(u)
\)
for the ETELL model.
For
\(
\beta = 1
\),
the ETELL model is the Pareto model,
and its log quantile function is a straight line with slope
\(
1/\alpha
\).
For other values of
\(
\beta
\),
the slope of each fitted curve approaches
\(
1/\wh{\alpha}
\)
as
\(
u \to 1
\),
by Lemma~\ref{lemma:HTail1}(ii).

\begin{table}[hbt!]
\caption{ETELL fits for the sampled ($n = 50$) and the
modified sampled Norwegian fire claims,
where $w_{n}$ is the weight of the largest claim.
The symbol $\dagger$ indicates that
Eq.~\eqref{eqn:StratI_est1} has no solution in
$[-15, 3.5]$.}
\label{table:RealData1}
\centering
\small
\begin{tabular}{l|c|cccc||cccc}
\hline
& & \multicolumn{4}{c||}{Sampled data}
& \multicolumn{4}{c}{Modified sampled data} \\
\cline{3-10}
Estimator & $w_{n}$
& $\wh{\alpha}$ & $\wh{\beta}$ & $D_{n}$ & $W_{n}$
& $\wh{\alpha}$ & $\wh{\beta}$ & $D_{n}$ & $W_{n}$ \\
\hline\hline
MLE & -- & 1.77 & $-1.14$ & .100 & .091 & 0.26 & 9.67 & .134 & .132 \\
\hline
$J(1, 1)$ & $2.0 \times 10^{-2}$ & 2.00 & $-1.99$ & .119 & .133 & 0.61 & $3.50^{\dagger}$ & .116 & .129 \\
$J(1, 1.3)$ & $8.0 \times 10^{-3}$ & 1.75 & $-1.21$ & .101 & .094 & 0.62 & $3.50^{\dagger}$ & .118 & .127 \\
$J(1.3, 1.6)$ & $4.5 \times 10^{-3}$ & 1.60 & $-0.71$ & .089 & .081 & 0.64 & $3.50^{\dagger}$ & .126 & .125 \\
$J(1.25, 2)$ & $1.2 \times 10^{-3}$ & 1.49 & $-0.35$ & .088 & .079 & 0.98 & 1.53 & .113 & .101 \\
$J(1, 2)$ & $7.8 \times 10^{-4}$ & 1.52 & $-0.54$ & .090 & .081 & 1.10 & 0.91 & .101 & .096 \\
$J(5, 5)$ & $3.6 \times 10^{-5}$ & 1.18 & 0.72 & .105 & .090 & 1.16 & 0.79 & .106 & .087 \\
$J(1.35, 3.5)$ & $1.0 \times 10^{-5}$ & 1.47 & $-0.28$ & .090 & .079 & 1.45 & $-0.24$ & .090 & .076 \\
$J(1.15, 4)$ & $1.0 \times 10^{-6}$ & 1.65 & $-0.84$ & .090 & .083 & 1.65 & $-0.83$ & .090 & .082 \\
$J(1.25, 9)$ & $2.9 \times 10^{-14}$ & 1.65 & $-0.96$ & .100 & .089 & 1.65 & $-0.96$ & .100 & .087 \\
\hline
MTM$(0.05)$ & 0 & 1.54 & $-0.60$ & .092 & .082 & 1.54 & $-0.60$ & .092 & .080 \\
MTM$(0.10)$ & 0 & 1.44 & $-0.20$ & .090 & .079 & 1.44 & $-0.20$ & .090 & .076 \\
\hline
\end{tabular}
\end{table}

For the sampled data,
all the fits are similar in terms of both goodness-of-fit
statistics.
The estimates of
\(
\beta
\)
are quite different,
but with only
\(
50
\)
claims this is not surprising.
The standard error of
\(
\wh{\beta}
\)
from the asymptotic results is
\(
1.23
\)
for MLE and
\(
1.28
\)
for
\(
J(1.3, 1.6)
\).
So,
this example is about the effect of an extreme claim and not
about inference on
\(
\beta
\),
for which we recommend a much larger sample.
But after the modification,
the MLE moves from
\(
(1.77, -1.14)
\)
to
\(
(0.26, 9.67)
\).
That is,
the sign of
\(
\wh{\beta}
\)
is reversed and the fitted model has an infinite mean.
Note that this is the unrestricted MLE.
With
\(
\beta \le 3.5
\),
as for the
\(
L
\)-estimators,
it is
\(
(0.66, 3.50)
\),
which is similar to the first three
\(
L
\)-estimates,
and its mean is still infinite.
For the
\(
L
\)-estimators,
the change is clearly explained by the weight
\(
w_{n}
\),
as discussed in Section~\ref{sec:MaxClaim}.
If
\(
w_{n} \ge 4.5 \times 10^{-3}
\),
then Eq.~\eqref{eqn:StratI_est1} does not even have a
solution and
\(
\wh{\alpha} < 1
\).
For
\(
w_{n}
\)
around
\(
10^{-3}
\),
the estimates move substantially,
but with
\(
J(1, 2)
\)
we still have
\(
\wh{\alpha} > 1
\).
For
\(
w_{n} \le 3.6 \times 10^{-5}
\),
the changes are small,
and the estimates for
\(
J(1.15, 4)
\)
and
\(
J(1.25, 9)
\)
remain practically the same.
The MTM estimates do not change at all,
because the largest claim is trimmed.

This is also clear from Figure~\ref{fig:QQ1}.
In the left panel,
all the fitted curves follow the observed claims closely,
and they are close to straight lines in the upper part of the
sample.
In the right panel,
the fitted curves for
\(
J(1.15, 4)
\)
and
\(
J(1.25, 9)
\)
stay close to the MLE fit to the sampled data,
and they still follow the other large claims.
Thus,
the modified claim is clearly seen as a single extreme
observation.
On the other hand,
the fitted curves for MLE,
\(
J(1.3, 1.6)
\),
and
\(
J(1, 2)
\)
bend upward towards the modified claim,
and they now overstate the other large claims.
Their slopes in the upper part are much larger than before,
which is in line with the smaller values of
\(
\wh{\alpha}
\)
in Table~\ref{table:RealData1}.
Note that
\(
J(1.3, 1.6)
\)
has a bounded IF by Theorem~\ref{thm:IF1},
but the IF describes the effect of a small amount of
contamination as
\(
n \to \infty
\).
For
\(
n = 50
\),
the weight of the largest claim is still not small enough.

However,
the stability of
\(
J(1.15, 4)
\)
and
\(
J(1.25, 9)
\)
should be interpreted with caution,
because their AREs are only
\(
0.440
\)
and
\(
0.163
\),
respectively.
With
\(
1000
\)
random samples of
\(
50
\)
claims in Appendix~\ref{sec:Extra},
they lead to
\(
\wh{\alpha} \le 1
\)
for
\(
17\%
\)
and
\(
32\%
\)
of the samples even without any modification,
compared to
\(
5\%
\)
for MLE.

\subsection{Risk measures}
\label{sec:RealData_Risk}

The VaR and CTE,
computed from Eq.~\eqref{eqn:VaR_ETG1} with the estimates
of Table~\ref{table:RealData1},
are provided in Table~\ref{table:Risk1}.
The empirical values are the sample quantile and the average
of the claims above it.

\begin{table}[hbt!]
\caption{VaR and CTE (in kNOK) for the ETELL fits of
Table~\ref{table:RealData1}.
The entry $\infty$ means that $\wh{\alpha} \le 1$.}
\label{table:Risk1}
\centering
\small
\setlength{\tabcolsep}{5pt}
\begin{tabular}{l|rr|rr||rr|rr}
\hline
& \multicolumn{4}{c||}{Sampled data}
& \multicolumn{4}{c}{Modified sampled data} \\
\cline{2-9}
& \multicolumn{2}{c|}{$p = 0.99$} & \multicolumn{2}{c||}{$p = 0.995$}
& \multicolumn{2}{c|}{$p = 0.99$} & \multicolumn{2}{c}{$p = 0.995$} \\
Estimator & VaR & CTE & VaR & CTE & VaR & CTE & VaR & CTE \\
\hline\hline
Empirical & 4,494 & 4,607 & 4,551 & 4,607 & 1,022,145 & 2,000,000 & 1,511,072 & 2,000,000 \\
MLE & 10,254 & 23,678 & 15,202 & 35,071 & 87,915 & $\infty$ & 322,052 & $\infty$ \\
\hline
$J(1, 1.3)$ & 10,711 & 25,077 & 15,946 & 37,294 & 155,472 & $\infty$ & 462,211 & $\infty$ \\
$J(1.3, 1.6)$ & 12,857 & 34,257 & 19,842 & 52,811 & 127,774 & $\infty$ & 365,979 & $\infty$ \\
$J(1.25, 2)$ & 15,323 & 46,916 & 24,460 & 74,812 & 45,099 & $\infty$ & 91,544 & $\infty$ \\
$J(1, 2)$ & 14,648 & 42,665 & 23,114 & 67,250 & 34,515 & 395,919 & 64,994 & 745,401 \\
$J(5, 5)$ & 27,112 & 177,881 & 48,809 & 320,084 & 28,113 & 201,186 & 51,054 & 365,219 \\
$J(1.15, 4)$ & 11,996 & 30,520 & 18,287 & 46,475 & 12,045 & 30,724 & 18,375 & 46,820 \\
$J(1.25, 9)$ & 12,351 & 31,525 & 18,845 & 48,048 & 12,351 & 31,525 & 18,845 & 48,048 \\
\hline
MTM$(0.05)$ & 14,360 & 41,084 & 22,562 & 64,478 & 14,360 & 41,084 & 22,562 & 64,478 \\
MTM$(0.10)$ & 16,690 & 55,095 & 27,083 & 89,310 & 16,690 & 55,095 & 27,083 & 89,310 \\
\hline
\end{tabular}
\end{table}

For the sampled data,
all the model-based values are greater than the empirical
ones,
which are limited by the largest observed claim.
Except for
\(
J(5, 5)
\),
for which
\(
\wh{\alpha} = 1.18
\)
is close to one,
the estimates of
\(
\mbox{VaR}_{0.99}
\)
are between
\(
10{,}254
\)
and
\(
16{,}690
\)
kNOK.
After the modification,
MLE,
\(
J(1, 1.3)
\),
\(
J(1.3, 1.6)
\),
and
\(
J(1.25, 2)
\)
lead to an infinite CTE.
With
\(
J(1, 2)
\),
the CTE is finite but more than nine times larger than
before,
and with
\(
J(5, 5)
\)
it increases by
\(
13\%
\)
to
\(
14\%
\).
Only
\(
J(1.15, 4)
\),
\(
J(1.25, 9)
\),
and the two MTM estimators produce practically the same risk
measures as before.
Thus,
the choice of the weights determines whether the CTE is
finite at all.

\section{Concluding remarks}
\label{sec:Conclusion}

In this paper,
we have developed Kumaraswamy-weighted
\(
L
\)-estimators
for the ETELL and ETELN distributions,
two members of the ETE-G family introduced by \cite{dc25}.
The uniqueness of the estimates is established in
Proposition~\ref{prop:Unique1} and Theorem~\ref{thm:CondS1}
for a wide range of
\(
\beta
\),
which covers the usual values in practice.
The estimators are asymptotically normal by
Theorem~\ref{thm:CGJ1},
and by Theorems~\ref{thm:FiniteVar1} and \ref{thm:IF1},
the asymptotic variance is finite if and only if
\(
b > 1/2
\),
and the influence function is bounded if and only if
\(
b > 1
\).
But a bounded influence function does not protect a small
sample from a single extreme claim,
since its weight is of order
\(
n^{-b}
\)
by Proposition~\ref{prop:Max1}.
For example,
for
\(
n = 50
\),
this weight is too large for
\(
J(1.3, 1.6)
\),
but not for
\(
J(1.15, 4)
\)
and
\(
J(1.25, 9)
\).

It is observed from Sections~\ref{sec:SimStudy} and
\ref{sec:RealData} that,
for practical purposes,
\(
J(1.3, 1.6)
\)
is a reasonable choice only for the ETELL model with
\(
\beta
\)
not greater than about one and a nearly clean sample.
If some contamination is expected,
then MTM is the safer choice for both models.
If all the claims are to be retained,
then
\(
J(1, 2)
\)
or
\(
J(5, 5)
\)
can be selected,
which improve on MLE for
\(
5\%
\)
contamination,
but not as much as MTM.

Several ideas for further research follow from these results.
First,
the weight function in this paper is chosen from the
Kumaraswamy family.
It would be of interest to find the weight function with the
largest ARE among all those whose self-standardized
sensitivity is below a given level.
Second,
by Proposition~\ref{prop:Max1},
letting
\(
b
\)
grow with
\(
n
\)
would keep the weight of the largest claim below a given
level.
Further,
a smooth weight function which vanishes above a given rank,
for example a Kumaraswamy density on
\(
(0, \ol{\delta})
\),
would combine the advantages of
\(
J_{\delta}
\)
and of Kumaraswamy weights.
Finally,
it would be of interest to extend the estimators to
truncated and censored data as in \cite{pb22} and
\cite{MR4712558},
and to compare them with MWM.

\section*{Data and code availability}

The Norwegian fire claims data are available in the
\texttt{R} package \texttt{ReIns} of \cite{rv26}.
The code for all computations is available at \\
\url{https://github.com/chudamani-poudyal/ETE-G-L-Estimation}.

\newpage 

\renewcommand*{\bibfont}{\fontsize{10.95}{13}\selectfont}
\setlength{\bibitemsep}{5.00pt}
\printbibliography

\newpage 

\begin{appendices}

\baselineskip 6mm

\section{Proofs}
\label{app:Proofs}

In the appendices,
\(
C
\)
stands for a generic positive constant,
which can be different at each occurrence.

\begin{lemma}
\label{lemma:HTail1}
For the ETELL and ETELN models,
the following statements hold.
\begin{enumerate}[label=(\roman*)]
\item
\(
Y_{\beta}'
\)
in Eq.~\eqref{eqn:Yprime1}
is positive and continuous on
\(
[0, 1)
\).

\item
As
\(
u \to 1
\),
\(
Y_{\beta}(u) = \log(1/\ol{u}) - \log \eta_{\beta} + o(1)
\)
and
\(
Y_{\beta}'(u) = \ol{u}^{\, -1} + O(1)
\)
for the ETELL model,
and
\(
Y_{\beta}(u) \sim \sqrt{2 \log(1/\ol{u})}
\)
and
\(
Y_{\beta}'(u) \sim \lp \ol{u} \, Y_{\beta}(u) \rp^{-1}
\)
for the ETELN model.

\item
As
\(
u \to 1
\),
\(
H_{j}'(u) \sim \ol{u}^{\, -1} \ell_{j}(\ol{u})
\),
where
\(
\ell_{1}(s) = 1/\alpha
\)
and
\(
\ell_{2}(s) = 2 \alpha^{-2} \log(1/s)
\)
for the ETELL model,
and
\(
\ell_{1}(s) = \lp \alpha \sqrt{2 \log(1/s)} \rp^{-1}
\)
and
\(
\ell_{2}(s) = 2 \alpha^{-2}
\)
for the ETELN model.
\end{enumerate}

\begin{proof}
Part (i) is clear from Eq.~\eqref{eqn:Yprime1}.
For part (ii),
from Eqs.~\eqref{eqn:ETG_Q1} and \eqref{eqn:Yprime1},
as
\(
u \to 1
\),
we have
\begin{align*}
1 - \pi_{\beta}(u)
& =
\eta_{\beta} \, \ol{u} \lp 1 + O(\ol{u}) \rp
\quad
\mbox{and}
\quad
\pi_{\beta}'(u)
=
\eta_{\beta} \lp 1 + O(\ol{u}) \rp.
\end{align*}
For the ETELL model,
the results follow from
\(
Y_{\beta} = \log \lp \pi_{\beta}/(1 - \pi_{\beta}) \rp
\)
and
\(
Y_{\beta}'
=
\pi_{\beta}'/ \lp \pi_{\beta} (1 - \pi_{\beta}) \rp
\).
For the ETELN model,
we have
\(
Y_{\beta} = \Phi^{-1}(\pi_{\beta})
\)
and
\(
1 - \Phi(z) \sim \phi(z)/z
\)
as
\(
z \to \infty
\),
which follows from the inequalities of \citet{MR5558}.
Thus,
\(
Y_{\beta}
\sim
\sqrt{2 \log \lp 1/(1 - \pi_{\beta}) \rp}
\sim
\sqrt{2 \log(1/\ol{u})}
\),
and
\begin{align*}
Y_{\beta}'(u)
& =
\dfrac{\pi_{\beta}'(u)}{\phi \lp Y_{\beta}(u) \rp}
\sim
\dfrac{\eta_{\beta}}{Y_{\beta}(u) \lp 1 - \pi_{\beta}(u) \rp}
\sim
\dfrac{1}{\ol{u} \, Y_{\beta}(u)}.
\end{align*}
Finally,
part (iii) follows from part (ii) and
Eq.~\eqref{eqn:Yprime1}.
\end{proof}
\end{lemma}

\begin{proof}[Proof of Proposition~\ref{prop:Unique1}]
Let
\(
V
\)
be a random variable with density
\(
J
\),
and let
\(
\beta < \beta'
\)
in
\(
\mathcal{B}
\).
Define
\(
q_{1} := Y_{\beta}
\),
\(
q_{2} := Y_{\beta'}
\),
and
\(
r := q_{2}/q_{1}
\).
From Eq.~\eqref{eqn:kappa1},
\(
1/\kappa(\beta)
\)
is the coefficient of variation of
\(
q_{1}(V)
\).
So,
it is enough to establish that the coefficient of variation
of
\(
q_{2}(V)
\)
is larger than that of
\(
q_{1}(V)
\).
Consider the probability measures
\(
\nu
\)
and
\(
\lambda
\)
whose densities with respect to
\(
\Py
\)
are proportional to
\(
q_{1}(V)
\)
and
\(
q_{1}^{2}(V)
\),
respectively.
Since
\(
q_{2} = r \, q_{1}
\),
the claim is equivalent to
\(
\E_{\lambda}[r^{2}(V)] > \lp \E_{\nu}[r(V)] \rp^{2}
\).

First,
note that
\(
d \lambda/d \nu
\)
is proportional to
\(
q_{1}(V)
\),
which is an increasing function of
\(
V
\),
and
\(
r
\)
is nondecreasing by Condition (S).
From \cite{MR217826},
two nondecreasing functions of the same random variable are
nonnegatively correlated.
Thus,
under
\(
\nu
\)
and with
\(
\E_{\nu}[d \lambda/d \nu] = 1
\),
it follows that
\(
\E_{\lambda}[r(V)]
=
\E_{\nu}[(d \lambda/d \nu) \, r(V)]
\ge
\E_{\nu}[d \lambda/d \nu] \, \E_{\nu}[r(V)]
=
\E_{\nu}[r(V)]
\).
Second,
\(
r
\)
is not constant.
Indeed,
from Eq.~\eqref{eqn:Yprime1},
\(
r(0+)
=
Y_{\beta'}'(0)/Y_{\beta}'(0)
=
\varphi(\beta')/\varphi(\beta)
\),
where
\(
\varphi(\beta)
:=
\pi_{\beta}'(0)
=
\frac{1}{2} \int_{0}^{\log{2}} e^{- \beta t} \, dt
\)
is strictly decreasing,
so that
\(
r(0+) < 1
\),
but
\(
r(1-) = 1
\)
by Lemma~\ref{lemma:HTail1}(ii).
Since
\(
r
\)
is real analytic and not constant on
\(
(0,1)
\),
its level sets have Lebesgue measure zero.
So,
\(
r(V)
\)
is not almost surely constant under
\(
\lambda
\),
because
\(
\lambda
\)
has a positive density with respect to
\(
\Py
\).
Thus,
by Jensen's inequality,
\(
\E_{\lambda}[r^{2}(V)]
>
\lp \E_{\lambda}[r(V)] \rp^{2}
\ge
\lp \E_{\nu}[r(V)] \rp^{2}
\),
as required.
\end{proof}

\begin{proof}[Proof of Theorem~\ref{thm:CondS1}]
{\sc Step 1.}
For
\(
0 < u < 1
\),
let
\(
s := - \log \pi_{\beta}(u) \in (0, \log{2})
\).
From Eq.~\eqref{eqn:ETG_Q1},
\(
e^{\beta s} = 2^{\beta} - \lp 2^{\beta} - 1 \rp u
\),
so
\(
s
\)
is strictly decreasing in
\(
u
\).
Differentiating this identity with respect to
\(
\beta
\)
for fixed
\(
u
\),
it follows that
\(
\partial_{\beta} s = \zeta_{\beta}(s)
\),
where
\begin{align*}
\zeta_{\beta}(s)
& :=
\dfrac{c_{\beta} \lp 1 - e^{- \beta s} \rp - \beta s}
{\beta^{2}}
\quad
\mbox{and}
\quad
c_{\beta}
:=
\dfrac{\beta \log{2}}{1 - 2^{- \beta}},
\end{align*}
with
\(
c_{0} := 1
\)
and
\(
\zeta_{0}(s) := s (\log{2} - s)/2
\).
Since
\(
Y_{\beta}(u) = G_{0}^{-1} \lp e^{-s} \rp
\),
we have
\begin{align*}
\partial_{\beta} \log Y_{\beta}(u)
& =
- \chi(s) \, \zeta_{\beta}(s),
\quad
\mbox{where}
\quad
\chi(s)
:=
\dfrac{e^{-s}}{G_{0}'(y) \, y}
\quad
\mbox{with}
\quad
y
:=
G_{0}^{-1} \lp e^{-s} \rp > 0.
\end{align*}
Note that
\(
\chi > 0
\)
does not depend on
\(
\beta
\).
Therefore,
if
\(
\chi \zeta_{\beta}
\)
is nondecreasing in
\(
s
\)
for every
\(
\beta \in \mathcal{B}
\),
then
\(
\partial_{\beta} \log Y_{\beta}(u)
\)
is nondecreasing in
\(
u
\),
and so is
\(
\log{ 
\lp 
{Y_{\beta'}(u)}/{Y_{\beta}(u)}
\rp }
=
\int_{\beta}^{\beta'}
\partial_{\gamma} \log Y_{\gamma}(u) \, d\gamma
\)
for all
\(
\beta < \beta'
\)
in
\(
\mathcal{B}
\),
which is Condition (S).

{\sc Step 2.}
Clearly,
\(
c_{\beta} > 0
\),
\(
\zeta_{\beta}(0) = \zeta_{\beta}(\log{2}) = 0
\),
and
\(
- \zeta_{\beta}''(s) = c_{\beta} \, e^{- \beta s}
\).
Thus,
\begin{align*}
\zeta_{\beta}(s)
& =
c_{\beta}
\int_{0}^{\log{2}}
\Lambda(s, x) \, e^{- \beta x} \, dx,
\quad
\Lambda(s, x)
:=
\dfrac{\min\{s, x\} \lp \log{2} - \max\{s, x\} \rp}{\log{2}},
\end{align*}
and in particular
\(
\zeta_{\beta} > 0
\)
on
\(
(0, \log{2})
\).
Let
\(
0 < s_{1} < s_{2} < \log{2}
\).
Then,
\(
\Lambda(s_{2}, x)/\Lambda(s_{1}, x)
\)
is nondecreasing in
\(
x
\).
So,
if
\(
T_{k}
\)
has density proportional to
\(
\Lambda(s_{k}, x) \, e^{- \beta x}
\)
on
\(
(0, \log{2})
\),
\(
k = 1, 2
\),
then
\(
T_{1}
\)
is smaller than
\(
T_{2}
\)
in the likelihood ratio order,
and hence
\(
\E[T_{1}] \le \E[T_{2}]
\)
by \citet[Theorem~1.C.1]{MR2265633}.
Since
\(
\partial_{\beta} \log \zeta_{\beta}(s_{k})
=
\partial_{\beta} \log c_{\beta} - \E[T_{k}]
\),
it follows that
\begin{align*}
\partial_{\beta}
\log{ 
\lp 
\dfrac{\zeta_{\beta}(s_{2})}{\zeta_{\beta}(s_{1})}
\rp }
& =
\E[T_{1}] - \E[T_{2}]
\le
0.
\end{align*}
That is,
\(
\zeta_{\beta}(s_{2})/\zeta_{\beta}(s_{1})
\)
is nonincreasing in
\(
\beta
\).
Consequently,
if
\(
\chi \zeta_{\beta_{0}}
\)
is nondecreasing in
\(
s
\),
then so is
\(
\chi \zeta_{\beta}
\)
for every
\(
\beta \le \beta_{0}
\).
By Step~1,
it is therefore enough to consider
\(
\beta_{0} = \beta^{*}
\).

{\sc Step 3.}
Let
\(
f(\beta) := 2^{\beta} - 1 - \beta (\beta + 1) \log{2}
\).
Since
\(
f(0) = f'(0) = 0
\),
\(
f''(0) < 0
\),
and
\(
f''' > 0
\),
the function
\(
f
\)
is negative on
\(
(0, \beta^{*})
\)
and positive on
\(
(\beta^{*}, \infty)
\).
Further,
\(
f(3) = 7 - 12 \log{2} < 0
\)
and
\(
f(4) = 15 - 20 \log{2} > 0
\),
so that
\(
3 < \beta^{*} < 4
\).

Now,
let
\(
\beta_{0} := \beta^{*}
\),
\(
c := c_{\beta_{0}}
\),
and
\(
t := \log{2} - s \in (0, \log{2})
\).
Then,
\(
p := e^{-s} = e^{t}/2
\)
and
\(
y = G_{0}^{-1}(p)
\)
are strictly increasing in
\(
t
\).
Let
\(
h := G_{0}'(y)/p
\).
In this step,
the primes on functions of
\(
t
\)
denote the derivatives with respect to
\(
t
\),
so that
\(
p' = p
\)
and
\(
y' = 1/h
\).
Define
\begin{align*}
\mathcal{A}(t)
& :=
\dfrac{c}{\beta_{0}} \lp 1 - p^{\beta_{0}} \rp + \log{p},
\quad
\mathcal{Q}(t)
:=
y \, h,
\quad
\mbox{and}
\quad
\mathcal{K}(t)
:=
- \mathcal{Q}''(t).
\end{align*}
From Step~1,
\(
\chi(s) = 1/\mathcal{Q}(t)
\)
and
\(
\zeta_{\beta_{0}}(s) = \mathcal{A}(t)/\beta_{0}
\).
So,
it is enough to establish that
\(
(\mathcal{A}/\mathcal{Q})' < 0
\)
on
\(
(0, \log{2})
\).
For both models,
\(
\mathcal{Q} > 0
\)
on
\(
(0, \log{2})
\),
\(
\mathcal{Q}'(0) = 1
\),
and
\(
\mathcal{A}
\)
and
\(
\mathcal{Q}
\)
extend continuously to
\(
[0, \log{2}]
\)
with value zero at both endpoints,
since
\(
y \, G_{0}'(y) \to 0
\)
as
\(
y \to \infty
\).
Further,
since
\(
2^{\beta_{0}} - 1 = \beta_{0} (\beta_{0} + 1) \log{2}
\),
we have
\(
c \, 2^{-\beta_{0}} = 1/(\beta_{0} + 1)
\),
and hence
\begin{align*}
\mathcal{A}'(t)
& =
1 - c \, p^{\beta_{0}},
\quad
\mathcal{A}''(t)
=
- c \, \beta_{0} \, p^{\beta_{0}},
\quad
\mbox{and}
\quad
\mathcal{A}'(0)
=
- \mathcal{A}''(0)
=
\dfrac{\beta_{0}}{\beta_{0} + 1}
=:
k_{0}.
\end{align*}
Thus,
\(
\mathcal{A}
\)
is strictly concave,
and so
\(
\mathcal{A} > 0
\)
on
\(
(0, \log{2})
\).
We now show for both models that
\(
\mathcal{K}(0) = 1
\),
\(
\mathcal{K} > 0
\),
\(
\mathcal{K}(t) \to \infty
\)
as
\(
t \to \log{2}
\),
and
\(
\mathcal{U} := \mathcal{K}' - \beta_{0} \mathcal{K}
\)
changes sign exactly once,
from negative to positive.

For the ETELL model,
\(
y = \log \lp p/(1 - p) \rp
\)
and
\(
h = 1 - p
\).
So,
\(
\mathcal{Q}' = 1 - p y
\),
and
\begin{align*}
\mathcal{K}
& =
p \lp y + \dfrac{1}{1 - p} \rp,
\quad
\mathcal{K}'
=
\mathcal{K} + \dfrac{p}{(1 - p)^{2}},
\end{align*}
from which the first three properties are clear.
Further,
\begin{align*}
\dfrac{\mathcal{U}}{p}
& =
\dfrac{1}{(1 - p)^{2}}
-
(\beta_{0} - 1)
\lp
y + \dfrac{1}{1 - p}
\rp
\quad
\mbox{and}
\quad
\dfrac{d}{dp} \lp \dfrac{\mathcal{U}}{p} \rp
=
\dfrac{2p - (\beta_{0} - 1)(1 - p)}{p (1 - p)^{3}}.
\end{align*}
Since
\(
\beta_{0} > 3
\),
the point
\(
p_{0} := (\beta_{0} - 1)/(\beta_{0} + 1)
\)
lies in
\(
(1/2, 1)
\),
and
\(
\mathcal{U}/p
\)
decreases on
\(
(1/2, p_{0})
\)
and increases on
\(
(p_{0}, 1)
\).
Since
\(
\mathcal{U}/p = 2 (3 - \beta_{0}) < 0
\)
at
\(
p = 1/2
\)
and
\(
\mathcal{U}/p \to \infty
\)
as
\(
p \to 1
\),
the claim on
\(
\mathcal{U}
\)
follows.

For the ETELN model,
\(
h = \phi(y)/p
\),
and so
\(
y'' = y' (1 + y y')
\).
Let
\(
\mathcal{V} := (y')^{2}
\),
\(
\mathcal{W} := y y'
\),
and
\(
\mathcal{H} := y^{2} + \mathcal{Q}
\).
Then,
since
\(
\mathcal{Q} = y/y'
\),
we have
\begin{align*}
\mathcal{V}'
& =
2 \mathcal{V} (1 + \mathcal{W}),
\quad
\mathcal{W}'
=
\mathcal{V} + \mathcal{W} + \mathcal{W}^{2},
\quad
\mathcal{Q}'
=
1 - \mathcal{H},
\quad
\mbox{and}
\quad
\mathcal{H}'
=
2 \mathcal{W} + 1 - \mathcal{H}
=
\mathcal{K}.
\end{align*}
Since
\(
y \ge 0
\)
and
\(
y' > 0
\),
we have
\(
\mathcal{W} \ge 0
\)
and
\(
\mathcal{H} \ge 0
\),
and then
\(
\mathcal{V}' > 0
\)
gives
\(
\mathcal{V} \ge \mathcal{V}(0) = \pi/2
\).
Also,
\(
\mathcal{K}(0) = 1
\),
since
\(
\mathcal{W}(0) = \mathcal{H}(0) = 0
\).
Differentiating,
it follows that
\begin{align*}
\mathcal{K}'
& =
2 \mathcal{V} + 2 \mathcal{W}^{2} + \mathcal{H} - 1
\quad
\mbox{and}
\quad
\mathcal{K}''
=
(4 + 8 \mathcal{W}) \mathcal{V}
+ 4 \mathcal{W}^{3} + 4 \mathcal{W}^{2} + 2 \mathcal{W} + 1
- \mathcal{H}.
\end{align*}
Thus,
\(
\mathcal{K}' \ge \pi - 1 > 0
\),
and so
\(
\mathcal{K} > 0
\).
As
\(
t \to \log{2}
\),
we have
\(
y \to \infty
\),
\(
y'/y = p/(y \phi(y)) \to \infty
\),
and
\(
\mathcal{Q} \to 0
\),
and hence
\(
\mathcal{K} = 1 + 2 y y' - y^{2} - \mathcal{Q} \to \infty
\).
Further,
a direct calculation gives
\begin{align*}
\mathcal{K}''' - 4 \mathcal{K}''
& =
8 \mathcal{V}^{2} - 6 \mathcal{V} - 5
+ 8 \mathcal{W} (\mathcal{V} - 1)
+ (36 \mathcal{V} - 6) \mathcal{W}^{2}
+ 4 \mathcal{W}^{3} + 12 \mathcal{W}^{4}
+ 5 \mathcal{H},
\end{align*}
which is positive,
since
\(
8 \mathcal{V}^{2} - 6 \mathcal{V} - 5
=
(4 \mathcal{V} - 5)(2 \mathcal{V} + 1)
>
0
\)
and all the other terms are nonnegative.
So,
\(
e^{-4t} \mathcal{K}''(t)
\)
is strictly increasing,
and since
\(
\mathcal{K}''(0) = 2 \pi + 1 > 0
\),
we have
\(
\mathcal{K}'' > 0
\).
Since
\(
\beta_{0} < 4
\),
it follows that
\(
\mathcal{U}''
=
(\mathcal{K}''' - 4 \mathcal{K}'') + (4 - \beta_{0}) \mathcal{K}''
>
0
\),
that is,
\(
\mathcal{U}
\)
is strictly convex with
\(
\mathcal{U}(0) = \pi - 1 - \beta_{0} < 0
\).
If
\(
\mathcal{U} \le 0
\)
on
\(
(0, \log{2})
\),
then
\(
e^{- \beta_{0} t} \mathcal{K}(t)
\)
is nonincreasing,
which contradicts
\(
\mathcal{K}(t) \to \infty
\)
as
\(
t \to \log{2}
\).
Thus,
\(
\mathcal{U}
\)
takes a positive value,
and by strict convexity,
it changes sign exactly once,
from negative to positive.

Now,
for both models,
let
\(
\mathcal{R}
:=
\mathcal{A}''/\mathcal{Q}''
=
c \, \beta_{0} \, p^{\beta_{0}}/\mathcal{K}
\),
so that
\(
\mathcal{R}'
=
- c \, \beta_{0} \, p^{\beta_{0}} \, \mathcal{U}/\mathcal{K}^{2}
\).
Thus,
\(
\mathcal{R}
\)
is first strictly increasing and then strictly decreasing,
with
\(
\mathcal{R}(0) = k_{0}
\)
and
\(
\mathcal{R}(t) \to 0
\)
as
\(
t \to \log{2}
\).
For
\(
0 < k \le k_{0}
\),
let
\(
\mathcal{T}_{k} := \mathcal{A} - k \mathcal{Q}
\).
Then,
there is a unique
\(
t_{k} \in (0, \log{2})
\)
with
\(
\mathcal{R}(t_{k}) = k
\),
and since
\(
\mathcal{T}_{k}'' = \mathcal{K} (k - \mathcal{R})
\),
\(
\mathcal{T}_{k}
\)
is strictly concave on
\(
[0, t_{k}]
\)
and strictly convex on
\(
[t_{k}, \log{2}]
\),
with
\(
\mathcal{T}_{k}(0) = \mathcal{T}_{k}(\log{2}) = 0
\)
and
\(
\mathcal{T}_{k}'(0) = k_{0} - k
\).
In particular,
\(
\mathcal{T}_{k_{0}}'(0) = 0
\),
so
\(
\mathcal{T}_{k_{0}} < 0
\)
on
\(
(0, t_{k_{0}}]
\)
by strict concavity,
and also on
\(
(t_{k_{0}}, \log{2})
\)
by convexity,
since
\(
\mathcal{T}_{k_{0}}(t_{k_{0}}) < 0
\)
and
\(
\mathcal{T}_{k_{0}}(\log{2}) = 0
\).
That is,
\(
0 < \mathcal{A}/\mathcal{Q} < k_{0}
\)
on
\(
(0, \log{2})
\).

Finally,
fix
\(
t_{0} \in (0, \log{2})
\)
and let
\(
k := \mathcal{A}(t_{0})/\mathcal{Q}(t_{0}) \in (0, k_{0})
\),
so that
\(
\mathcal{T}_{k}(t_{0}) = 0
\).
If
\(
t_{0} \le t_{k}
\),
then
\(
\mathcal{T}_{k}'(t_{0}) < 0
\)
by strict concavity on
\(
[0, t_{0}]
\),
since
\(
\mathcal{T}_{k}(0) = \mathcal{T}_{k}(t_{0}) = 0
\).
If
\(
t_{0} > t_{k}
\),
then
\(
\mathcal{T}_{k}'(t_{0}) < 0
\)
by strict convexity on
\(
[t_{0}, \log{2}]
\),
since
\(
\mathcal{T}_{k}(t_{0}) = \mathcal{T}_{k}(\log{2}) = 0
\).
In both cases,
\(
(\mathcal{A}/\mathcal{Q})'(t_{0})
=
\mathcal{T}_{k}'(t_{0})/\mathcal{Q}(t_{0})
<
0
\).
Since
\(
t = \log{2} - s
\),
it follows that
\(
\chi \zeta_{\beta_{0}}
\)
is strictly increasing in
\(
s
\).
Thus,
by Steps~1 and 2,
Condition (S) holds on
\(
(-\infty, \beta^{*}]
\).

{\sc Step 4.}
Let
\(
\beta^{*} \le \beta < \beta'
\).
From the expansion of
\(
Y_{\beta}
\)
in Section~\ref{sec:StratI},
as
\(
u \to 0
\),
\(
r := Y_{\beta'}/Y_{\beta}
\)
satisfies
\begin{align*}
r(u)
& =
r(0+)
\lp
1 + \dfrac{\omega_{\beta'} - \omega_{\beta}}{2} \, u + o(u)
\rp
\quad
\mbox{with}
\quad
r(0+)
=
\dfrac{Y_{\beta'}'(0)}{Y_{\beta}'(0)}
>
0.
\end{align*}
Further,
\(
\omega_{\beta}'
=
- f(\beta) / \lp \beta^{2} \, 2^{\beta} \rp
\),
where
\(
f
\)
is positive on
\(
(\beta^{*}, \infty)
\)
by Step~3.
Thus,
\(
\omega_{\beta'} < \omega_{\beta}
\),
so
\(
r(u) < r(0+)
\)
for all sufficiently small
\(
u > 0
\),
that is,
\(
r
\)
is not nondecreasing,
and Condition (S) fails on every interval of positive
length which contains a point greater than
\(
\beta^{*}
\).
\end{proof}

As a consequence of Eq.~\eqref{eqn:KumTail1} and
Lemma~\ref{lemma:HTail1}(iii),
as
\(
u \to 1
\),
it follows that
\begin{align}
\label{eqn:Integrand1}
u J(u) H_{j}'(u)
& \sim
a^{b} b \, \ol{u}^{\, b - 2} \ell_{j}(\ol{u})
\quad
\mbox{and}
\quad
\ol{u} \, J(u) H_{j}'(u)
\sim
a^{b} b \, \ol{u}^{\, b - 1} \ell_{j}(\ol{u}).
\end{align}
Also,
for every
\(
\epsilon > 0
\),
\(
C^{-1} \lp \log(1/s) \rp^{-1/2}
\le
\ell_{j}(s)
\le
C s^{-\epsilon}
\)
for all sufficiently small
\(
s > 0
\).
Since
\(
H_{j}'
\)
is bounded near
\(
u = 0
\)
and
\(
J
\)
is integrable,
we define
\begin{align}
\label{eqn:AB1}
A_{j}(t)
& :=
\int_{0}^{t} u J(u) H_{j}'(u) \, du
<
\infty
\quad
\mbox{and}
\quad
B_{j}(t)
:=
\int_{t}^{1} \ol{u} \, J(u) H_{j}'(u) \, du
<
\infty,
\quad
0 < t < 1,
\end{align}
so that
\(
\psi_{j} = A_{j} - B_{j}
\).
Note that
\(
B_{j}(0+) < \infty
\)
and
\(
B_{j}(t) \to 0
\)
as
\(
t \to 1
\)
for all
\(
b > 0
\).

\begin{proof}[Proof of Theorem~\ref{thm:CGJ1}]
Let
\(
\xi_{1:n} \le \cdots \le \xi_{n:n}
\)
be the order statistics of an iid sample from the uniform
distribution on
\(
(0,1)
\).
Since
\(
H_{j} = h_{j} \circ Q
\)
is nondecreasing,
\(
\{h_{j}(X_{i:n})\}
\)
and
\(
\{H_{j}(\xi_{i:n})\}
\)
have the same joint distribution.
So,
with
\(
J_{n}(t) := J(i/(n+1))
\)
for
\(
(i-1)/n < t \le i/n
\),
we have
\begin{align*}
\wh{\mu}_{j}
& \stackrel{d}{=}
\dfrac{T_{n,j}}{S_{n}},
\quad
T_{n,j}
:=
\dfrac{1}{n}
\sum_{i=1}^{n}
J \lp \dfrac{i}{n+1} \rp H_{j}(\xi_{i:n}),
\quad
S_{n}
:=
\dfrac{1}{n}
\sum_{i=1}^{n}
J \lp \dfrac{i}{n+1} \rp
=
\int_{0}^{1} J_{n}(t) \, dt.
\end{align*}

{\sc Step 1.}
We apply \cite[Theorem~1]{MR0301846} to
\(
T_{n,j}
\).
Clearly,
for
\(
0 < u < 1
\),
\begin{align}
\label{eqn:BoundsJH}
J(u)
& \le
C \lp 1 + u^{a-1} + \ol{u}^{\, b-1} \rp,
\quad
|J'(u)|
\le
C \lp 1 + u^{a-2} + \ol{u}^{\, b-2} \rp,
\\
\label{eqn:BoundsH}
H_{j}(u)
& \le
C u \lp 1 + \log(1/\ol{u}) \rp^{2},
\end{align}
where the bound \eqref{eqn:BoundsH} follows from
Lemma~\ref{lemma:HTail1}.
If
\(
(i-1)/n < t \le i/n
\),
then
\(
i/(n+1)
\)
lies in the same interval,
and
\begin{align}
\label{eqn:GridPoint1}
\dfrac{i}{n+1}
& \ge
\dfrac{t}{2}
\quad
\mbox{and}
\quad
1 - \dfrac{i}{n+1}
\ge
\dfrac{\ol{t}}{2}.
\end{align}
Define
\(
\tau_{1} := \max \{1 - a, 0\}
\)
and
\(
\tau_{2} := \max \{1 - b, 0\}
\),
and choose
\(
0 < \delta < \min \{b, 1\} - 1/2
\).
Then,
from \eqref{eqn:BoundsJH}--\eqref{eqn:GridPoint1},
both
\(
J
\)
and
\(
J_{n}
\)
are bounded by
\(
C t^{-\tau_{1}} \ol{t}^{\, -\tau_{2}}
\),
and
\(
H_{j}
\)
is bounded by
\(
C t^{-1/2 + \tau_{1} + \delta} \, \ol{t}^{\, -1/2 + \tau_{2} + \delta}
\),
because
\(
-1/2 + \tau_{2} + \delta < 0
\).
Further,
\(
J_{n} \to J
\)
uniformly on every compact subinterval of
\(
(0,1)
\).
Thus,
the assumptions of \cite[Theorem~1]{MR0301846} are
satisfied,
and together with Remarks~2 and 3 there,
it follows that
\begin{align*}
\sqrt{n}
\lp
T_{n,j} - \int_{0}^{1} J_{n}(t) H_{j}(t) \, dt
\rp
& \to
- \int_{0}^{1} J(t) \, \mathbb{U}(t) \, dH_{j}(t)
\quad
\mbox{in distribution, jointly for } j = 1, 2,
\end{align*}
where
\(
\mathbb{U}
\)
is a Brownian bridge.
The covariance matrix of the limit is
\(
\bm{\Sigma}
\),
since
\(
K(v,w)
\)
is the covariance function of
\(
\mathbb{U}
\).

{\sc Step 2.}
We now replace
\(
J_{n}
\)
by
\(
J
\)
and
\(
S_{n}
\)
by one.
For that,
it is enough to show that
\begin{align}
\label{eqn:Centering1}
\sqrt{n}
\int_{0}^{1}
\lp 1 + H_{j}(t) \rp
| J_{n}(t) - J(t) |
\, dt
& \to
0.
\end{align}
For
\(
1/n < t \le 1 - 1/n
\),
the mean value theorem along with \eqref{eqn:BoundsJH} and
\eqref{eqn:GridPoint1} gives
\(
|J_{n}(t) - J(t)|
\le
C n^{-1} \lp 1 + t^{a-2} + \ol{t}^{\, b-2} \rp
\).
For the remaining values of
\(
t
\),
we simply use
\(
|J_{n}(t) - J(t)| \le J_{n}(t) + J(t)
\).
Therefore,
\begin{align*}
\int_{0}^{1}
\lp 1 + H_{j} \rp
| J_{n} - J |
\, dt
& \le
\dfrac{C}{n}
\int_{1/n}^{1 - 1/n}
\lp 1 + \log(1/\ol{t}) \rp^{2}
\lp 1 + t^{a-2} + \ol{t}^{\, b-2} \rp
dt \\
& \quad
+
C
\int_{0}^{1/n} \lp 1 + t^{a-1} \rp dt
+
C
\int_{1 - 1/n}^{1}
\lp 1 + \log(1/\ol{t}) \rp^{2}
\lp 1 + \ol{t}^{\, b-1} \rp
dt \\
& =
O \lp n^{- \min \{a, b, 1\}} (\log{n})^{3} \rp,
\end{align*}
which proves \eqref{eqn:Centering1},
because
\(
a > 1/2
\)
and
\(
b > 1/2
\).
Since
\(
\int_{0}^{1} J(t) \, dt = 1
\),
we get
\(
\sqrt{n} (S_{n} - 1) \to 0
\)
and
\(
\sqrt{n} \lp \int_{0}^{1} J_{n} H_{j} \, dt - \mu_{j} \rp
\to
0
\).
Hence,
the limit in Step~1 is also the limit of
\(
\sqrt{n} \lp \wh{\mu}_{j} - \mu_{j} \rp
\)
by Slutsky's theorem.

Finally,
the second equality in Eq.~\eqref{eqn:Sigma1} follows from
\(
\sigma_{jk} = \E[IF(X; \mu_{j}, F) \, IF(X; \mu_{k}, F)]
\)
and
\(
IF(X; \mu_{j}, F) = \psi_{j}(F(X))
\),
where
\(
F(X)
\)
is uniform on
\(
(0,1)
\).
\end{proof}

\begin{proof}[Proof of Theorem~\ref{thm:FiniteVar1}]
Since
\(
J
\),
\(
H_{j}'
\),
and
\(
K
\)
are nonnegative,
\(
\sigma_{jj} \in [0, \infty]
\)
is well defined.
For
\(
v \le w
\),
we have
\(
K(v,w) = v \, \ol{w}
\).
So,
by symmetry and with the notation of Eq.~\eqref{eqn:AB1},
for any
\(
0 < t_{0} < 1
\),
\begin{align*}
\sigma_{jj}
& =
2 \int_{0}^{1}
v J(v) H_{j}'(v) \, B_{j}(v) \, dv
\le
2 A_{j}(t_{0}) B_{j}(0+)
+
2 \int_{t_{0}}^{1}
v J(v) H_{j}'(v) \, B_{j}(v) \, dv,
\end{align*}
and hence
\(
\sigma_{jj}
\)
is finite if and only if the last integral is finite.
From Eq.~\eqref{eqn:Integrand1},
with
\(
s = \ol{v}
\)
and
\(
t_{0}
\)
close to one,
this integral is bounded from below and above by constant
multiples of
\begin{align*}
I
& :=
\int_{0}^{\ol{t}_{0}}
s^{b-2} \ell_{j}(s)
\lp
\int_{0}^{s} r^{b-1} \ell_{j}(r) \, dr
\rp
ds.
\end{align*}

If
\(
b > 1/2
\),
then choose
\(
0 < \epsilon < b - 1/2
\).
Since
\(
\ell_{j}(s) \le C s^{-\epsilon}
\),
it follows that
\(
I
\le
C \int_{0}^{\ol{t}_{0}} s^{2b - 2 - 2 \epsilon} \, ds
<
\infty
\),
as
\(
2b - 2 - 2 \epsilon > -1
\).

If
\(
b \le 1/2
\),
then note that
\(
\ell_{j}(r) \ge C \ell_{j}(s)
\)
for
\(
s/2 \le r \le s
\).
So,
the inner integral is at least
\(
C s^{b} \ell_{j}(s)
\),
and with
\(
\ell_{j}^{2}(s) \ge C / \log(1/s)
\),
we get
\begin{align*}
I
& \ge
C \int_{0}^{\ol{t}_{0}} s^{2b - 2} \, \ell_{j}^{2}(s) \, ds
\ge
C \int_{0}^{\ol{t}_{0}} \dfrac{ds}{s \log(1/s)}
=
\infty.
\end{align*}

Finally,
\(
\sigma_{12}^{2} \le \sigma_{11} \sigma_{22}
\)
follows from the Cauchy--Schwarz inequality applied to the
double integrals over
\(
[1/m, 1 - 1/m]^{2}
\),
which are covariances since
\(
K
\)
is the covariance function of a Brownian bridge,
and from the monotone convergence theorem as
\(
m \to \infty
\),
since all the integrands are nonnegative.
Thus,
\(
\sigma_{12}
\)
is finite for
\(
b > 1/2
\).
\end{proof}

\begin{proof}[Proof of Proposition~\ref{prop:RootN1}]
Define
\(
T := \log(X/\theta)
\)
and let
\(
T_{1:n} \le \cdots \le T_{n:n}
\)
be the corresponding order statistics.
From Lemma~\ref{lemma:Rep1},
\(
T \stackrel{d}{=} H_{1}(U)
\).
So,
with
\(
t = H_{1}(u)
\),
the hazard rate of
\(
T
\)
is
\(
\lambda(t)
=
1/ \lp \ol{u} \, H_{1}'(u) \rp
\);
see,
e.g.,
\citet[Definition~2.7]{MR3890025}.
By Lemma~\ref{lemma:HTail1},
\(
\lambda
\)
is positive and continuous on
\(
[0, \infty)
\),
and as
\(
t \to \infty
\),
\(
\lambda(t) \to \alpha
\)
for the ETELL and
\(
\lambda(t) \sim \alpha Y_{\beta}(u) = \alpha^{2} t
\)
for the ETELN model.
Thus,
there are constants
\(
0 < \lambda_{0} < C
\)
such that
\(
\lambda_{0} \le \lambda(t) \le C (1 + t)
\)
for all
\(
t \ge 0
\).
Consequently,
\(
\Py(T > t) \le e^{- \lambda_{0} t}
\),
and for
\(
t > q \ge 0
\),
the conditional density of
\(
T
\)
given
\(
T > q
\)
satisfies
\begin{align}
\label{eqn:CondDen1}
\lambda(t) \exp \lp - \int_{q}^{t} \lambda(s) \, ds \rp
& \le
C (1 + t) \, e^{- \lambda_{0} (t - q)}
\le
C (1 + q),
\end{align}
where the last inequality follows from
\(
1 + t = (1 + q) + (t - q)
\)
and
\(
x \, e^{- \lambda_{0} x} \le 1/(e \lambda_{0})
\)
for
\(
x \ge 0
\).

{\em Proof of (i).}
Let
\(
\mathcal{F}_{n}
\)
be the
\(
\sigma
\)-field
generated by
\(
X_{1:n}, \ldots, X_{n-1:n}
\).
Then,
\(
\wh{\mu}_{j} = R_{n} + w_{n} \, h_{j}(X_{n:n})
\),
where
\(
R_{n}
\)
is
\(
\mathcal{F}_{n}
\)-measurable,
and given
\(
\mathcal{F}_{n}
\),
\(
T_{n:n}
\)
has the distribution of
\(
T
\)
given
\(
T > q
\)
with
\(
q = T_{n-1:n}
\),
by \citet[Theorems~2.4.1 and 2.4.3]{MR2399836}.
Consider the event
\(
E_{n} := \{ 1 \le T_{n-1:n} \le t_{n} \}
\)
with
\(
t_{n} := 2 \lambda_{0}^{-1} \log{n}
\).
Since
\(
\Py(T_{n-1:n}
>
t_{n})
\le
n \, e^{- \lambda_{0} t_{n}}
=
1/n
\)
and
\(
\Py(T_{n-1:n} < 1) \to 0
\),
we have
\(
\Py(E_{n}) \to 1
\).
On
\(
E_{n}
\),
by \eqref{eqn:CondDen1},
the conditional density of
\(
h_{1}(X_{n:n}) = T_{n:n}
\)
is at most
\(
C (1 + t_{n})
\),
and so is that of
\(
h_{2}(X_{n:n}) = T_{n:n}^{2}
\),
since the change of variable divides the density by
\(
2 T_{n:n} \ge 2
\).

Now,
\(
\sqrt{n} \, | \wh{\mu}_{j} - c_{n} | \le M
\)
if and only if
\(
h_{j}(X_{n:n})
\)
lies in an interval of length
\(
2M/(\sqrt{n} \, w_{n})
\)
whose endpoints are
\(
\mathcal{F}_{n}
\)-measurable.
Therefore,
\begin{align*}
\Py \lp \sqrt{n} \, | \wh{\mu}_{j} - c_{n} | \le M \rp
& \le
\Py(E_{n}^{c})
+
\dfrac{2 M C (1 + t_{n})}{\sqrt{n} \, w_{n}}
\to
0,
\end{align*}
because
\(
\sqrt{n} \, w_{n} \sim a^{b} b \, n^{1/2 - b}
\)
by Proposition~\ref{prop:Max1}(ii) and
\(
b < 1/2
\).

{\em Proof of (ii).}
Assume that
\(
n \Var(\wh{\mu}_{j})
\)
does not diverge to infinity.
Then,
there is a constant
\(
C_{0} > 0
\)
such that
\(
n \Var(\wh{\mu}_{j}) \le C_{0}
\)
along a subsequence.
By Chebyshev's inequality with
\(
M = \sqrt{2 C_{0}}
\),
along this subsequence we have
\begin{align*}
\Py \lp \sqrt{n} \, | \wh{\mu}_{j} - \E[\wh{\mu}_{j}] | \le M \rp
& \ge
1 - \dfrac{n \Var(\wh{\mu}_{j})}{M^{2}}
\ge
\dfrac{1}{2},
\end{align*}
which contradicts (i) with
\(
c_{n} = \E[\wh{\mu}_{j}]
\).

{\em Proof of (iii).}
From Step~1 of the proof of Theorem~\ref{thm:CondS1},
with
\(
s = - \log \pi_{\beta}(u)
\),
we have
\(
\partial_{\beta} Y_{\beta}(u)
=
- \zeta_{\beta}(s) \, e^{-s}/G_{0}' \lp Y_{\beta}(u) \rp
\),
which is continuous in
\(
(\beta, u) \in \R \times [0, 1)
\).
As
\(
u \to 1
\),
locally uniformly in
\(
\beta
\),
we have
\(
\zeta_{\beta}(s) \le C s \le C \ol{u}
\),
and by Lemma~\ref{lemma:HTail1}(ii) and its proof,
\(
G_{0}' \lp Y_{\beta}(u) \rp \ge C \ol{u}
\)
for the ETELL and
\(
G_{0}' \lp Y_{\beta}(u) \rp \ge C \ol{u} \, Y_{\beta}(u)
\)
for the ETELN model.
Thus,
\(
\partial_{\beta} Y_{\beta}(u)
\)
is bounded in
\(
u
\),
locally uniformly in
\(
\beta
\).
Since also
\(
Y_{\beta}(u) \le C \lp 1 + \log(1/\ol{u}) \rp
\)
and
\(
J(u) \lp 1 + \log(1/\ol{u}) \rp
\)
is integrable,
it follows from Eq.~\eqref{eqn:StratI_mu1} and the dominated
convergence theorem that
\(
\bm{\mu}(\bm{\vartheta})
\)
is continuously differentiable.
So,
there exist
\(
\delta > 0
\)
and
\(
C > 0
\)
such that
\(
| \mu_{j}(\bm{\vartheta}') - \mu_{j}(\bm{\vartheta}) |
\le
C \| \bm{\vartheta}' - \bm{\vartheta} \|
\)
whenever
\(
\| \bm{\vartheta}' - \bm{\vartheta} \| \le \delta
\).
If
\(
\bm{\mu}(\bm{\vartheta}') = \wh{\bm{\mu}}
\)
and
\(
\sqrt{n} \, \| \bm{\vartheta}' - \bm{\vartheta} \| \le M
\),
then for
\(
n \ge (M/\delta)^{2}
\),
it follows that
\(
\sqrt{n} \, | \wh{\mu}_{j} - \mu_{j}(\bm{\vartheta}) |
\le
C M
\).
By (i) with
\(
c_{n} = \mu_{j}(\bm{\vartheta})
\),
the probability of this event converges to zero.
\end{proof}

\begin{proof}[Proof of Theorem~\ref{thm:IF1}]
{\em Proof of (i).}
From Eq.~\eqref{eqn:psiFun1},
\(
IF(x; \mu_{j}, F) = \psi_{j}(F(x))
\);
see,
e.g.,
\citet[Chapter~8]{MR595165}.
Since
\(
\psi_{j}'(t) = J(t) H_{j}'(t) \ge 0
\),
the influence function is nondecreasing,
and its value at
\(
x = \theta
\)
is
\(
-B_{j}(0+)
\),
which is finite.
So,
it is bounded if and only if
\(
\psi_{j}(1-) = A_{j}(1-) < \infty
\).
From Eq.~\eqref{eqn:Integrand1},
this is the case if
\(
b > 1
\).
If
\(
b \le 1
\),
then
\(
\ol{u}^{\, b-2} \ell_{j}(\ol{u})
\ge
C \lp \ol{u} \sqrt{\log(1/\ol{u})} \rp^{-1}
\)
near
\(
u = 1
\),
which is not integrable,
and hence
\(
A_{j}(1-) = \infty
\).

{\em Proof of (ii).}
Let
\(
t = F(x)
\).
From Eq.~\eqref{eqn:ETELL_Tail1},
\(
\ol{t} \sim \eta_{\beta}^{-1} (\theta/x)^{\alpha}
\)
as
\(
x \to \infty
\).
If
\(
b < 1
\),
then from Eq.~\eqref{eqn:Integrand1} with
\(
\ell_{1} = 1/\alpha
\),
we have
\begin{align*}
\psi_{1}(t)
& \sim
A_{1}(t)
\sim
\dfrac{a^{b} b}{\alpha (1 - b)} \, \ol{t}^{\, b-1}
\sim
\dfrac{a^{b} b \, \eta_{\beta}^{1-b}}{\alpha (1 - b)}
\lp \dfrac{x}{\theta} \rp^{\alpha (1 - b)}.
\end{align*}
If
\(
b = 1
\),
then
\(
u J(u) = a u^{a} = a + O(\ol{u})
\)
and
\(
H_{1}'(u) = (\alpha \ol{u})^{-1} + O(1)
\)
by Lemma~\ref{lemma:HTail1}(ii).
Thus,
\(
\psi_{1}(t)
=
(a/\alpha) \log(1/\ol{t}) + O(1)
=
a \log(x/\theta) + O(1)
\).

{\em Proof of (iii).}
Since
\(
\bm{D}
\)
is nonsingular,
\(
\bm{D} \bm{\psi}(F(x))
\)
is bounded if and only if both
\(
\psi_{1}
\)
and
\(
\psi_{2}
\)
are bounded,
that is,
if and only if
\(
b > 1
\)
by (i).
Now,
let
\(
b \le 1
\).
Then,
\(
\psi_{1}(t), \psi_{2}(t) \to \infty
\)
as
\(
t \to 1
\),
and by L'H{\^o}pital's rule,
\(
\psi_{2}(t)/\psi_{1}(t)
\)
has the same limit as
\(
H_{2}'(t)/H_{1}'(t) = 2 H_{1}(t)
\),
which is infinite.
Let
\(
\bm{e} = (e_{1}, e_{2})^{\intercal} \ne \bm{0}
\).
If
\(
e_{2} \ne 0
\),
then
\(
e_{1} \psi_{1}(t) + e_{2} \psi_{2}(t)
\sim
e_{2} \psi_{2}(t)
\)
as
\(
t \to 1
\),
since
\(
\psi_{1}(t)/\psi_{2}(t) \to 0
\).
If
\(
e_{2} = 0
\),
then it is equal to
\(
e_{1} \psi_{1}(t)
\)
with
\(
e_{1} \ne 0
\).
Thus,
every nontrivial linear combination of
\(
\psi_{1}
\)
and
\(
\psi_{2}
\)
is unbounded,
in particular for both rows of
\(
\bm{D}
\).
\end{proof}

\section{A single transformation 
with two weight functions}
\label{sec:StratII}

The
\(
L
\)-estimators
of Section~\ref{sec:LEst}
use two transformations,
\(
h_{1}
\)
and
\(
h_{2}
\),
with a common weight function
\(
J
\).
We call this approach Strategy I.
Here,
we consider the other possibility,
called Strategy II,
which uses the single transformation
\(
h(x) = \log(x/\theta)
\)
with two different Kumaraswamy weights
\(
J_{1} = J(a_{1}, b_{1})
\)
and
\(
J_{2} = J(a_{2}, b_{2})
\).

\subsection{Estimation and uniqueness}

Similar to Eqs.~\eqref{eqn:SLM1} and \eqref{eqn:PLM1},
for
\(
j = 1, 2
\),
the sample and population
\(
L
\)-moments
are
\begin{align}
\label{eqn:SII_LM1}
\wh{\mu}_{j}
& =
\sum_{i=1}^{n} w_{i,j} \, h(X_{i:n}),
\quad
w_{i,j}
=
J_{j} \lp \dfrac{i}{n+1} \rp
\lp
\sum_{k=1}^{n} J_{j} \lp \dfrac{k}{n+1} \rp
\rp^{-1},
\quad
\mu_{j}
=
\int_{0}^{1} J_{j}(u) H_{1}(u) \, du.
\end{align}
From Lemma~\ref{lemma:Rep1},
and similar to Eq.~\eqref{eqn:StratI_mu1},
we have
\(
\mu_{j} = m_{(j)}(\beta)/\alpha
\)
with
\(
m_{(j)}(\beta) := \int_{0}^{1} J_{j}(u) Y_{\beta}(u) \, du
\).
Thus,
similar to
\(
\kappa(\beta)
\)
in Eq.~\eqref{eqn:kappa1},
the ratio
\(
\rho(\beta) := m_{(2)}(\beta)/m_{(1)}(\beta)
\)
does not depend on
\(
\alpha
\).
As in Eq.~\eqref{eqn:StratI_est1},
the estimators,
together with the determinant of the Jacobian matrix
\(
\bm{M}
\)
defined as in Eq.~\eqref{eqn:StratI_M1},
are given by
\begin{align}
\label{eqn:StratII_est1}
\rho \lp \wh{\beta}_{\mbox{\tiny L}} \rp
& =
\dfrac{\wh{\mu}_{2}}{\wh{\mu}_{1}}
\quad
\mbox{and}
\quad
\wh{\alpha}_{\mbox{\tiny L}}
=
\dfrac{m_{(1)} \lp \wh{\beta}_{\mbox{\tiny L}} \rp}
{\wh{\mu}_{1}},
\quad
\mbox{with}
\quad
\det(\bm{M})
=
- \dfrac{m_{(1)}^{2}(\beta) \, \rho'(\beta)}{\alpha^{3}}.
\end{align}
As for Strategy I,
Eq.~\eqref{eqn:StratI_est1},
we need to solve only one nonlinear equation in
\(
\beta
\),
and then
\(
\wh{\alpha}_{\mbox{\tiny L}}
\)
is explicit.
Further,
\(
\wh{\alpha}_{\mbox{\tiny L}} > 0
\),
since
\(
m_{(1)}(\beta) > 0
\)
and
\(
\wh{\mu}_{1} > 0
\).

The proofs of Theorems~\ref{thm:CGJ1} and
\ref{thm:FiniteVar1} consider each component separately.
Therefore,
both theorems hold for Strategy II,
where
\(
J(v)J(w)
\)
is replaced by
\(
J_{j}(v)J_{k}(w)
\)
in Eq.~\eqref{eqn:Sigma1},
\(
J
\)
is replaced by
\(
J_{j}
\)
in Eq.~\eqref{eqn:psiFun1},
and the conditions on
\(
a
\)
and
\(
b
\)
are replaced by the same conditions on
\(
\min \{a_{1}, a_{2}\}
\)
and
\(
\min \{b_{1}, b_{2}\}
\),
respectively.
Similarly,
Proposition~\ref{prop:RootN1} holds if
\(
b_{j} < 1/2
\)
for some
\(
j \in \{1, 2\}
\),
with the statements (i) and (ii) for that
\(
j
\).

\begin{note}
\label{note:Span1}
The estimating equation for
\(
\beta
\),
that is,
the first equation of Eq.~\eqref{eqn:StratII_est1},
depends on
\(
J_{2}
\)
only through the linear span of
\(
\{J_{1}, J_{2}\}
\).
Indeed,
if
\(
J_{2}^{*} = \omega J_{2} + (1 - \omega) J_{1}
\)
with
\(
\omega \ne 0
\)
is also a density,
then
\(
\rho^{*}(\beta) = \omega \rho(\beta) + 1 - \omega
\),
and hence
\(
J_{2}
\)
and
\(
J_{2}^{*}
\)
lead to the same ARE in Eq.~\eqref{eqn:ARE1}.
If,
in addition,
the sums of
\(
J_{1}(k/(n+1))
\)
and
\(
J_{2}(k/(n+1))
\)
over
\(
k = 1, \ldots, n
\)
are equal,
then
\(
\wh{\mu}_{2}^{*}/\wh{\mu}_{1}
=
\omega \wh{\mu}_{2}/\wh{\mu}_{1} + 1 - \omega
\),
and the estimates
\(
\lp \wh{\alpha}_{\mbox{\tiny L}}, \wh{\beta}_{\mbox{\tiny L}} \rp
\)
with
\(
J_{2}
\)
and with
\(
J_{2}^{*}
\)
coincide exactly.
For example,
with
\(
J_{1} = J(1,1)
\),
the pair
\(
J(1,2) = 2 - 2u
\)
and
\(
J(2,1) = 2u
\)
satisfies
\(
J(1,2) = 2 J_{1} - J(2,1)
\),
which explains the two identical rows of
Table~\ref{table:RealData_II}.
\qed
\end{note}

The following result gives a condition for the uniqueness of the
solution of the first equation of
Eq.~\eqref{eqn:StratII_est1},
and hence of
\(
\lp 
\wh{\alpha}_{\mbox{\tiny L}}, 
\wh{\beta}_{\mbox{\tiny L}} 
\rp
\).

\begin{prop}
\label{prop:Unique_II}
Assume that Condition (S) of Section~\ref{sec:StratI} holds
on
\(
\mathcal{B}
\).
If
\(
J_{2}/J_{1}
\)
is monotone and not constant on
\(
(0,1)
\),
then
\(
\rho(\beta)
\)
is strictly monotone on
\(
\mathcal{B}
\),
and hence the first equation of Eq.~\eqref{eqn:StratII_est1}
has at most one solution in
\(
\mathcal{B}
\).

\begin{proof}
Let
\(
\beta < \beta'
\)
in
\(
\mathcal{B}
\)
and
\(
r := Y_{\beta'}/Y_{\beta}
\),
which is nondecreasing by Condition (S) and not constant,
as shown in the proof of 
Proposition~\ref{prop:Unique1} 
in Appendix~\ref{app:Proofs}.
For
\(
k = 1, 2
\),
let
\(
\nu_{k}
\)
be the probability measure on
\(
(0,1)
\)
with density proportional to
\(
Y_{\beta} J_{k}
\).
Then,
\begin{align*}
\dfrac{\rho(\beta')}{\rho(\beta)}
& =
\dfrac{\E_{\nu_{2}}[r]}{\E_{\nu_{1}}[r]}
\quad
\mbox{and}
\quad
\E_{\nu_{2}}[r]
=
\E_{\nu_{1}} \left[ \dfrac{d \nu_{2}}{d \nu_{1}} \, r \right],
\end{align*}
where
\(
d \nu_{2}/d \nu_{1}
\)
is proportional to
\(
J_{2}/J_{1}
\).
If
\(
J_{2}/J_{1}
\)
is nondecreasing,
then both
\(
d \nu_{2}/d \nu_{1}
\)
and
\(
r
\)
are nondecreasing and nonconstant continuous functions,
and again as in the proof of 
Proposition~\ref{prop:Unique1}, 
their covariance under
\(
\nu_{1}
\)
is positive.
Thus,
\(
\E_{\nu_{2}}[r] > \E_{\nu_{1}}[r]
\)
and
\(
\rho
\)
is strictly increasing.
Similarly,
if
\(
J_{2}/J_{1}
\)
is nonincreasing,
then
\(
\rho
\)
is strictly decreasing.
\end{proof}
\end{prop}

By Theorem~\ref{thm:CondS1},
the assumption of Proposition~\ref{prop:Unique_II} holds on
\(
\mathcal{B} = (-\infty, \beta^{*}]
\)
for both models.
For example,
\(
J_{2}/J_{1}
\)
is monotone if
\(
J_{1} = J(1,1)
\)
and
\(
J_{2}
\)
is either
\(
J(a,1)
\)
with
\(
a \ne 1
\)
or
\(
J(1,b)
\)
with
\(
b \ne 1
\),
but not if
\(
J_{2} = J(4,2)
\),
where Table~\ref{table:ARE_II} shows the loss of efficiency.

\subsection{Efficiency and influence function}

With
\(
J_{1} = J(1,1)
\),
we have
\(
w_{i,1} = 1/n
\),
so that
\(
\wh{\mu}_{1}
\)
is the sample mean of
\(
\log(X_{i}/\theta)
\),
and the ARE values are computed from Eq.~\eqref{eqn:ARE1},
where
\(
\bm{S}_{\mbox{\tiny L}}
\)
is as in Eq.~\eqref{eqn:DeltaMethod1}
with
\(
\bm{\Sigma}
\)
and
\(
\bm{M}
\)
of Strategy II,
and they are provided in Table~\ref{table:ARE_II}.
The maximum values,
\(
0.998
\)
for ETELL and
\(
0.991
\)
for ETELN,
are similar to those of Strategy I in Table~\ref{table:ARE_I}.
But the ARE drops sharply near
\(
J_{2} = J(4, 2)
\).
For the ETELL model with
\(
b = 2
\),
\(
\rho'(0.5)
\)
passes through zero near
\(
a = 3.7
\),
so that
\(
\det(\bm{M}) \approx 0
\)
and the two equations carry almost the same information
about
\(
\beta
\).

\begin{table}[hbt!]
\caption{ARE of Strategy II estimators with $J_{1} = J(1,1)$
and $J_{2} = J(a,b)$ relative to MLE for $\beta = 0.5$ and
any $\alpha > 0$.}
\label{table:ARE_II}
\centering
\small
\begin{tabular}{c|ccccc||ccccc}
\hline
& \multicolumn{5}{c||}{ETELL, $b$}
& \multicolumn{5}{c}{ETELN, $b$} \\
\cline{2-11}
$a$ & 0.8 & 1.0 & 2.0 & 7.0 & 12.0 & 0.8 & 1.0 & 2.0 & 7.0 & 12.0 \\
\hline\hline
0.5 & .401 & .909 & .909 & .481 & .317 & .419 & .812 & .812 & .401 & .262 \\
0.8 & .690 & .948 & .980 & .662 & .508 & .855 & .861 & .910 & .562 & .425 \\
1.2 & .815 & .977 & .997 & .815 & .688 & .956 & .904 & .976 & .709 & .585 \\
2.0 & .874 & \textbf{.998} & .830 & .947 & .877 & .981 & .952 & .867 & .864 & .776 \\
4.0 & .872 & .987 & .139 & .838 & .904 & .978 & .988 & .247 & .818 & .861 \\
5.0 & .859 & .972 & .447 & .684 & .815 & .970 & \textbf{.991} & .513 & .656 & .784 \\
\hline
\end{tabular}

For $a = 0.5$,
the entries are for the unnormalized weights
(Appendix~\ref{sec:NormSmallA}).
\end{table}

The following result is the counterpart of
Theorem~\ref{thm:IF1}(iii) for Strategy II.
In Theorem~\ref{thm:IF1}(iii),
both
\(
L
\)-moments use the same weight function
\(
J = J(a,b)
\),
so that the boundedness depends only on
\(
b
\),
and if
\(
b \le 1
\),
then both components are unbounded.
For Strategy II,
the two
\(
L
\)-moments use
\(
J_{1}
\)
and
\(
J_{2}
\),
and hence the boundedness depends on both
\(
b_{1}
\)
and
\(
b_{2}
\).
Further,
if only one of them is greater than one,
then whether a component is bounded depends on the entries of
\(
\bm{D}
\).

\begin{prop}
\label{prop:IF_II}
Assume that
\(
\bm{M}
\)
is nonsingular,
write
\(
\bm{D} = \bm{M}^{-1} = [d_{kj}]_{k,j=1}^{2}
\),
and label the weights so that
\(
b_{1} \le b_{2}
\).
Then,
for Strategy II,
\(
IF(x; \wh{\bm{\vartheta}}_{\mbox{\tiny L}}, F)
\)
is bounded if and only if
\(
b_{1} > 1
\).
Moreover,
for
\(
k = 1, 2
\),
the following statements hold for the
\(
k
\)-th
component of
\(
IF(x; \wh{\bm{\vartheta}}_{\mbox{\tiny L}}, F)
\).
\begin{enumerate}[label=(\roman*)]
\item
If
\(
b_{1} \le 1 < b_{2}
\),
then the
\(
k
\)-th
component is bounded if and only if
\(
d_{k1} = 0
\).

\item
If
\(
b_{1} < b_{2} \le 1
\),
then the
\(
k
\)-th
component is unbounded.

\item
If
\(
b_{1} = b_{2} = b \le 1
\),
then the
\(
k
\)-th
component is unbounded whenever
\(
d_{k1} + (a_{2}/a_{1})^{b} \, d_{k2} \ne 0
\).
\end{enumerate}

\begin{proof}
The proof of Theorem~\ref{thm:IF1}(i) holds for each
\(
J_{j}
\).
That is,
\(
\psi_{j}
\),
given by Eq.~\eqref{eqn:psiFun1} with
\(
J
\)
replaced by
\(
J_{j}
\),
is nondecreasing,
\(
\psi_{j}(0+)
\)
is finite,
and
\(
\psi_{j}(t) \to \infty
\)
as
\(
t \to 1
\)
if and only if
\(
b_{j} \le 1
\).
As in Section~\ref{sec:IF},
\(
IF(x; \wh{\bm{\vartheta}}_{\mbox{\tiny L}}, F)
=
\bm{D} \bm{\psi}(F(x))
\).
Since
\(
\bm{D}
\)
is nonsingular,
\(
\bm{D} \bm{\psi}
\)
is bounded if and only if both
\(
\psi_{1}
\)
and
\(
\psi_{2}
\)
are bounded,
which proves the first statement.
The
\(
k
\)-th
component is
\(
d_{k1} \psi_{1} + d_{k2} \psi_{2}
\).

(i) Here
\(
\psi_{2}
\)
is bounded and
\(
\psi_{1}(t) \to \infty
\),
and the statement is immediate.

(ii) Both
\(
\psi_{1}
\)
and
\(
\psi_{2}
\)
diverge,
and by L'H{\^o}pital's rule and Eq.~\eqref{eqn:KumTail1},
\begin{align*}
\lim_{t \to 1}
\dfrac{\psi_{2}(t)}{\psi_{1}(t)}
& =
\lim_{t \to 1}
\dfrac{J_{2}(t) H_{1}'(t)}{J_{1}(t) H_{1}'(t)}
=
\lim_{t \to 1}
\dfrac{a_{2}^{b_{2}} b_{2}}{a_{1}^{b_{1}} b_{1}} \,
\ol{t}^{\, b_{2} - b_{1}}
=
0.
\end{align*}
So,
if
\(
d_{k1} \ne 0
\),
then the
\(
k
\)-th
component is
\(
\psi_{1} \lp d_{k1} + o(1) \rp
\).
If
\(
d_{k1} = 0
\),
then
\(
d_{k2} \ne 0
\)
and the
\(
k
\)-th
component is
\(
d_{k2} \psi_{2}
\).
Both of them are unbounded.

(iii) As in (ii),
\(
\psi_{2}(t)/\psi_{1}(t) \to (a_{2}/a_{1})^{b}
\).
Hence,
the
\(
k
\)-th
component is
\(
\psi_{1} \lp d_{k1} + (a_{2}/a_{1})^{b} \, d_{k2} + o(1) \rp
\),
which gives the desired result.
\end{proof}
\end{prop}

Therefore,
Strategy II with
\(
J_{1} = J(1,1)
\)
always has an unbounded influence function,
no matter what
\(
J_{2}
\)
is.
For a bounded influence function,
we need
\(
\min \left\{ b_{1}, b_{2} \right\}
>
1
\).
For example,
\(
J_{1} = J(1, 1.3)
\)
and
\(
J_{2} = J(3, 1.3)
\)
lead to a bounded influence function with the ARE of
\(
0.974
\)
for ETELL and
\(
0.900
\)
for ETELN,
which are lower than the values
\(
0.998
\)
and
\(
0.948
\)
of Strategy I with the single weight
\(
J(1, 1.3)
\)
in Table~\ref{table:GES1}.

\subsection{Norwegian fire claims}

The Strategy II fits for the sampled and the modified sampled
data of Section~\ref{sec:RealData_Sub} are summarized in
Table~\ref{table:RealData_II},
and the corresponding Strategy I fits are provided in
Table~\ref{table:RealData1}.
Even after the modification,
\(
\wh{\alpha} > 1
\)
for all the estimators,
but the estimates move noticeably,
which is in line with the unbounded influence function of
Proposition~\ref{prop:IF_II}.
For
\(
J_{2} = J(1.8, 1.1)
\),
the estimated
\(
(\mbox{VaR}_{p}, \mbox{CTE}_{p})
\)
given by Eq.~\eqref{eqn:VaR_ETG1}
in kNOK changes from
\(
(11{,}174, 27{,}693)
\)
to
\(
(23{,}836, 109{,}371)
\)
for
\(
p = 0.99
\),
and from
\(
(16{,}910, 41{,}868)
\)
to
\(
(41{,}028, 188{,}056)
\)
for
\(
p = 0.995
\).

\begin{table}[hbt!]
\caption{Strategy II fits with $J_{1} = J(1,1)$ for the
sampled and the modified sampled Norwegian fire claims
($n = 50$).}
\label{table:RealData_II}
\centering
\small
\begin{tabular}{l|c|cccc||cccc}
\hline
& & \multicolumn{4}{c||}{Sampled data}
& \multicolumn{4}{c}{Modified sampled data} \\
\cline{3-10}
$J_{2}$ & $w_{n}$
& $\wh{\alpha}$ & $\wh{\beta}$ & $D_{n}$ & $W_{n}$
& $\wh{\alpha}$ & $\wh{\beta}$ & $D_{n}$ & $W_{n}$ \\
\hline\hline
$J(1, 2)$ & $7.8 \times 10^{-4}$ & 1.93 & $-1.72$ & .110 & .116 & 1.15 & 0.69 & .099 & .092 \\
$J(2, 1)$ & $3.9 \times 10^{-2}$ & 1.93 & $-1.72$ & .110 & .116 & 1.15 & 0.69 & .099 & .092 \\
$J(1.8, 1.1)$ & $2.8 \times 10^{-2}$ & 1.68 & $-0.75$ & .099 & .087 & 1.28 & 0.07 & .093 & .099 \\
$J(2.2, 1.1)$ & $3.4 \times 10^{-2}$ & 1.73 & $-0.95$ & .101 & .089 & 1.17 & 0.60 & .097 & .092 \\
\hline
\end{tabular}

The column $w_{n}$ is the weight of the largest claim for
$J_{2}$ (see Proposition~\ref{prop:Max1}),
and for $J_{1}$ this weight is $0.02$.
\end{table}

In summary,
Strategy II has no advantage over Strategy I in terms of
efficiency,
it requires two weight functions with
\(
b > 1
\)
for a bounded influence function,
and the uniqueness of the solution depends on the choice of
the weights.
For these reasons,
this paper focuses on Strategy I in
Section~\ref{sec:LEst}.

\section{Normalization of the weights for small {\em a}}
\label{sec:NormSmallA}

Theorem~\ref{thm:CGJ1} assumes that
\(
a > 1/2
\).
In this appendix,
we show that this condition is needed only because the
weights are normalized.
With the unnormalized weights
\(
n^{-1} J(i/(n+1))
\)
of Note~\ref{note:Norm1},
define
\begin{align}
\label{eqn:UnnormLM1}
\wt{\mu}_{j}
& :=
\dfrac{1}{n}
\sum_{i=1}^{n}
J \lp \dfrac{i}{n+1} \rp h_{j}(X_{i:n})
\quad
\mbox{and}
\quad
S_{n}
:=
\dfrac{1}{n}
\sum_{i=1}^{n}
J \lp \dfrac{i}{n+1} \rp,
\quad
\mbox{so that}
\quad
\wh{\mu}_{j}
=
\dfrac{\wt{\mu}_{j}}{S_{n}}.
\end{align}

\begin{prop}
\label{prop:Norm1}
Consider the ETELL or the ETELN model and let
\(
J = J(a,b)
\)
with
\(
a > 0
\)
and
\(
b > 1/2
\).
Then,
for
\(
j = 1, 2
\),
the following statements hold.
\begin{enumerate}[label=(\roman*)]
\item
\(
\sqrt{n} \lp \wt{\mu}_{j} - \mu_{j} \rp
\to
N(0, \sigma_{jj})
\)
in distribution for all
\(
a > 0
\),
where
\(
\sigma_{jj}
\)
is given by Eq.~\eqref{eqn:Sigma1}.

\item
If
\(
a < \min \{b, 1\}
\),
then
\(
S_{n} - 1
=
a b \, \zeta(1 - a) \, n^{-a} + O \lp n^{- \min \{2a, b, 1\}} \rp
\),
where
\(
\zeta
\)
is the Riemann zeta function and
\(
\zeta(1 - a) < 0
\).

\item
If
\(
a = 1/2
\),
then
\(
\sqrt{n} \lp \wh{\mu}_{j} - \mu_{j} \rp
\to
N \lp - \mu_{j} b \, \zeta(1/2)/2, \sigma_{jj} \rp
\)
in distribution,
and if
\(
a < 1/2
\),
then
\(
\sqrt{n} \, | \wh{\mu}_{j} - \mu_{j} | \to \infty
\)
in probability.
\end{enumerate}

\begin{proof}
{\em Proof of (i).}
Note that
\(
\wt{\mu}_{j} \stackrel{d}{=} T_{n,j}
\),
where
\(
T_{n,j}
\)
is defined in the proof of Theorem~\ref{thm:CGJ1} in
Appendix~\ref{app:Proofs}.
Step~1 there does not use
\(
a > 1/2
\),
except for the choice of
\(
\delta
\),
for which
\(
0 < \delta < \min \{b, 1\} - 1/2
\)
with
\(
\tau_{1}
\)
as there,
is still sufficient,
because
\(
-1/2 + \tau_{1} + \delta < 1
\)
and
\(
H_{j}(u) \le C u
\)
near
\(
u = 0
\)
by Lemma~\ref{lemma:HTail1}(i).
In Step~2,
we only need to replace
\(
J_{n}
\),
defined there,
by
\(
J
\),
that is,
to show that
\(
\sqrt{n} \int_{0}^{1} H_{j} | J_{n} - J | \, dt \to 0
\).
Since
\(
H_{j}(t) \le C t
\)
for
\(
t \le 1/2
\),
the contribution of
\(
(0, 1/2]
\)
is at most
\begin{align*}
\dfrac{C}{n}
\int_{1/n}^{1/2} t \lp 1 + t^{a-2} \rp dt
+
C \int_{0}^{1/n} t \lp 1 + t^{a-1} \rp dt
& =
O(n^{-1}),
\end{align*}
and the contribution of
\(
(1/2, 1)
\)
does not depend on
\(
a
\).

{\em Proof of (ii).}
First,
let
\(
b = 1
\),
that is,
\(
J(u) = a u^{a-1}
\).
For
\(
0 < s < 1
\),
we have
\begin{align*}
\sum_{i=1}^{n} i^{-s}
& =
\dfrac{n^{1-s}}{1-s} + \zeta(s) + O(n^{-s}),
\end{align*}
see,
e.g.,
\cite[Theorem~3.2(b)]{MR434929}.
With
\(
s = 1 - a
\),
it follows that
\(
S_{n}
=
a n^{-1} (n+1)^{1-a} \sum_{i=1}^{n} i^{a-1}
=
1 + a \, \zeta(1-a) \, n^{-a} + O(n^{-1})
\).
Further,
since
\(
x^{-s}
\)
is decreasing,
\(
\sum_{i=1}^{n} i^{-s} \le 1 + (n^{1-s} - 1)/(1-s)
\),
which implies that
\(
\zeta(s) \le - s/(1-s) < 0
\).

For general
\(
b
\),
write
\(
J(u) = a b \, u^{a-1} + r(u)
\).
Then,
\(
S_{n} - 1 = b \lp S_{n}^{(a,1)} - 1 \rp + R_{n}
\),
where
\(
S_{n}^{(a,1)}
\)
corresponds to
\(
J(a,1)
\)
and
\(
R_{n}
\)
is the error of the Riemann sum for
\(
\int_{0}^{1} r(u) \, du
\).
Near
\(
u = 0
\),
\(
r(u) = O(u^{2a-1})
\)
is either monotone or of bounded variation,
and near
\(
u = 1
\),
\(
r(u) = O(1 + \ol{u}^{\, b-1})
\),
where
\(
J
\)
is monotone and
\(
a b \, u^{a-1}
\)
is smooth.
By comparing the sum with the integral near both endpoints,
we get
\(
R_{n} = O \lp n^{- \min \{2a, b, 1\}} \rp
\),
as required.

{\em Proof of (iii).}
From Eq.~\eqref{eqn:UnnormLM1},
we have
\begin{align*}
\sqrt{n} \lp \wh{\mu}_{j} - \mu_{j} \rp
& =
\dfrac{1}{S_{n}}
\left[
\sqrt{n} \lp \wt{\mu}_{j} - \mu_{j} \rp
-
\mu_{j} \sqrt{n} (S_{n} - 1)
\right],
\end{align*}
where
\(
S_{n} \to 1
\)
and
\(
\mu_{j} > 0
\).
By (ii),
\(
\sqrt{n} (S_{n} - 1)
\)
converges to
\(
b \, \zeta(1/2)/2
\)
if
\(
a = 1/2
\),
and it diverges to
\(
-\infty
\)
if
\(
a < 1/2
\).
The result follows from (i) and Slutsky's theorem.
\end{proof}
\end{prop}

That is,
the normalization adds a deterministic term of order
\(
n^{-a}
\),
which is not negligible if
\(
a \le 1/2
\),
and it disappears slowly.
For example,
for
\(
J(0.3, 1)
\),
we have
\(
S_{n} = 0.798
\),
\(
0.896
\),
and
\(
0.947
\)
for
\(
n = 10^{2}
\),
\(
10^{3}
\),
and
\(
10^{4}
\),
respectively.
Its effect on the estimators is clear from
Table~\ref{table:SmallA},
where the estimates of
\(
\beta
\)
are far away from the true value and the RE decreases as
\(
n
\)
increases.
With the unnormalized weights,
the standardized mean of
\(
\wh{\beta}
\)
is about
\(
0.97
\)
for
\(
n = 1000
\).

\begin{table}[hbt!]
\caption{Standardized means and REs for $J(0.3, 1)$ and for
the weights which are not included in
Table~\ref{table:Sim1},
with the same design and notation as in that table.}
\label{table:SmallA}
\centering
\footnotesize
\setlength{\tabcolsep}{4pt}
\begin{tabular}{c|c|c|cccc|cccc|c}
\hline
& & $\wh{\alpha}/\alpha$
& \multicolumn{4}{c|}{$\wh{\beta}/\beta$}
& \multicolumn{4}{c|}{RE} & \\
\cline{3-11}
Model & Weight & $n{=}100$ & 100 & 250 & 500 & 1000 & 100 & 250 & 500 & 1000 & NR \\
\hline\hline
ETELL & $J(0.3, 1)$ & 1.20 & $-$3.49 & $-$2.27 & $-$1.60 & $-$1.09 & .291 & .267 & .240 & .217 & 0.0 \\
 & $J(0.8, 1)$ & 1.05 & 0.50 & 0.77 & 0.88 & 0.93 & .846 & .887 & .907 & .927 & 1.1 \\
 & $J(2, 1)$ & 1.06 & 0.56 & 0.81 & 0.91 & 0.96 & .722 & .740 & .752 & .766 & 1.8 \\
 & $J(4, 12)$ & 0.94 & 2.00 & 1.70 & 1.42 & 1.19 & .422 & .355 & .348 & .389 & 24.3 \\
\hline
ETELN & $J(0.3, 1)$ & 1.18 & $-$3.49 & $-$2.28 & $-$1.62 & $-$1.11 & .271 & .247 & .222 & .202 & 0.0 \\
 & $J(0.8, 1)$ & 1.03 & 0.59 & 0.82 & 0.90 & 0.94 & .896 & .962 & .961 & .974 & 0.1 \\
 & $J(2, 1)$ & 1.03 & 0.80 & 0.93 & 0.96 & 0.98 & .846 & .902 & .898 & .911 & 0.3 \\
 & $J(4, 12)$ & 0.94 & 1.89 & 1.60 & 1.31 & 1.13 & .346 & .305 & .309 & .339 & 19.7 \\
\hline
\end{tabular}
\end{table}

For completeness,
with the unnormalized weights and
\(
a = 0.5
\),
the ARE values corresponding to Table~\ref{table:ARE_I} for
\(
b = 0.8, 1, 1.3, 2, 5, 9
\)
are
\(
.713
\),
\(
.945
\),
\(
.965
\),
\(
.668
\),
\(
.119
\),
\(
.025
\)
for ETELL and
\(
.948
\),
\(
.980
\),
\(
.859
\),
\(
.532
\),
\(
.088
\),
\(
.018
\)
for ETELN,
respectively.

\begin{note}
\label{note:IME2}
We now provide the details of Note~\ref{note:IME1}.
For the models of \cite{MR4943111},
as
\(
u \to 1
\),
\(
\log Q(u) = \alpha^{-1} \log(1/\ol{u}) + O(1)
\)
for the Pareto and Fr{\'e}chet models,
as for the ETELL model,
and
\(
\log Q(u) \sim \sigma \sqrt{2 \log(1/\ol{u})}
\)
for the lognormal model,
as for the ETELN model.
So,
the proof of Theorem~\ref{thm:FiniteVar1} shows that the
asymptotic variance is infinite if
\(
b \le 1/2
\).
For the lognormal and Fr{\'e}chet models,
the log-claim is also unbounded from below,
because as
\(
u \to 0
\),
\(
\log Q(u) \sim - \sigma \sqrt{2 \log(1/u)}
\)
and
\(
\log Q(u) = - \alpha^{-1} \log \log(1/u) + O(1)
\),
respectively.
Then,
the same arguments near
\(
u = 0
\)
show that the asymptotic variance is also infinite if
\(
a < 1/2
\),
and for the lognormal model if
\(
a = 1/2
\)
as well.
\qed
\end{note}

\section{Simulations for \texorpdfstring{$b \le 1/2$}{b <= 1/2}}
\label{sec:Rate}

In this appendix,
we illustrate Theorem~\ref{thm:FiniteVar1} and
Proposition~\ref{prop:RootN1} via simulation for the
\(
L
\)-estimators of Strategy I in Section~\ref{sec:StratI},
that is,
with
\(
h_{1}
\)
and
\(
h_{2}
\)
in Eq.~\eqref{eqn:hFun1} and the weights
\(
J(1, b)
\),
at
\(
(\alpha, \beta) = (2, 0.5)
\).
The finite-sample REs of
\(
\lp \wh{\alpha}_{\mbox{\tiny L}}, \wh{\beta}_{\mbox{\tiny L}} \rp
\),
given by Eq.~\eqref{eqn:FRE1},
for the ETELL model are provided in
Table~\ref{table:REvsN1},
where the last column is the ARE given by
Eq.~\eqref{eqn:ARE1}.
For
\(
b < 1/2
\),
the ARE is zero by Theorem~\ref{thm:FiniteVar1},
and the RE decreases toward zero as
\(
n
\)
increases,
which is in line with Proposition~\ref{prop:RootN1}.
For
\(
b > 1/2
\),
the RE is close to the ARE.
Table~\ref{table:nVar1} provides the values of
\(
n \Var(\wh{\mu}_{1})
\),
with
\(
\wh{\mu}_{1}
\)
given by Eq.~\eqref{eqn:SLM1},
for both models.
For
\(
b = 0.8
\),
they are stable,
which is consistent with Theorem~\ref{thm:CGJ1}.
In the boundary case
\(
b = 1/2
\),
they increase with
\(
n
\)
for both models,
which is consistent with the infinite asymptotic variance of
Theorem~\ref{thm:FiniteVar1}.
The increase is much slower for ETELN,
because as
\(
u \to 1
\),
\(
Y_{\beta}(u)
\)
grows like
\(
\sqrt{2 \log(1/\ol{u})}
\)
for ETELN and like
\(
\log(1/\ol{u})
\)
for ETELL,
see Lemma~\ref{lemma:HTail1}(ii).
The samples are generated by
\texttt{numpy.random.default\_rng} with the seeds
\(
2026
\)
and
\(
2027
\)
for Tables~\ref{table:REvsN1} and \ref{table:nVar1},
respectively.

\begin{table}[hbt!]
\centering
\caption{Finite-sample RE of the Strategy I $L$-estimators
with $J(1, b)$ for the ETELL model with
$(\alpha, \beta) = (2, 0.5)$,
based on $2000$ samples.
The last column is the ARE given by
Eq.~\eqref{eqn:ARE1}.}
\label{table:REvsN1}
\small
\begin{tabular}{lccccc}
\hline
$J(a, b)$ & $n = 10^{2}$ & $n = 10^{3}$ & $n = 10^{4}$ & $n = 10^{5}$ & ARE \\
\hline
$J(1, 0.3)$  & 0.039 & 0.025 & 0.012 & 0.004 & 0 \\
$J(1, 0.45)$ & 0.151 & 0.114 & 0.070 & 0.040 & 0 \\
$J(1, 0.8)$  & 0.618 & 0.642 & 0.626 & 0.640 & 0.635 \\
$J(1, 1.3)$  & 0.931 & 0.960 & 0.956 & 1.007 & 0.998 \\
\hline
\end{tabular}
\end{table}

\begin{table}[hbt!]
\centering
\caption{Simulated values of $n \Var(\wh{\mu}_{1})$,
with $\wh{\mu}_{1}$ given by Eq.~\eqref{eqn:SLM1},
for the Strategy I weights $J(1, b)$ with
$(\alpha, \beta) = (2, 0.5)$,
based on $4000$ samples.}
\label{table:nVar1}
\small
\begin{tabular}{llcccc}
\hline
Model & $b$ & $n = 10^{2}$ & $n = 10^{3}$ & $n = 10^{4}$ & $n = 10^{5}$ \\
\hline
ETELL & 0.5 & 0.875 & 1.357 & 1.820 & 2.416 \\
ETELL & 0.8 & 0.408 & 0.415 & 0.438 & 0.429 \\
ETELN & 0.5 & 0.171 & 0.220 & 0.255 & 0.278 \\
ETELN & 0.8 & 0.100 & 0.102 & 0.106 & 0.108 \\
\hline
\end{tabular}
\end{table}

\section{Computational details}
\label{sec:Comp}

All the computations are performed in \texttt{Python} with
the \texttt{NumPy} and \texttt{SciPy} libraries,
and the code is available as mentioned in the Data and code
availability statement.

\subsection{Numerical integration and normalized weights}

The population
\(
L
\)-moments,
the functions
\(
m_{k}(\beta)
\)
in Eq.~\eqref{eqn:StratI_mu1},
\(
m_{(j)}(\beta)
\)
in Appendix~\ref{sec:StratII},
and
\(
\psi_{j}
\)
in Eq.~\eqref{eqn:psiFun1},
the matrix
\(
\bm{\Sigma}
\)
in Eq.~\eqref{eqn:Sigma1},
and the Fisher information
\(
\mathcal{I}
\)
in Section~\ref{sec:MLE} are integrals over
\(
u \in (0,1)
\).
We compute them with the change of variable
\(
z = \log(u/\ol{u})
\),
that is,
\(
u = (1 + e^{-z})^{-1}
\),
\(
\ol{u} = (1 + e^{z})^{-1}
\),
and
\(
du = u \, \ol{u} \, dz
\),
by the trapezoidal rule on
\(
180{,}001
\)
equally spaced values of
\(
z \in [-45, 45]
\).
Since
\(
\ol{u}
\)
is computed directly from
\(
z
\)
rather than as
\(
1 - u
\),
the grid resolves both endpoints of
\(
(0,1)
\)
down to
\(
(1 + e^{45})^{-1} \approx 2.9 \times 10^{-20}
\)
without cancellation.
To avoid the loss of accuracy for small
\(
|x|
\),
the expressions
\(
\log(1 + x)
\)
and
\(
e^{x} - 1
\)
are evaluated by the functions
\texttt{numpy.log1p}
and
\texttt{numpy.expm1},
respectively.
With
\(
c := 2^{\beta} - 1
\)
and
\(
\beta \ne 0
\),
the function
\(
\pi_{\beta}
\)
in Eq.~\eqref{eqn:ETG_Q1} becomes
\(
\pi_{\beta}(u) = (1 + c \, \ol{u})^{-1/\beta}
\).
Thus,
\begin{align*}
1 - \pi_{\beta}(u)
& =
- \mbox{expm1} \lp - \beta^{-1} \mbox{log1p}(c \, \ol{u}) \rp
\quad
\mbox{and}
\quad
\dfrac{1 - \pi_{\beta}(u)}{\pi_{\beta}(u)}
=
\mbox{expm1} \lp \beta^{-1} \mbox{log1p}(c \, \ol{u}) \rp,
\end{align*}
from which
\(
Y_{\beta}(u)
\)
defined in Lemma~\ref{lemma:Rep1} is computed as
\(
- \log \lp (1 - \pi_{\beta}(u))/\pi_{\beta}(u) \rp
\)
for the ETELL and as
\(
- \Phi^{-1} \lp 1 - \pi_{\beta}(u) \rp
\)
for the ETELN model.
Similarly,
\(
1 - u^{a} = - \mbox{expm1}(a \log{u})
\)
in
\(
J(u; a, b)
\)
of Eq.~\eqref{eqn:KumDen1}.
The functions
\(
\psi_{j}
\)
are computed by cumulative trapezoidal sums,
\(
\bm{\Sigma}
\)
from the second expression in Eq.~\eqref{eqn:Sigma1},
and
\(
\bm{M}
\)
in Eq.~\eqref{eqn:StratI_M1} by central differences with step
\(
10^{-5}
\).

The results are verified in several ways.
The entry
\(
\mathcal{I}_{\beta \beta}
\)
agrees to machine precision with its closed form
\(
\beta^{-2} - 2^{\beta} (\log{2})^{2}/(2^{\beta} - 1)^{2}
\),
given in Section~\ref{sec:MLE}.
For the ETELN model with
\(
(\alpha, \beta) = (2, 0.5)
\),
the matrix
\(
\mathcal{I}
\)
agrees with the expected negative Hessian and with the
sample covariance matrix of the scores for
\(
2 \times 10^{6}
\)
simulated claims.
The asymptotic covariance matrix
\(
n^{-1} \bm{S}_{\mbox{\tiny L}}
\)
of the
\(
J(1,2)
\)-weighted
estimators for the ETELL model,
given by Eq.~\eqref{eqn:DeltaMethod1},
agrees within about
\(
8\%
\)
with the Monte Carlo covariance matrix from
\(
600
\)
samples of size
\(
2000
\),
which is within the Monte Carlo error.
On the other hand,
fixed Gauss--Legendre rules on
\(
[0,1]
\),
see,
e.g.,
\citet[Section~3.5(v)]{MR2723248},
place no nodes close enough to
\(
u = 1
\)
to resolve the singularity of the integrand there,
which can lead to too high ARE values for
\(
b < 1
\),
and to positive values for
\(
b \le 1/2
\),
where the ARE is zero.

Next,
we consider the normalized weights.
From Eq.~\eqref{eqn:UnnormLM1},
with
\(
\wh{\Delta}
\)
as in Note~\ref{note:Norm1},
it follows that
\begin{align*}
\wt{\mu}_{2} - \wt{\mu}_{1}^{2}
& =
S_{n}
\lp
\wh{\Delta} - (S_{n} - 1) \, \wh{\mu}_{1}^{2}
\rp,
\end{align*}
which is negative if
\(
S_{n} > 1 + \wh{\Delta}/\wh{\mu}_{1}^{2}
\).
This can happen even if
\(
S_{n} - 1
\)
is small,
because
\(
\wh{\mu}_{1}^{2}
\)
can be large.
For example,
consider the sampled data of Section~\ref{sec:RealData_Sub}
with
\(
h_{1}(x) = \log{x}
\),
for which
\(
\wh{\mu}_{1} \approx 7
\).
Then,
with
\(
J(1.3, 1.4)
\),
we have
\(
S_{50} = 1.015
\)
and
\(
\wt{\mu}_{2} - \wt{\mu}_{1}^{2} = -0.42
\).
This issue does not occur with the normalized weights,
as shown in Note~\ref{note:Norm1}.
Also,
with the normalized weights,
\(
h_{1}(x) = \log{x}
\)
and
\(
h_{1}(x) = \log(x/\theta)
\)
lead to the same estimates.

\subsection{Computation of the estimates}

For the Norwegian fire claims of
Section~\ref{sec:RealData},
we evaluate
\(
\kappa(\beta) - \wh{\kappa}
\)
for Strategy I in Eq.~\eqref{eqn:StratI_est1},
or
\(
\rho(\beta) - \wh{\mu}_{2}/\wh{\mu}_{1}
\)
for Strategy II in Eq.~\eqref{eqn:StratII_est1},
at
\(
60
\)
equally spaced values of
\(
\beta
\)
in
\(
[-15, -0.01]
\)
and
\(
40
\)
equally spaced values in
\(
[0.01, 3.5]
\).
The first sign change is located and refined by the method
of \cite{MR1886182},
as implemented in \texttt{scipy.\allowbreak
optimize.\allowbreak brentq},
with an absolute tolerance of
\(
10^{-10}
\).
A solution in
\(
(-0.01, 0.01)
\)
is still bracketed by the adjacent grid values.
If there is no sign change,
then we report that there is no solution.
In this case,
as mentioned in Section~\ref{sec:StratI},
for Strategy I,
we take the minimizer of
\(
|\kappa(\beta) - \wh{\kappa}|
\)
over the interval of length two centered at the best grid
value and restricted to
\(
[-15, 3.5]
\),
and for Strategy II,
we take the best grid value.
Finally,
\(
\wh{\alpha}_{\mbox{\tiny L}}
\)
is computed explicitly from the second equation of
Eq.~\eqref{eqn:StratI_est1} or
Eq.~\eqref{eqn:StratII_est1}.
Since
\(
\kappa
\)
is strictly decreasing on
\(
[-15, 3.5]
\)
for all the weight functions used,
by Proposition~\ref{prop:Unique1} and Theorem~\ref{thm:CondS1},
no solution of Eq.~\eqref{eqn:StratI_est1} in this interval
can be missed.

For the simulations of Sections~\ref{sec:SimClean} and
\ref{sec:SimContam},
\(
\kappa(\beta)
\)
and
\(
v(\beta)
\)
are tabulated for each weight function at
\(
1500
\)
equally spaced values of
\(
\beta
\)
in
\(
[-15, -0.005]
\)
and
\(
700
\)
equally spaced values in
\(
[0.005, 3.5]
\),
and the estimates are found by linear interpolation.
If
\(
\wh{\kappa}
\)
is outside the range of the tabulated values,
then
\(
\wh{\beta}
\)
is set to the nearest endpoint.

For the Norwegian fire claims,
the log-likelihood of Section~\ref{sec:MLE} is maximized over
\(
(\log{\alpha}, \beta)
\)
by the simplex method of \cite{MR3363409},
as implemented in \texttt{scipy.\allowbreak
optimize.\allowbreak minimize},
with the tolerances of
\(
10^{-9}
\)
in the parameters and
\(
10^{-10}
\)
in the objective function.
We consider all the
\(
21
\)
starting values with
\(
\alpha \in \{0.3, 1, 2\}
\)
and
\(
\beta \in \{-3, -1, -0.3, 0.3, 1, 3, 8\}
\),
and the fit with the largest log-likelihood is selected.
For the simulation of Section~\ref{sec:SimClean},
the starting values are the true parameter values and the
\(
J(1,1)
\)-weighted
estimates.
As mentioned in Section~\ref{sec:SimClean},
for a fair comparison with the
\(
L
\)-estimators,
the MLE is restricted to
\(
\beta \le 3.5
\).
That is,
if the unrestricted estimate of
\(
\beta
\)
is greater than
\(
3.5
\),
then we set
\(
\wh{\beta} = 3.5
\)
and maximize the log-likelihood over
\(
\alpha
\).
Without this restriction,
the RE of the MLE for
\(
n = 100
\)
is
\(
0.65
\)
for ETELL and
\(
0.75
\)
for ETELN,
instead of
\(
0.907
\)
and
\(
0.922
\)
in Table~\ref{table:Sim1},
and there is no difference for
\(
n \ge 500
\).
For the contamination study of Section~\ref{sec:SimContam},
the restricted MLE is computed by the method
\texttt{L-BFGS-B} over
\(
(\log{\alpha}, \beta)
\in
[\log 10^{-3}, \log 10^{3}] \times [-15, 3.5]
\),
and the unrestricted MLE by the simplex method,
with the three starting values
\(
(2, 0.5)
\),
\(
(1, -1)
\),
and
\(
(0.5, 3)
\)
for
\(
(\alpha, \beta)
\).

\subsection{Risk measures and goodness-of-fit}

For the ETELL model,
with
\(
\ol{u} = e^{-t}
\)
and
\(
c = 2^{\beta} - 1
\),
the CTE given by Eq.~\eqref{eqn:VaR_ETG1} takes the form
\begin{align*}
\mbox{CTE}_{p}[X]
& =
\dfrac{\theta}{\ol{p}}
\int_{- \log \ol{p}}^{\infty}
\exp
\lp
- t
-
\alpha^{-1}
\log \left[ (1 + c \, e^{-t})^{1/\beta} - 1 \right]
\rp
dt,
\end{align*}
which is evaluated by adaptive quadrature
(\texttt{scipy.\allowbreak integrate.\allowbreak quad}) on
\(
[- \log \ol{p}, 700]
\).
For large
\(
t
\),
the integrand behaves like a constant multiple of
\(
\exp \lp - t (1 - 1/\alpha) \rp
\).
Thus,
for the smallest
\(
\wh{\alpha} = 1.10
\)
with a finite CTE in Table~\ref{table:Risk1},
the omitted part is of relative order
\(
e^{-63}
\).
If
\(
\beta = 1
\),
then the formula gives the Pareto value
\(
\mbox{CTE}_{p} = \alpha \, \mbox{VaR}_{p}/(\alpha - 1)
\).

With
\(
\wh{F}
\)
being the fitted cdf,
the KS and Cram{\'e}r--von Mises statistics of
Section~\ref{sec:RealData} are defined as
in \citet{mas74} by
\begin{align*}
D_{n}
& =
\max_{1 \le i \le n}
\max
\left\{
\dfrac{i}{n} - \wh{F}(X_{i:n}), \,
\wh{F}(X_{i:n}) - \dfrac{i-1}{n}
\right\}
\quad
\mbox{and}
\quad
W_{n}
=
\dfrac{1}{12n}
+
\sum_{i=1}^{n}
\lp
\wh{F}(X_{i:n}) - \dfrac{2i-1}{2n}
\rp^{2}.
\end{align*}
The
\(
p
\)-values
of Section~\ref{sec:RealData_Full} are based on a parametric
bootstrap with
\(
500
\)
replications,
where the parameters are estimated again for each bootstrap
sample.
None of the bootstrap statistics exceeds the observed value,
so all the
\(
p
\)-values
are equal to
\(
1/501 \approx 0.002
\).

\section{Additional numerical results}
\label{sec:Extra}

This appendix contains the numerical results which are
referred to in
Sections~\ref{sec:Robust}--\ref{sec:RealData} but not
shown there.
Tables~\ref{table:Trim1} and \ref{table:BetaRange1} are
used in Section~\ref{sec:IF},
Tables~\ref{table:NoRoot1} and \ref{table:Contam2} in
Section~\ref{sec:SimContam},
and Tables~\ref{table:Repeat1} and \ref{table:ETELNfits} in
Section~\ref{sec:RealData_Sub}.

\subsection{Trimming proportions and shape parameters}

For
MTM\(
(\delta)
\)
of Section~\ref{sec:LEst_General},
that is,
with the weight function
\(
J_{\delta}
\),
the ARE given by Eq.~\eqref{eqn:ARE1} and the
self-standardized sensitivity
\(
\gamma^{*}_{s}
\)
given by Eq.~\eqref{eqn:GammaS1} are computed exactly as
for the Kumaraswamy weights.
Their values for different trimming proportions are
provided in Table~\ref{table:Trim1},
and they are used for the comparison with MTM in
Section~\ref{sec:IF}.
There,
a trimming proportion is said to be better than a weight
\(
J(a,b)
\)
of Table~\ref{table:GES1} if it has both a larger ARE and a
smaller
\(
\gamma^{*}_{s}
\).

\begin{table}[hbt!]
\caption{ARE and self-standardized sensitivity of
MTM$(\delta)$ at $(\alpha, \beta) = (2, 0.5)$.}
\label{table:Trim1}
\centering
\small
\begin{tabular}{l|c|ccccccccc}
\hline
Model & $\delta$ & 0.005 & 0.01 & 0.02 & 0.03 & 0.05 & 0.075 & 0.10 & 0.15 & 0.20 \\
\hline\hline
ETELL & ARE & .954 & .955 & .941 & .920 & .874 & .816 & .761 & .658 & .566 \\
& $\gamma^{*}_{s}$ & 8.19 & 6.38 & 4.90 & 4.17 & 3.37 & 2.82 & 2.47 & 2.25 & 2.41 \\
\hline
ETELN & ARE & .971 & .948 & .905 & .868 & .801 & .730 & .667 & .560 & .471 \\
& $\gamma^{*}_{s}$ & 7.10 & 5.75 & 4.56 & 3.94 & 3.24 & 2.74 & 2.42 & 2.31 & 2.46 \\
\hline
\end{tabular}
\end{table}

As mentioned in Section~\ref{sec:AsympDist},
the ARE does not depend on
\(
\alpha
\),
and the same holds for
\(
\gamma^{*}_{s}
\),
but both depend on
\(
\beta
\).
Table~\ref{table:GES1} and Table~\ref{table:Trim1} are for
\(
\beta = 0.5
\).
In Table~\ref{table:BetaRange1},
we present their values for
\(
\beta
\)
between
\(
-3
\)
and
\(
3
\).
For the ETELL model,
the ARE of every estimator in the table is smaller for
\(
\beta = 3
\)
than for
\(
\beta = 0.5
\),
and the loss is generally larger for the estimators with
smaller
\(
\gamma^{*}_{s}
\).
The order of the five Kumaraswamy weights by ARE remains the
same in all the cases,
except that
\(
J(1, 1.3)
\)
and
\(
J(1.3, 1.6)
\)
are practically tied for the ETELL model with
\(
\beta = -3
\).
As summarized in Section~\ref{sec:IF},
for the ETELL model with
\(
\beta \le 1
\),
none of the trimming proportions in
Table~\ref{table:BetaRange1} is better than
\(
J(1.3, 1.6)
\)
in terms of both the ARE and
\(
\gamma^{*}_{s}
\).
For example,
for
\(
\beta = -1
\),
which is close to the estimated value for the Norwegian fire
claims in Section~\ref{sec:RealData_Full},
the ARE of
\(
J(1.3, 1.6)
\)
is
\(
0.985
\),
but that of MTM is at most
\(
0.945
\).
However,
for
\(
\beta = 2
\)
and
\(
\beta = 3
\),
MTM\(
(0.01)
\)
is better in both measures.
For the ETELN model,
either
MTM\(
(0.01)
\)
or
MTM\(
(0.02)
\)
is better than
\(
J(1.3, 1.6)
\)
for all the values of
\(
\beta
\)
in the table.

\begin{table}[hbt!]
\caption{ARE for different values of $\beta$ with
$\gamma^{*}_{s}$ in parentheses.
The values do not depend on $\alpha$.}
\label{table:BetaRange1}
\centering
\scriptsize
\setlength{\tabcolsep}{2.5pt}
\begin{tabular}{c|r|ccccc|cccc}
\hline
& & \multicolumn{5}{c|}{$J(a,b)$} & \multicolumn{4}{c}{MTM$(\delta)$} \\
\cline{3-11}
Model & $\beta$ & $(1, 1.3)$ & $(1.3, 1.6)$ & $(1.25, 2)$ & $(1, 2)$ & $(5, 5)$ & $0.01$ & $0.02$ & $0.05$ & $0.10$ \\
\hline\hline
ETELL & $-3$ & .971 (13.7) & .972 (6.03) & .963 (3.34) & .944 (3.51) & .647 (2.57) & .906 (5.89) & .925 (4.57) & .933 (3.18) & .907 (2.87) \\
 & $-1$ & .990 (15.5) & .985 (6.63) & .934 (3.66) & .901 (3.33) & .717 (2.61) & .939 (6.13) & .945 (4.73) & .922 (3.27) & .855 (2.41) \\
 & $0.5$ & .998 (17.8) & .974 (7.39) & .881 (4.04) & .838 (3.72) & .706 (2.67) & .955 (6.38) & .941 (4.90) & .874 (3.37) & .761 (2.47) \\
 & $1$ & .998 (18.8) & .964 (7.71) & .854 (4.20) & .807 (3.87) & .683 (2.70) & .955 (6.48) & .931 (4.96) & .844 (3.40) & .713 (2.49) \\
 & $2$ & .988 (21.1) & .925 (8.48) & .774 (4.55) & .723 (4.22) & .599 (2.76) & .938 (6.68) & .885 (5.09) & .749 (3.47) & .584 (2.52) \\
 & $3$ & .950 (24.0) & .841 (9.43) & .641 (4.95) & .587 (4.59) & .450 (2.82) & .872 (6.89) & .776 (5.22) & .585 (3.52) & .402 (2.55) \\
\hline
ETELN & $-3$ & .987 (7.45) & .955 (4.33) & .882 (2.98) & .834 (3.75) & .662 (2.45) & .976 (5.11) & .965 (4.11) & .925 (2.98) & .857 (3.08) \\
 & $-1$ & .972 (8.44) & .928 (4.79) & .826 (3.04) & .774 (3.00) & .685 (2.49) & .970 (5.42) & .946 (4.33) & .877 (3.11) & .776 (2.46) \\
 & $0.5$ & .948 (9.66) & .885 (5.36) & .755 (3.38) & .702 (3.12) & .639 (2.57) & .948 (5.75) & .905 (4.56) & .801 (3.24) & .667 (2.42) \\
 & $1$ & .936 (10.2) & .864 (5.61) & .724 (3.52) & .670 (3.26) & .608 (2.60) & .934 (5.87) & .883 (4.65) & .764 (3.29) & .618 (2.44) \\
 & $2$ & .900 (11.5) & .807 (6.19) & .644 (3.84) & .591 (3.57) & .520 (2.67) & .889 (6.14) & .817 (4.82) & .664 (3.38) & .499 (2.49) \\
 & $3$ & .842 (13.0) & .721 (6.90) & .534 (4.20) & .483 (3.91) & .395 (2.74) & .808 (6.43) & .709 (5.00) & .522 (3.45) & .351 (2.52) \\
\hline
\end{tabular}
\end{table}

\subsection{Contamination study}

The percentages of the samples in Table~\ref{table:Contam1},
for which Eq.~\eqref{eqn:StratI_est1} has no solution in
\(
[-15, 3.5]
\),
are provided in Table~\ref{table:NoRoot1}.
In all these cases,
\(
\wh{\kappa} < \kappa(3.5)
\)
and
\(
\wh{\beta}
\)
is set to
\(
3.5
\).
For MLE,
the entries are the percentages of the samples for which the
restricted estimate is
\(
\wh{\beta} = 3.5
\).
The results depend on the upper limit
\(
3.5
\),
and more so for MLE.
With
\(
\varepsilon = 0.05
\),
if the limit is increased to just below the value at which
\(
\kappa
\)
stops decreasing,
which is between
\(
3.7
\)
and
\(
9.7
\)
for the weights considered,
then
\(
P_{1}
\)
of Table~\ref{table:Contam1}
increases by
\(
3
\)
to
\(
8
\)
percentage points for the
\(
L
\)-estimators,
and if it is increased to a value between
\(
4.5
\)
and
\(
6
\)
for MLE,
then its
\(
P_{1}
\)
increases from
\(
0.28
\)
to about
\(
0.43
\)--\(
0.44
\).

As mentioned in Section~\ref{sec:SimContam},
the samples without a solution explain most of the fits with
an infinite CTE.
For
\(
J(1.25, 2)
\),
\(
J(1, 2)
\),
and
\(
J(5, 5)
\)
with
\(
\varepsilon = 0.05
\),
about
\(
90\%
\)
of the fits with
\(
\wh{\alpha} \le 1
\)
in Table~\ref{table:Contam1} come from these samples,
and if a solution exists,
then
\(
\wh{\alpha} \le 1
\)
for less than
\(
3\%
\)
of the samples.
Such samples can occur simply due to sampling variability
even if the model is correct,
as seen from the clean samples in Table~\ref{table:NoRoot1},
but they can also indicate extreme claims or a poor fit.

\begin{table}[hbt!]
\caption{Percentage of samples with no solution in
$[-15, 3.5]$ in the contamination study.}
\label{table:NoRoot1}
\centering
\footnotesize
\setlength{\tabcolsep}{3pt}
\begin{tabular}{c|c|cccccccccc|cc}
\hline
& & \multicolumn{10}{c|}{$J(a,b)$} & \multicolumn{2}{c}{MTM$(\delta)$} \\
\cline{3-14}
$\varepsilon$ & MLE & $(1, 1)$ & $(2, 0.8)$ & $(1, 1.3)$ & $(1.3, 1.6)$ & $(1.25, 2)$ & $(1, 2)$ & $(5, 5)$ & $(1.35, 3.5)$ & $(1.15, 4)$ & $(1.25, 9)$ & $0.05$ & $0.10$ \\
\hline\hline
0 & 1.5 & 1.0 & 1.1 & 1.5 & 2.7 & 5.5 & 5.4 & 10.3 & 18.0 & 22.7 & 42.7 & 3.4 & 7.7 \\
0.02 & 17.7 & 18.0 & 18.4 & 17.8 & 16.9 & 12.2 & 11.7 & 13.3 & 20.2 & 25.3 & 40.1 & 7.4 & 9.4 \\
0.05 & 42.8 & 41.7 & 41.3 & 40.6 & 39.1 & 30.0 & 26.4 & 21.3 & 23.8 & 26.4 & 40.8 & 13.1 & 14.9 \\
\hline
\end{tabular}
\end{table}

In Table~\ref{table:Contam2},
we repeat the study of Section~\ref{sec:SimContam} for the
ETELL model with
\(
\beta = -1
\)
and for the ETELN model with
\(
\beta = 0.5
\).
In both cases,
\(
\alpha = 2
\),
and the contaminating distribution is from the same model
with
\(
\alpha = 0.5
\).
The conclusions are the same,
that is,
MTM has the smallest RMSE in the contaminated samples.

\begin{table}[hbt!]
\caption{RMSE of $\log \wh{\mbox{VaR}}_{0.99}$ with the
proportion of samples with $\wh{\alpha} \le 1$ in
parentheses,
based on $1000$ samples of size $n = 100$.}
\label{table:Contam2}
\centering
\footnotesize
\setlength{\tabcolsep}{3pt}
\begin{tabular}{l|c|c|cccc|cc}
\hline
Model & $\varepsilon$ & MLE & $J(1.3, 1.6)$ & $J(1.25, 2)$ & $J(1, 2)$ & $J(5, 5)$ & MTM$(0.05)$ & MTM$(0.10)$ \\
\hline\hline
ETELL, $\beta = -1$ & 0 & 0.29 (.000) & 0.32 (.000) & 0.34 (.001) & 0.35 (.001) & 0.40 (.004) & 0.31 (.001) & 0.36 (.003) \\
 & 0.02 & 0.70 (.078) & 0.74 (.049) & 0.54 (.020) & 0.51 (.017) & 0.49 (.011) & 0.40 (.005) & 0.41 (.005) \\
 & 0.05 & 1.32 (.284) & 1.37 (.250) & 0.92 (.074) & 0.83 (.059) & 0.73 (.051) & 0.60 (.016) & 0.54 (.013) \\
\hline
ETELN, $\beta = 0.5$ & 0 & 0.13 (.000) & 0.16 (.000) & 0.19 (.001) & 0.20 (.003) & 0.23 (.006) & 0.17 (.000) & 0.22 (.007) \\
 & 0.02 & 0.42 (.118) & 0.34 (.048) & 0.28 (.015) & 0.27 (.011) & 0.26 (.012) & 0.20 (.004) & 0.24 (.010) \\
 & 0.05 & 0.69 (.406) & 0.61 (.257) & 0.46 (.105) & 0.43 (.087) & 0.37 (.066) & 0.29 (.019) & 0.31 (.035) \\
\hline
\end{tabular}
\end{table}

\subsection{Norwegian fire claims}

The sample of
\(
50
\)
claims in Section~\ref{sec:RealData_Sub} is only one of
many possible samples.
In particular,
\(
J(1.15, 4)
\)
and
\(
J(1.25, 9)
\)
remain stable there after the modification,
but they assign very small weights to the upper part of the
sample,
and their AREs in Table~\ref{table:GES1} are only
\(
0.440
\)
and
\(
0.163
\).
So,
we need to check whether the conclusions of
Section~\ref{sec:RealData_Sub} depend on that particular
sample.
For this,
we draw
\(
1000
\)
random samples of
\(
50
\)
claims from the
\(
9{,}020
\)
Norwegian fire claims of Section~\ref{sec:RealData},
and fit the ETELL model to each of them before and after
replacing the largest claim by
\(
2{,}000{,}000
\)
kNOK,
as in Section~\ref{sec:RealData_Sub}.
The proportions of the fits with
\(
\wh{\alpha} \le 1
\),
that is,
with an infinite CTE,
are provided in Table~\ref{table:Repeat1}.

Even without any modification,
\(
J(1.15, 4)
\)
and
\(
J(1.25, 9)
\)
lead to
\(
\wh{\alpha} \le 1
\)
much more often than MLE,
that is,
for
\(
17.2\%
\)
and
\(
32.4\%
\)
of the samples,
compared with
\(
4.8\%
\)
for MLE.
Thus,
their stability in Section~\ref{sec:RealData_Sub} comes at
the price of an infinite CTE for many samples without any
extreme claim.
After the modification,
this proportion increases to
\(
78.1\%
\)
for MLE and to
\(
89.3\%
\)
for
\(
J(1.3, 1.6)
\),
and from
\(
8.8\%
\)
to
\(
25.5\%
\)
for
\(
J(1, 2)
\).
On the other hand,
it remains practically the same for
\(
J(5, 5)
\),
\(
J(1.15, 4)
\),
\(
J(1.25, 9)
\),
and both MTM estimators.
That is,
the conclusions of Section~\ref{sec:RealData_Sub} are not
due to the particular sample.

\begin{table}[hbt!]
\caption{Proportion of the fits with $\wh{\alpha} \le 1$ for
$1000$ random samples of $50$ Norwegian fire claims,
where MLE$^{*}$ is the MLE restricted to $\beta \le 3.5$.}
\label{table:Repeat1}
\centering
\small
\setlength{\tabcolsep}{4.5pt}
\begin{tabular}{l|cc|ccccc|cc}
\hline
& & & \multicolumn{5}{c|}{$J(a,b)$} & \multicolumn{2}{c}{MTM$(\delta)$} \\
\cline{4-10}
Data & MLE & MLE$^{*}$ & $(1.3, 1.6)$ & $(1, 2)$ & $(5, 5)$ & $(1.15, 4)$ & $(1.25, 9)$ & $0.05$ & $0.10$ \\
\hline\hline
Sampled & .048 & .041 & .098 & .088 & .142 & .172 & .324 & .111 & .075 \\
Modified & .781 & .604 & .893 & .255 & .147 & .176 & .324 & .111 & .075 \\
\hline
\end{tabular}
\end{table}

Section~\ref{sec:RealData_Full} shows that the ETELN model
fits the full data worse than the ETELL model.
For completeness,
the ETELN fits for the sampled and the modified sampled data
of Section~\ref{sec:RealData_Sub} are summarized in
Table~\ref{table:ETELNfits}.
As for the ETELL model in Table~\ref{table:RealData1},
the MLE moves from
\(
(0.95, -0.60)
\)
to
\(
(0.17, 9.54)
\),
Eq.~\eqref{eqn:StratI_est1} has no solution for
\(
J(1.3, 1.6)
\)
after the modification,
the estimate for
\(
J(1, 2)
\)
moves substantially,
and the estimates for
\(
J(1.15, 4)
\)
and
\(
J(1.25, 9)
\)
remain practically the same.
Note that,
from Section~\ref{sec:Risk},
the CTE of the ETELN model is finite for all
\(
\alpha > 0
\),
so
\(
\wh{\alpha} < 1
\)
does not lead to an infinite CTE here.

\begin{table}[hbt!]
\caption{Estimates $(\wh{\alpha}, \wh{\beta})$ of the ETELN
model for the sampled and the modified sampled Norwegian
fire claims ($n = 50$).
The symbol $\dagger$ indicates that
Eq.~\eqref{eqn:StratI_est1} has no solution in
$[-15, 3.5]$.}
\label{table:ETELNfits}
\centering
\small
\setlength{\tabcolsep}{4.5pt}
\begin{tabular}{l|c|cccc}
\hline
Data & MLE & $J(1.3, 1.6)$ & $J(1, 2)$ & $J(1.15, 4)$ & $J(1.25, 9)$ \\
\hline\hline
Sampled & $(0.95, -0.60)$ & $(0.83, 0.04)$ & $(0.83, -0.01)$ & $(0.95, -0.57)$ & $(0.99, -0.83)$ \\
Modified & $(0.17, 9.54)$ & $(0.38, 3.50)^{\dagger}$ & $(0.59, 1.51)$ & $(0.95, -0.56)$ & $(0.99, -0.83)$ \\
\hline
\end{tabular}
\end{table}

\end{appendices}

\end{document}

%% file: ArXivBibFormat.tex
\AtEveryBibitem{%
  \clearfield{issn}\clearfield{isbn}%
  \iffieldundef{doi}{}{\clearfield{url}}
}
\DeclareNameAlias{author}{family-given}
\DeclareNameAlias{editor}{family-given}
\DeclareFieldFormat{pages}{#1}            
\DeclareFieldFormat[article]{title}{#1}   

\renewbibmacro*{author}{%
  \ifnameundef{author}{}{%
    \printnames{author}%
    \setunit{\printdelim{nameyeardelim}}%
    \printtext[parens]{\printlabeldateextra}}}

\renewbibmacro*{in:}{%
  \ifentrytype{article}{}{\printtext{In\addcolon\space}}}

\renewbibmacro*{publisher+location+date}{%
  \printlist{publisher}\setunit*{\addcomma\space}\printlist{location}}
\renewbibmacro*{issue+date}{\usebibmacro{issue}}
\renewbibmacro*{journal+issuetitle}{%
  \usebibmacro{journal}%
  \setunit*{\addspace}%
  \usebibmacro{volume+number+eid}%
  \newunit}

\newsavebox{\doibox}
\DeclareFieldFormat{doi}{%
  \hskip 0pt plus 1fil\penalty500\hskip 0pt plus -1fil\relax
  \mkbibacro{DOI}\addcolon\addnbspace
  \sbox{\doibox}{%
    \ifhyperref
      {\href{https://doi.org/#1}{\nolinkurl{#1}}}
      {\nolinkurl{#1}}}%
  \ifdim\wd\doibox>\dimexpr\linewidth-3em\relax
    \ifhyperref
      {\href{https://doi.org/#1}{\nolinkurl{#1}}}
      {\nolinkurl{#1}}%
  \else
    \usebox{\doibox}%
  \fi}